\RequirePackage{fix-cm}
\documentclass[a4paper,11pt]{article}
\usepackage[hmargin=24mm,vmargin=23mm]{geometry}
\usepackage{amsmath,amssymb,amsthm,mathtools,booktabs,tabularx,array}
\usepackage[T1]{fontenc}\usepackage{lmodern}
\usepackage{xcolor,graphicx}
\usepackage[hidelinks,hypertexnames=false]{hyperref}
\allowdisplaybreaks[2]
\newcommand{\E}{\mathbb E}\newcommand{\Pp}{\mathbb P}\newcommand{\Law}{\mathcal L}\newcommand{\R}{\mathbb R}\newcommand{\ind}{\mathbf 1}
\newtheorem{thm}{Theorem}[section]\newtheorem{prop}[thm]{Proposition}\newtheorem{lem}[thm]{Lemma}\newtheorem{cor}[thm]{Corollary}\newtheorem{assumption}{Assumption}\theoremstyle{remark}\newtheorem{rem}[thm]{Remark}
\hypersetup{pdftitle={Boundary Layer Limits for Markovian Approximations of the Volterra Square-Root Process},pdfauthor={Akihiro Tanaka}}
\begin{document}
\begin{center}
{\LARGE\bfseries Boundary Layer Limits for Markovian\\[2pt] Approximations of the Volterra Square-Root Process}\par\vspace{8pt}
{\large Akihiro Tanaka\footnotemark[1]}\par\vspace{8pt}
\end{center}
\footnotetext[1]{\raggedright Sumitomo Mitsui Banking Corporation, 1-1-2 Marunouchi, Chiyoda-ku, Tokyo 100-0005, Japan. Email: \texttt{tnkaki2000@gmail.com}.}
\setcounter{footnote}{1}
\begin{abstract}
We study regularized Volterra square-root processes as $C_n=k_n(0)$, the value of the approximating kernel at the origin, diverges. The normalized logarithmic depth $\log(1/X_T^n)/C_n$ converges in distribution to a non-degenerate limit with an atom of mass $1-p_0(T)$ at zero. Conditional on positive logarithmic depth, the limiting law is an exponential mixture governed by the memory-dependent Feller immigration rate. At two times separated by $e^{-\kappa C_n+o(C_n)}$, the probability that both depths exceed their respective thresholds $\theta_1,\theta_2>0$ converges to the one-time probability at depth $\max\{\theta_1,\theta_2,\theta_1+\theta_2-\kappa\}$. On this time scale the cumulative occupation fraction converges to a random linear function, whereas the logarithmic depth clipped to $[0,L]$ with $L>\kappa$ fails to be tight in the Skorokhod $J_1$ topology. We characterize the Laplace transform of the mixing measure through a fractional Riccati equation with forcing generated by concentration of mass in the initial layer, thereby resolving the internal structure of the zero atom in the rough limit. Shallow boundary asymptotics are governed by an indicial root defined through the beta function. A logarithmic-time transformation yields a discrete spectral representation of the renewal potential density, with an explicit first nonzero spectral rate and, in the absence of mean reversion, a second-order expansion whose second coefficient vanishes at $\beta_*=1/2$. For geometric exponential-sum approximations, we also identify a joint local limit for the state and immigration in polynomial windows below the regularization state scale, including mean reversion.
\end{abstract}
\section{Introduction}
The square-root diffusion of Cox, Ingersoll and Ross is a central model of nonnegative stochastic dynamics~\cite{CIR}. Replacing its instantaneous response by a convolution kernel leads to the Volterra square-root process, the variance component of the rough Heston model~\cite{ER}. Empirical evidence on the scaling of log-volatility increments motivates rough volatility models~\cite{GJR}. A complementary motivation comes from Fukasawa's analysis of the restrictions that a power-law blow-up of the short-maturity at-the-money implied volatility skew imposes on the regularity of spot volatility~\cite{Fukasawa,FukasawaFixed}. The affine transform theory of Abi Jaber, Larsson and Pulido~\cite{ALP} and the Markovian representation of Abi Jaber and El Euch~\cite{AJE} provide a framework for weak existence, uniqueness in law and Riccati--Volterra equations. In computation, positive finite sums of exponentials replace singular kernels by finite-dimensional Markovian systems; see \cite{AJEMulti,AK,BB}. Nonnegativity-preserving convolution kernels and their approximation are studied in \cite{AlfonsiPos}. The accuracy of this approximation is usually assessed through convergence of paths in law, kernel norms, or prices of specified payoffs.

For the limiting power kernel, Friesen, Gerhold and Wiedermann~\cite{FGW} establish boundary attainment and a positive fixed-time atom at zero, with a fractional Riccati characterization. Bourdon and Jeannin~\cite{BJ} independently study the atom in rough Heston. Huber~\cite{H} and Neuman~\cite{Neuman} subsequently establish pathwise nonuniqueness in the rough setting. Neuman's singular Riccati transform and boundary-conditioned estimates are particularly close to our analytic setting. For a fixed exponential sum the situation is different. The equation has a nonnegative strong solution and its law at each positive time has no atom at zero when $x_0+b>0$. As the kernels approach the power kernel, on what scales does the mass of the limiting atom accumulate? How does the memory term affect these scales?

The first result resolves the limiting atom by measuring logarithmic depth in units of $C_n=k_n(0)$. Let $I_n(T)$ be the effective immigration in the finite-kernel semimartingale equation. The resulting limiting logarithmic state has an atom at zero and a positive component with an exponential-mixture law. Its finite mixing measure $\mu_T$ has mass equal to the atom probability of the rough process. The same measure identifies local probabilities on exponential annuli, where a factor of $C_n$ is needed to obtain a nonzero limit. Even after conditioning on a positive depth, the limiting immigration has positive variance.

Two arguments give this representation. First, the nonlinear Riccati equation develops a concentration of mass at its initial time when the Laplace argument grows exponentially with $C_n$. The limiting Riccati equation retains this concentration as a forcing term. Second, a short terminal CIR interval with frozen immigration has a tractable affine transform. Uniform control of the freezing error yields a shift of the Laplace argument by a multiple of the immigration tilt. This shift identifies the mixing measure and explains why the depth conditional on immigration is exponential. The argument also gives the joint limit along moving terminal times.

The dependence between two nearby observations is also determined by this measure. Consider the same window $[0,e^{-\theta C_n}]$ at two times separated by $e^{-\kappa C_n}$, with $\kappa>0$. For $\theta\le\kappa$, conditional on observing the state in the window at the first time, the second observation lies there with probability tending to one. For $\theta>\kappa$ this probability has a limit strictly between zero and one. The same transition appears in the fraction of the interval spent in the window. For $\theta\le\kappa$ this fraction converges in law to a Bernoulli variable. For $\theta>\kappa$ its limit has positive probability of lying strictly between zero and one. We obtain the law of this fraction from the immigration at the start of the interval.

Our second main result describes the shallow end of the exponential profile. A beta-function equation determines the indicial root of a linearized fractional equation around the maximal Riccati solution. The corresponding exponent governs both the difference between the atom mass and the depth profile and the upper tail of the mixing measure. Passing to logarithmic time transforms the homogeneous linearized operator into a renewal operator. We identify its potential density through a discrete spectral representation and obtain a second asymptotic term in the absence of mean reversion. Interlacing of poles and zeros and spectral expansions are familiar in the theory of meromorphic L\'evy processes~\cite{KKP}. Here the renewal operator is derived from the nonlinear Riccati equation, and its potential kernel determines the second shallow asymptotic term.

The third main result concerns a finer scale: polynomial observation windows below the regularization state scale. The limit at fixed exponential depth cannot simply be evaluated at a depth tending to zero with $n$. We instead analyze finite-kernel Riccati differences under a moving argument, first on a rescaled inner interval and then over a growing outer interval. For geometric right-endpoint quadrature this yields a joint local limit with a uniform logarithmic state and an independent gamma-distributed normalized immigration. The gamma shape is determined by the same indicial root. The result includes nonnegative mean reversion.

The restriction to geometric quadrature reflects the need to control the kernel on a moving inner scale. As Remark~\ref{r:innershape} shows, general admissibility permits a sequence for which $A_n^\alpha k_n(A_nt)\to c t^{-\alpha}$ with $0<c<1$, where $A_n=(\log C_n/C_n)^{1/\alpha}$, despite convergence to the power kernel at every fixed positive time. Extending the polynomial-window result to general admissible kernels therefore requires a separate analysis of the inner kernel shape.

\paragraph{Scope and organization.} Sections 2--8 treat boundary laws at finitely many times, occupation times, the shallow asymptotics and the renewal spectrum under general admissibility conditions. Section 9 uses geometric quadrature to obtain the polynomial-window limit. The critical window on the regularization scale remains open.
\section{Setting and main results}\label{sec:setup}
\paragraph{Notation.}
For nonnegative quantities, $f\lesssim g$ means $f\le K g$ for a constant $K>0$ uniform over the indicated range. We write $f\gtrsim g$ for $g\lesssim f$ and $f\asymp g$ when both bounds hold. For positive functions or sequences, $f\sim g$ means $f/g\to1$ in the stated limit.
For a random element $Y$, $Y\sim\mu$ means that its law $\Law(Y)$ is $\mu$. We write $\Law(Y\mid A)$ for its conditional law given an event $A$ of positive probability. We use $\Rightarrow$ for convergence in distribution or weak convergence of measures. For locally finite measures on the time axis we test against continuous functions of compact support.

We denote the gamma and beta functions by $\Gamma$ and $\mathrm B$, respectively. We write $\delta_0$ for the unit mass at zero. In the original time variable, $*$ denotes convolution on $[0,\infty)$. Thus $(f*\mu)(t)=\int_{[0,t]}f(t-s)\,\mu(ds)$, with $\mu(ds)=g(s)\,ds$ for $f*g$.

Let $k(t)=t^{-\alpha}$, $0<\alpha<1/2$ and $H=1/2-\alpha$.
\begin{assumption}[Admissible exponential sums]\label{ass:kernels}
Suppose that the positive finite exponential sum $k_n(t)=\sum_{j=1}^{\mathsf J_n}w_{n,j}e^{-\lambda_{n,j}t}$ ($w_{n,j}>0,\lambda_{n,j}>0$) satisfies $0<k_n\le k$ and $k_n(t)\to k(t)$ ($t>0$), and put $C_n=k_n(0)\to\infty$ and $\eta_n=C_n^{-1/\alpha}$. Let $L_n$ be the resolvent of the first kind, so that $k_n*L_n=1$. Write
\[
 L_n=C_n^{-1}\delta_0+\ell_n(t)dt,\quad d_n=C_n\ell_n(0),\quad m_n=-C_n\ell_n'\ge0,
 \quad \int_0^t m_n=d_n-C_n\ell_n(t).
\]
Assume $d_n\asymp\eta_n^{-1}$, $\Lambda_n\eta_n=O(1)$ ($\Lambda_n$ denotes the largest rate), and $k_n(t)\ge c_S t^{-\alpha}$ ($\eta_n\le t\le S$) for every fixed $S>0$.
\end{assumption}
Let $\mathcal W$ be a standard Brownian motion and fix $x_0,b,\lambda\ge0$, $x_0+b>0$ and $\nu>0$. The continuous-time approximation $X^n$ solves
\begin{equation}\label{eq:cont}
 dX_t^n=\{C_n b+C_nx_0\ell_n(t)-(d_n+\lambda C_n)X_t^n+(m_n*X^n)(t)\}dt+\nu C_n\sqrt{X_t^n}\,d\mathcal W_t,
 \qquad X_0^n=x_0.
\end{equation}
This corresponds to the Volterra equation $X_t^n=x_0+\int_0^t k_n(t-s)(b-\lambda X_s^n)ds+\nu\int_0^t k_n(t-s)\sqrt{X_s^n}\,d\mathcal W_s$. Write $X$ for the unique-in-law nonnegative continuous weak limit with kernel $k$ and set $p_0(T)=\Pp(X_T=0)$. Put $L(t)=\ell_\alpha t^{\alpha-1}$, $\ell_\alpha=1/(\Gamma(\alpha)\Gamma(1-\alpha))$ and $B_T=b+x_0L(T)$. The Feller immigration and regularization state scale are
\[
 I_n(t)=b+x_0\ell_n(t)+\frac{(m_n*X^n)(t)}{C_n},\qquad s_n=\nu^2C_n^2\eta_n=\nu^2\eta_n^{2H}.
\]
The Bessel dimension of the local CIR process with frozen immigration is $4I_n(t)/(\nu^2C_n)$. For Riccati equations we normalize to $\nu=1$ when necessary by using $X^n/\nu^2$ and $(x_0,b)/\nu^2$. This constant rescaling does not change the limiting logarithmic depth.
\begin{thm}[Boundary layer limit and exponential mixture]\label{t:mainboundary}
Under Assumption~\ref{ass:kernels}, fix $T>0$. For each $\theta>0$ there is a unique nonnegative continuous solution $\psi_\theta^\lambda$ on $(0,\infty)$ satisfying the initial mass condition $\int_0^t\psi(s)ds=O(t^{\alpha/2})$, and
\[
 (L*\psi)'=2\theta(-L')-\lambda\psi-\psi^2/2\quad(t>0).
\]
\begin{enumerate}
\item If $\varepsilon_n>0$ tends to zero (not necessarily monotonically) and $\log(1/\varepsilon_n)/C_n\to\theta>0$, then $\Pp(X_T^n\le\varepsilon_n)\to p_\theta(T)$, where
\[
 p_\theta(T)=\exp\left[-\frac{x_0}{\nu^2}\{2\theta L(T)+(L*\psi_\theta^\lambda)(T)\}-\frac b{\nu^2}\{2\theta+\int_0^T\psi_\theta^\lambda(s)ds\}\right].
\]
$p_\theta(T)$ is continuous and strictly decreasing on $\theta\ge0$, from $p_0(T)>0$ to zero.
\item There is a unique finite nonnegative measure $\mu_T$ on $[B_T,\infty)$ with $\mu_T([B_T,\infty))=p_0(T)$, and
\[
 p_\theta(T)=\int e^{-2\theta z/\nu^2}\mu_T(dz),\qquad\theta\ge0.
\]
$Z_n=C_n^{-1}\log(1/X_T^n)$ converges weakly to $Z$, with
\[
 \Law(Z)=(1-p_0(T))\delta_0+\int \operatorname{Exp}(2z/\nu^2)\mu_T(dz).
\]
Here the argument of $\operatorname{Exp}$ is its rate. For any subexponential window $a_n\to0$ with $\log(1/a_n)/C_n\to0$, conditional on $X_T^n\le a_n$, the pair $(Z_n,I_n(T))$ converges to the law specified by $I\sim\mu_T/p_0(T)$ and $Z\mid I=z\sim\operatorname{Exp}(2z/\nu^2)$.
\item For $q_n\to\infty$, $\log q_n/C_n\to\theta>0$ and $0<r<R<\infty$, the following convergence holds as finite measures:
\[
 C_n\Pp(r\le q_nX_T^n\le R,I_n(T)\in dz)\Rightarrow
 \frac{2\log(R/r)}{\nu^2}z e^{-2\theta z/\nu^2}\mu_T(dz).
\]
\item If $t_{1,n}<t_{2,n}$ tend to $T$ and $\log(1/(t_{2,n}-t_{1,n}))/C_n\to\kappa\in(0,\infty)$, then for $\theta_1,\theta_2>0$,
\[
 \Pp(X_{t_{1,n}}^n\le e^{-\theta_1 C_n},\,X_{t_{2,n}}^n\le e^{-\theta_2 C_n})
 \longrightarrow p_{\max\{\theta_1,\theta_2,\theta_1+\theta_2-\kappa\}}(T).
\]
\item Let $\Delta_n=e^{-\kappa C_n+o(C_n)}$ with $\kappa>0$. For $\theta>0$ and $r=\min(\theta,\kappa)$,
\[
 \left(\frac1{\Delta_n}\int_T^{T+t\Delta_n}
 \ind_{\{X_s^n\le e^{-\theta C_n}\}}\,ds\right)_{0\le t\le1}
 \Rightarrow (t\Xi)_{0\le t\le1}\quad\text{in }C[0,1].
\]
The law of $\Xi$ has mass $1-p_r(T)$ at zero. Its restriction to $(0,1]$ is the image of $e^{-2rz/\nu^2}\mu_T(dz)$ under $z\mapsto e^{-2(\theta-r)z/\nu^2}$.
\end{enumerate}
\end{thm}
\begin{proof}
For the normalized Riccati equation, Proposition~\ref{p:limit} and Theorem~\ref{t:unique} establish the limit including its initial layer and uniqueness. Theorem~\ref{t:profile} gives part 1. Part 2 follows from Corollary~\ref{c:logstate} and Theorem~\ref{t:inflowmix}, and part 3 follows from Theorem~\ref{t:localannulus}. Taking total masses in Theorem~\ref{t:twotime} gives part 4. Part 5 follows from Theorem~\ref{t:occupation}. Returning to general $\nu$ divides $x_0,b$ by $\nu^2$ and gives the stated immigration rate.
\end{proof}

\begin{thm}[Shallow asymptotics and the immigration tail]\label{t:mainshallow}
Under the assumptions of Theorem~\ref{t:mainboundary}, let $B(p)=\ell_\alpha(p-\alpha)\mathrm B(\alpha,1-p)$ and $C_\alpha=2B(1-\alpha)$. There is a unique $p_*\in(1-\alpha,1)$ with $B(p_*)=C_\alpha$. Put $\beta_*=(p_*+\alpha-1)/\alpha\in(0,1)$. There is a finite positive constant $K_T^\lambda=\nu^{-2}(b\int_0^T\zeta^\lambda(s)ds+x_0(L*\zeta^\lambda)(T))$, with $\zeta^\lambda$ characterized in Theorem~\ref{t:shallowconstantlambda}, such that
\[
 p_0(T)-p_\theta(T)\sim p_0(T)K_T^\lambda\theta^{\beta_*}\quad(\theta\downarrow0),\qquad
 \mu_T((y,\infty))\sim\frac{p_0(T)K_T^\lambda(\nu^2/2)^{\beta_*}}{\Gamma(1-\beta_*)}y^{-\beta_*}\quad(y\to\infty).
\]
\end{thm}
\begin{proof}
The indicial equation and uniqueness are established in Theorem~\ref{t:shallowpower}. Theorem~\ref{t:shallowconstantlambda} gives the positive matching constant and Corollary~\ref{c:shallowexact} gives both asymptotics.
\end{proof}

\newpage
Here $\otimes$ denotes the product of measures and $\operatorname{Unif}[u,v]$ the uniform law on $[u,v]$. The law $\operatorname{Gamma}(a,b)$ has shape $a>0$, rate $b>0$ and Laplace transform $(1+w/b)^{-a}$ for $w\ge0$.

\begin{thm}[Joint local limit on polynomial windows]\label{t:mainpoly}
Use the geometric exponential-sum kernels of Proposition~\ref{p:w8kernel} and take $\nu=1$. Fix $x_0,b,\lambda\ge0$, $x_0+b>0$ and $T>0$. Let $p_*,\beta_*$ be as in Theorem~\ref{t:mainshallow}. Let $\zeta^\lambda$ be the outer linear solution of Theorem~\ref{t:shallowconstantlambda} and put $K_T^\lambda=b\int_0^T\zeta^\lambda+x_0(L*\zeta^\lambda)(T)>0$, which is the constant in Theorem~\ref{t:mainshallow} with $\nu=1$.
Set $\kappa_{\rm ker}=1/\alpha-2$, $e_n=\log C_n/C_n$, $q_n\asymp C_n^\gamma$ and $\Theta=\gamma-\kappa_{\rm ker}>0$. For every $0<r<R<\infty$,
\begin{align*}
 C_ne_n^{1-\beta_*}\Pp(r\le q_nX_T^n\le R)&\to p_0(T)K_T^\lambda\beta_*\Theta^{\beta_*-1}\log(R/r),\\
 \Law(\log(q_nX_T^n),2\Theta e_n I_n(T)\mid r\le q_nX_T^n\le R)
 &\Rightarrow \operatorname{Unif}[\log r,\log R]\otimes\operatorname{Gamma}(1-\beta_*,1).
\end{align*}
Thus the two coordinates are independent under the limiting conditional law.
\end{thm}
\begin{proof}
Theorem~\ref{t:w29lambdaprop} gives the asymptotics of differences of Laplace transforms at arguments in a fixed ratio. Inverting these differences on $[r,R]$ gives both assertions by Corollary~\ref{c:w29lambdagamma}.
\end{proof}

\section{The exponential threshold for general parameters}\label{sec:general}
This section proves the exponential threshold for general parameters. Throughout, $\nu=1$, $x_0,b,\lambda\ge0$ and $x_0+b>0$. General $\nu>0$ is recovered using $X/\nu^2$, $(x_0/\nu^2,b/\nu^2,\lambda)$ and the window $\varepsilon_n/\nu^2$. The kernel assumptions of Section~\ref{sec:setup} are imposed on every finite time interval.

\subsection{Finite-kernel Riccati equations and transforms}
\begin{lem}[Resolvent convergence and estimates]\label{l:resgen}
 Let $L(t)=t^{\alpha-1}/(\Gamma(\alpha)\Gamma(1-\alpha))$. Then $L_n\to L(t)dt$ locally weakly on $[0,\infty)$ (against compactly supported continuous functions), and $\ell_n(t)\to L(t)$ uniformly on compact subsets of $t>0$. For each fixed $S>0$ and all sufficiently large $n$,
 \[
 L_n([0,t])\le A_S t^\alpha\quad(\eta_n\le t\le S),\qquad
 m_n(0)\le\Lambda_n^2,\qquad \liminf_n m_n(T)/C_n>0.
 \]
\end{lem}
\begin{proof}
 The first-kind resolvent identity $k_n*L_n=1$ gives $\widehat L_n(z)=1/(z\widehat k_n(z))$; see \cite[Chapter 5]{GLS}. After combining repeated rates, $\widehat k_n(z)=\sum_j w_{n,j}/(z+\lambda_{n,j})$ has simple zeros $-\rho_j$ interlacing its poles, by strict decrease on each interval between poles. Its reciprocal gives the rational identity $\widehat m_n(z)=z+d_n-C_n/\widehat k_n(z)$, with $d_n=\sum_j w_{n,j}\lambda_{n,j}/C_n$. The polynomial part vanishes by expansion at infinity and the residues at $-\rho_j$ are $-C_n/\widehat k_n'(-\rho_j)>0$. Thus $m_n$ is a nonnegative nonincreasing exponential sum (zero for one factor). The residues of $\widehat L_n$ at $-\rho_j$ and at zero are positive, and its constant part is $1/C_n$. In particular $\ell_n$ is nonnegative and nonincreasing, and $m_n=-C_n\ell_n'$. From $k_n\le k$ and pointwise convergence, $\widehat L_n(z)\to 1/(\Gamma(1-\alpha)z^\alpha)=\widehat L(z)$. Mass on compact sets is uniformly bounded by the Laplace transforms. The tails vanish when identifying the transform of a subsequential limit, by $\int_R^\infty e^{-zt}L_n(dt)\le e^{-zR/2}\widehat L_n(z/2)$. Uniqueness of Laplace transforms identifies the limit as $L(t)dt$. Bounding the nonincreasing densities by left and right interval averages gives, at each $t>0$, $\ell_n(t)\to L(t)$; continuity of the limit and monotonicity yield local uniform convergence.
 Taking $z=1/t$ gives
 \[
 L_n([0,t])\le e\widehat L_n(1/t)\le \frac{e^2t}{\int_0^t k_n(s)ds}\le \frac{e^2}{k_n(t)}\le A_S t^\alpha.
 \]
 Differentiating $k_n'=-d_n k_n+m_n*k_n$ at zero gives $m_n(0)=k_n''(0)/C_n-d_n^2$, a weighted variance of the rates, so $m_n(0)\le\Lambda_n^2$. Finally,
 \[
 \frac{m_n(T)}{C_n}\ge\frac{\ell_n(T)-\ell_n(2T)}{T}\longrightarrow\frac{L(T)-L(2T)}{T}>0
 \]
 gives the last claim.
\end{proof}

\begin{lem}[Riccati comparison and the finite-kernel transform]\label{l:affgen}
 For fixed $n,q>0$ there is a unique nonnegative continuous solution $\phi_{n,q}^\lambda$, nondecreasing in $q$ and nonincreasing in $\lambda$. Moreover,
 \begin{align}
 \phi_{n,q}^\lambda &=qk_n-k_n*(\lambda\phi_{n,q}^\lambda+(\phi_{n,q}^\lambda)^2/2),\notag\\
 J_{n,q}^\lambda&=L_n*\phi_{n,q}^\lambda=q-\int_0^t(\lambda\phi_{n,q}^\lambda+(\phi_{n,q}^\lambda)^2/2)ds\ge0,\label{eq:ric}\\
 \E e^{-qX_T^n}&=\exp(-x_0J_{n,q}^\lambda(T)-b U_{n,q}^\lambda(T)),\quad U_{n,q}^\lambda(t)=\int_0^t\phi_{n,q}^\lambda(s)ds.\notag
 \end{align}
\end{lem}
\begin{proof}
 We suppress subscripts. The equivalent differential equation is
 \[
 \phi'=-(d+\lambda C)\phi+m*\phi-C\phi^2/2,\qquad \phi(0)=qC.
 \]
 Auxiliary variables for the finite exponential sum give a locally Lipschitz ODE system. Nonnegativity follows from integrating-factor comparison under $m\ge0$ (iteration of a positive integral operator on short intervals). The integral equation gives $0\le\phi\le qk_n$ and hence global continuation. The difference of two solutions has a linear instantaneous coefficient and a nonnegative memory kernel. The initial difference is nonnegative, or the forcing in the difference of solutions at smaller $\lambda$ and larger $\lambda$ is nonnegative; the same comparison proves monotonicity. Convolution with $L_n$ yields the formula for $J$.

 The transform is derived directly for finite kernels. Put $F=\lambda\phi+\phi^2/2$ and substitute $qk_n=\phi+k_n*F$ into the Volterra equation. Deterministic and stochastic Fubini yield
 \[
 qX_T^n=x_0\bigl(q-\textstyle\int_0^T F\bigr)+b\int_0^T\phi
 +\int_0^T\phi(T-s)\sqrt{X_s^n}\,d\mathcal W_s+\tfrac12\int_0^T\phi(T-s)^2 X_s^n ds.
 \]
 Stochastic Fubini is justified by bounded deterministic coefficients and finite moments for the fixed kernel and fixed $q,T$; see Lemma~\ref{l:weakstability} for fixed-kernel solvability and moment estimates. The negative exponential of the last two terms is the stochastic exponential $\mathcal E(-\int\phi(T-s)\sqrt{X_s^n}d\mathcal W_s)_T$. To verify that it has mean one, stop when quadratic variation reaches $K$; the stopped exponential satisfies Novikov's condition. Under the corresponding equivalent measure the drift in \eqref{eq:cont} acquires $-C_n\phi(T-s)X_s^n$ before stopping. For fixed $n,q,T$ the coefficient is bounded and the memory kernel integrable. Localization, BDG and Gronwall give $\E_{Q_K}\sup_{s\le T}|X_s^n|^2\le K_{n,q,T}$ uniformly in the stopping level $K$ (the squared drift is bounded by a constant times $1+\sup_{u\le s}|X_u^n|^2$ and the squared diffusion by $C_n^2 X_s^n$). Thus the probability under $Q_K$ of stopping by $T$ is $O(K^{-1})$. On the event of no stopping, the stopped and original exponentials coincide; letting $K\to\infty$ gives mean one. Exponentiating gives~\eqref{eq:ric}.
\end{proof}
\begin{lem}[Weak existence, finite-kernel strong solvability and stability]\label{l:weakstability}
For every admissible kernel sequence, $X^n$ is pathwise unique and strongly solvable, and $X^n\Rightarrow X$ in the topology of uniform convergence on compact time intervals, where $X$ is the unique-in-law nonnegative continuous weak solution with kernel $k$.
\end{lem}
\begin{proof}
Theorem 6.1(i) of \cite{ALP} gives nonnegative continuous weak solutions and uniqueness in law for $k_n$ and $k$. Its kernel assumptions are (2.5) and (3.4) for every shifted kernel $K(\cdot+h)$, $0\le h\le1$, and its coefficient assumption (6.1) reduces here to $b\ge0$. Example 6.2 of \cite{ALP} verifies the shifted-kernel condition for every nonzero completely monotone kernel satisfying (2.5). Indeed, these kernels are positive, continuous on $(0,\infty)$, nonincreasing and locally square integrable. Their first-kind resolvents are nonnegative: $L_n=C_n^{-1}\delta_0+\ell_n(t)dt$ by Lemma~\ref{l:resgen}, with $\ell_n$ nonincreasing, and $L(t)dt$ for the power kernel. In particular $r\mapsto L_n([r,r+h])$ and its counterpart for $L$ are nonincreasing for each $h>0$. Thus the resolvent monotonicity condition in the affine Volterra existence theorem holds, including at $r=0$ for the finite kernels. The constant input $x_0\ge0$ and the coefficients $b-\lambda x$ and $\nu\sqrt{x}$ satisfy the nonnegative-state conditions of that theorem. For the kernels $k_n$, we have
\[
 \int_0^h k_n(u)^2du+\int_0^S(k_n(u+h)-k_n(u))^2du\le 2\int_0^h u^{-2\alpha}du=O(h^{2H}),
\]
and the same holds for $k$. The second term is bounded using monotonicity and $(a-b)^2\le a^2-b^2$ for $a\ge b\ge0$. For fixed $n$, the resolvent representation \eqref{eq:cont} and Tanaka's formula (zero local time of the difference by the square-root modulus) bound the expected absolute difference of two solutions driven by the same Brownian motion by a constant times the integral of its past values. Gronwall's inequality gives pathwise uniqueness. The finite exponential memory can be included as finitely many auxiliary coordinates with deterministic linear dynamics, so the usual Yamada--Watanabe theorem applies to this finite-dimensional SDE.

We first establish tightness of the state paths. Nonnegativity and the sign of the mean-reversion term imply $\E X_t^n\le x_0+b\int_0^t k(s)ds$. More generally, for $p\ge2$, the Volterra representation and nonnegativity give $X_t^n\le x_0+b\int_0^t k_n+\nu\int_0^t k_n(t-s)\sqrt{X_s^n}\,d\mathcal W_s$. The BDG inequality and weighted Jensen bound $M_p=\sup_{t\le S}\E|X_t^n|^p$ by $K_{S,p}(1+M_p^{1/2})$, with constants independent of $n$ since $\int_0^S k_n^2\le\int_0^S k^2$. Fixed-kernel moments are finite by the finite-dimensional SDE moment estimates. Hence $M_p$ is uniformly bounded. The increment bound above, BDG and H\"older's inequality for the drift yield $\E|X_t^n-X_s^n|^p\le K|t-s|^{pH}$ on bounded intervals. Taking $pH>1$ gives tightness in continuous-path space.

Along a weakly convergent subsequence, the resolvent convolution identity gives the continuous martingale
\[
 M_t^n=(L_n*(X^n-x_0))(t)-\int_0^t(b-\lambda X_s^n)ds,
 \qquad \langle M^n\rangle_t=\nu^2\int_0^tX_s^n ds.
\]
The convolution converges uniformly on compact intervals under a Skorokhod representation: extend $X-x_0$ continuously by zero at negative times, use local uniform convergence of paths, bounded resolvent masses and local weak convergence from Lemma~\ref{l:resgen}. The translated continuous test functions are uniformly equicontinuous. Uniform moments and BDG ensure uniform integrability of the martingale identities for $M^n$ and $(M^n)^2-\langle M^n\rangle$. Passing to the limit against bounded continuous functions of the past path proves that $M$ is a martingale in the limiting natural filtration with bracket $\nu^2\int_0^\cdot X_s ds$. On an extension with an independent Brownian motion $W$, define $\widetilde{\mathcal W}_t=\int_0^t\ind_{\{X_s>0\}}(\nu\sqrt{X_s})^{-1}dM_s+\int_0^t\ind_{\{X_s=0\}}dW_s$, interpreting the first integrand as zero at $X_s=0$. The two terms are orthogonal continuous local martingales with total bracket $t$. L\'evy's characterization gives a Brownian motion $\widetilde{\mathcal W}$, and the bracket of $M-\nu\int\sqrt{X}\,d\widetilde{\mathcal W}$ vanishes. Convolving the resolvent identity with $k$ and using stochastic Fubini, justified by the local $L^2$ kernel bound and first moments, recovers the Volterra equation. Theorem 6.1(i)--(ii) of \cite{ALP} identifies the law of every limit. In particular, the transform formula (4.7) in part (ii), with the unique Riccati solution of their Lemma 6.3, determines the Laplace functionals for continuous nonpositive test functions. Approximating point masses in time determines all finite-dimensional Laplace transforms, and continuity determines the path law. This is the continuous-path version of the weak stability mechanism in \cite{ACLP}. No strong solution of the rough equation is needed.
\end{proof}

\begin{lem}[Fixed-argument kernel stability and the maximal solution]\label{l:ric}
 For fixed $q>0$, $\phi_{n,q}^\lambda\to\phi_q^\lambda$ in $L^2[0,T]$ and locally uniformly on $(0,T]$. Moreover,
 \[
 0\le\phi_q^\lambda\le\phi_q^0\le qk,\qquad 0\le\phi_q^0-\phi_q^\lambda\le\lambda k*\phi_q^\lambda.
 \]
 The maximal solution $\phi_\infty^\lambda=\lim_{q\uparrow\infty}\phi_q^\lambda$ satisfies
 \begin{equation}\label{eq:riclower}
 C_\alpha t^{\alpha-1}-\lambda C_\alpha\pi/\sin(\pi\alpha)\le\phi_\infty^\lambda(t)\le C_\alpha t^{\alpha-1}
 \end{equation}
 almost everywhere. The limiting atom is given by
 \begin{equation}\label{eq:atomgen}
 p_0(T)=\exp[-x_0(L*\phi_\infty^\lambda)(T)-b\int_0^T\phi_\infty^\lambda(s)ds]>0.
 \end{equation}
\end{lem}
\begin{proof}
 For fixed $q$ the $L^1$ norm of $F_n=\lambda\phi_{n,q}^\lambda+(\phi_{n,q}^\lambda)^2/2$ is uniformly bounded. Since $k_n\to k$ in $L^1[0,S]$, the $L^1$ translation continuity of $k_n*F_n$ extended by zero on $[0,S]$ is uniform. Thus $\phi_{n,q}^\lambda$ is relatively compact in $L^1[0,S]$. Along an almost-everywhere convergent subsequence, $0\le\phi_{n,q}^\lambda\le qk\in L^2$ implies strong $L^2$ convergence, allowing passage to the limit in the integral equation. For two solutions $u,v\le qk$, Young's and Cauchy--Schwarz inequalities give
 \[
 \|u-v\|_{L^2[0,t]}\le\|k\|_{L^2[0,t]}(\lambda\sqrt t+q\|k\|_{L^2[0,t]})\|u-v\|_{L^2[0,t]}.
 \]
 The prefactor tends to zero as $t\downarrow0$, so the solutions agree on a short initial interval. Once they agree up to $t_0>0$, the common history cancels in the difference equation. Since $qk$ is bounded on $[t_0,T]$, we can repeat the estimate on successive intervals of a fixed small length. Uniqueness and relative compactness thus give convergence of the full sequence in $L^2[0,T]$.

 For local uniform convergence on $[a,T]$, $a>0$, note that complete monotonicity gives $|k_n'(t)|\le 2 k_n(t/2)/(et)\lesssim t^{-1-\alpha}$. In the convolution $k_n*F_n$, the portion with $s\le a/2$ is equicontinuous by this derivative bound and the uniform $L^1$ bound on $F_n$. On $s\ge a/2$ the functions $F_n$ are uniformly bounded, and translation of the decreasing kernel is bounded in $L^1$ by $2\int_0^h k_n(s)ds\lesssim h^{1-\alpha}$. The same derivative bound applies to $qk_n$. Equicontinuity and the already established $L^2$ convergence imply local uniform convergence. Comparison passes to the limit, and dropping the nonnegative difference of squares in the difference equation gives the upper bound $\lambda k*\phi_q^\lambda$. For the pure power kernel, \cite[Theorem 3.2(b)]{FGW} gives $\phi_\infty^0=C_\alpha t^{\alpha-1}$. In their equation (3.2), take fractional order $\varrho=1-\alpha$, kernel $k/\Gamma(\varrho)$, initial argument $u=q\Gamma(\varrho)$, linear coefficient zero and squared diffusion coefficient $\sigma^2=\Gamma(\varrho)$. Then $V_u=\phi_q^0$ by uniqueness, and their Theorem 3.2(b) gives the maximal solution with coefficient $2\Gamma(1-\varrho)/(\sigma^2|\Gamma(1-2\varrho)|)$. Their explicit constant becomes $C_\alpha=2(1-2\alpha)\Gamma(\alpha)/(\Gamma(2\alpha)\Gamma(1-\alpha))=2\ell_\alpha(1-2\alpha)\mathrm B(\alpha,\alpha)$; the beta integral $k*t^{\alpha-1}=\pi/\sin(\pi\alpha)$ yields~\eqref{eq:riclower}.

 For fixed $q$, convergence $J_{n,q}^\lambda(T)\to q-\int_0^T(\lambda\phi_q^\lambda+(\phi_q^\lambda)^2/2)$ follows from strong $L^2$ convergence. The limit equals $L*\phi_q^\lambda$ by the resolvent identity or convolution of measures. The function $L*\phi_q^\lambda$ is continuous at positive times: truncate $\phi$ near zero in $L^1$ and use boundedness of $\phi$ away from zero and $L^1$ translation continuity of $L$. Thus equality holds at each time. By $X^n\Rightarrow X$ and~\eqref{eq:ric} we obtain the limiting fixed-argument transform. Taking $q\uparrow\infty$ and applying monotone convergence gives~\eqref{eq:atomgen}. The bound $\phi_\infty^\lambda\le C_\alpha t^{\alpha-1}$ and the beta integral with $L$ ensure finiteness at every $T>0$.
\end{proof}

\subsection{The initial layer and subexponential windows}
\begin{lem}[Initial-layer mass and dyadic estimates]\label{l:layergen}
 Let $q_n\to\infty$, $\log q_n/C_n\to\theta\in[0,\infty)$ and $u_n=\phi_{n,q_n}^\lambda,U_n=\int_0^\cdot u_n,J_n=L_n*u_n$. Then $U_n(\eta_n)\to2\theta$. On each finite time interval there are constants $A,D$ such that
 \begin{equation}\label{eq:dyad}
 \int_t^{2t}u_n^2\le4At^{\alpha-1}U_n(t),\qquad U_n(t)\le(\sqrt{U_n(\eta_n)}+Dt^{\alpha/2})^2\quad(t\ge\eta_n).
 \end{equation}
\end{lem}
\begin{proof}
 Put $\tilde d_n=d_n+\lambda C_n$ and $\tilde d_n\eta_n=O(1)$. By $m_n*u_n\ge0$, comparison with $y'=-\tilde d_n y-C_n y^2/2$, $y(0)=q_n C_n$ yields
 \[
 U_n(\eta_n)\ge\frac2{C_n}\log\left(1+\frac{q_n C_n^2}{2\tilde d_n}(1-e^{-\tilde d_n\eta_n})\right).
 \]
 The right-hand side tends to $2\theta$ (both $\eta_n$ and $\tilde d_n$ are polynomial scales). For the upper bound fix $M>2\theta$ and, until $U_n$ reaches $M$, use $m_n*u_n\le\Lambda_n^2 M$. Adding the constant $\Lambda_n\sqrt{2M/C_n}$ to $y_0(t)=q_n C_n/(1+q_n C_n^2t/2)$ gives a supersolution of $u_n'\le-C_nu_n^2/2+\Lambda_n^2 M$. Integrating up to the minimum of the stopping time and $\eta_n$ gives the upper bound
 \[
 \frac2{C_n}\log(1+q_n C_n^2\eta_n/2)+\eta_n\Lambda_n\sqrt{2M/C_n}\to2\theta<M.
 \]
 Stopping does not occur, proving the initial-layer limit.
 Integrating $J_n'=-\lambda u_n-u_n^2/2\le-u_n^2/2$ over $[t,2t]$ gives $\int_t^{2t}u_n^2\le2(J_n(t)-J_n(2t))$. Since $J_n$ is nonnegative and nonincreasing,
 \[
 \int_t^{2t}u_n^2\le2J_n(t)\le\frac4t\int_{t/2}^t J_n(s)ds
 \le4At^{\alpha-1}U_n(t).
 \]
 The final inequality follows from Lemma~\ref{l:resgen} and Tonelli. By Cauchy--Schwarz, $U_n(2t)-U_n(t)\le 2\sqrt A\,t^{\alpha/2}\sqrt{U_n(t)}$. Completing the square gives $\sqrt{U_n(2t)}\le\sqrt{U_n(t)}+\sqrt A\,t^{\alpha/2}$. Iterate dyadically from $\eta_n$, bounding any $t$ by the next dyadic point (choose the constants up to $2S$).
\end{proof}
\begin{cor}[Uniform Riccati mass for bounded exponential depth]\label{c:uniformricmass}
For every $S,M>0$ and fixed $\lambda\ge0$ there is $K_{S,M}<\infty$ such that, for all sufficiently large $n$,
\[
 \sup_{0\le q\le e^{M C_n}}\int_0^S\phi_{n,q}^\lambda(t)dt\le K_{S,M}.
\]
In the unnormalized equation $v'=-(d_n+\lambda C_n)v+m_n*v-\nu^2 C_n^2 v^2/2$, $v(0)=q$, it follows that $\sup_{0\le q\le e^{M C_n}}\int_0^S v(t)dt\le K_{S,M,\nu}/C_n$.
\end{cor}
\begin{proof}
By monotonicity in the initial argument (Lemma~\ref{l:affgen}) the supremum in the normalized equation is attained at $q_n=e^{M C_n}$. Lemma~\ref{l:layergen} bounds $U_n(\eta_n)$ and then $U_n(S)$ uniformly. For the second assertion use $v=\phi_{n,\nu^2q}^\lambda/(\nu^2 C_n)$ and apply the first assertion with $M+1$, since $\nu$ is fixed. The zero argument gives the zero solution.
\end{proof}

\begin{lem}[Weighted comparison]\label{l:weighted}
 Let $0<T<\infty$, $z\ge0$, $z\in L^1([0,T])$ and $\int_0^t z\le Kt^\beta$ (for sufficiently small $t>0$, $\beta>0$). Assume $c\ge0$ is locally bounded at positive times and $D_Lz=(L*z)'\le-cz$ in $\mathcal D'(0,T)$. Suppose that for some $T_1\in(0,T)$ and $c_*>0$, $c(t)\ge c_*t^{\alpha-1}$ on $(0,T_1]$. If there exists $\max(0,1-\alpha-\beta)<p<1-\alpha$ such that
 \[
 A(p):=\frac{p\Gamma(1-\alpha-p)}{\Gamma(1-\alpha)\Gamma(1-p)}<c_*
 \]
 then $z=0$ a.e. on $(0,T)$ (including endpoints if continuous).
\end{lem}
\begin{proof}
 Integrability $I=\int_0^{T_1}z(s)s^{\alpha+p-1}ds<\infty$ follows from the near-zero dyadic sum $\sum_j2^{-j(\alpha+p+\beta-1)}$. For $0<\varepsilon<T_1$ multiply $(t^p-\varepsilon^p)^+$ by a smooth nonincreasing cutoff equal to one up to $T_1$ and zero near $T$. This compactly supported Lipschitz test is admissible by mollification, since $L*z$ and $cz$ are locally integrable and the mollified derivatives are uniformly bounded for fixed $\varepsilon$. The distributional inequality bounds the integral of $cz$ against the test by that of $L*z$ against its derivative. The derivative of the cutoff contributes a nonpositive term. Discard this term and restrict the left side to $(0,T_1)$. For fixed $\varepsilon$, take cutoffs decreasing to $\ind_{[0,T_1]}$. On the right, $p t^{p-1}(L*z)(t)$ is integrable on $[\varepsilon,T]$ since $L,z\in L^1(0,T)$. Dominated convergence therefore leaves only $\varepsilon<t<T_1$. The convolution at such $t$ uses only $s\le t$, so values of $z$ beyond $T_1$ make no contribution. Letting $\varepsilon\downarrow0$ and using Tonelli gives
 \[
 c_*I\le\int_0^{T_1}c(s)z(s)s^p ds
 \le\int_0^{T_1}z(s)\int_s^\infty L(t-s)p t^{p-1}dt\,ds=A(p)I.
 \]
 The inner integral equals $A(p)s^{\alpha+p-1}$ by $t=s/u$ and the beta integral. Hence $I=0$. Since $L*z$ is nonnegative, distributionally nonincreasing and zero on an initial interval, it vanishes everywhere. The conclusion follows from $L>0$. The comparison is confined to the finite interval.
\end{proof}
\begin{lem}[Weighted Laplace transforms and shrinking windows]\label{l:laplacewindow}
 Let $Z_n,G_n$ be nonnegative random variables ($\E G_n<\infty$), with window $a_n\to0$, $C_n\to\infty$, $\omega_n=\log(1/a_n)$ and $\omega_n/C_n\to\theta\in[0,\infty)$. For every $q>0$,
 \begin{equation}\label{eq:weightedsandwich}
 \E[G_ne^{-qZ_n}]-e^{-qa_n}\E G_n\le\E[G_n\ind_{\{Z_n\le a_n\}}]\le e^{qa_n}\E[G_ne^{-qZ_n}].
 \end{equation}
 In particular, if $0\le G_n\le1$, set $d_n^*=\min(\sqrt{C_n},\omega_n/2)$ and $q_n^\pm=a_n^{-1}e^{\pm d_n^*}$; both arguments diverge and $\log q_n^\pm/C_n\to\theta$. If both weighted transforms tend to the same $P$, the weighted window probability tends to $P$; one-sided estimates follow similarly. For $\theta>0$, bracket using fixed $0<\delta<\theta$ and $q_n^\pm=e^{(\theta\pm\delta)C_n}$, and let $\delta\downarrow0$ if the limiting function is continuous in depth. Conversely, if the window limit exists for every positive depth and is continuous, the weighted transform has the same limit at that depth ($G_n\le1$).
\end{lem}
\begin{proof}
 Multiply the pointwise inequalities $e^{-qZ_n}\le\ind_{\{Z_n\le a_n\}}+e^{-qa_n}$ and $\ind_{\{Z_n\le a_n\}}\le e^{qa_n}e^{-qZ_n}$ by the nonnegative weight. Then $q_n^-a_n\to0$ and $q_n^+a_n\to\infty$. For the converse fix the argument and use the same inequalities with window depths $\theta\pm\delta$.
\end{proof}
\begin{lem}[Subexponential transform limit]\label{l:subgen}
 If $q_n\to\infty$ and $\log q_n=o(C_n)$, then for each $T>0$,
 \[
 U_n(T)\to\int_0^T\phi_\infty^\lambda,\qquad J_n(T)\to(L*\phi_\infty^\lambda)(T).
 \]
\end{lem}
\begin{proof}
 By Lemma~\ref{l:layergen} subsequential limits have no atom at zero; $u_n(t)dt\Rightarrow\psi(t)dt$, $L^2_{\mathrm{loc}}(0,\infty)$ weakly, and $\int_0^t\psi\le D^2t^\alpha$ (with $D$ depending on the finite interval). Comparison with fixed $Q$ and Lemma~\ref{l:ric} give $\psi\ge\phi_\infty^\lambda$. Convolution of measures converges by integrating the compactly supported continuous function $f(s+r)$ against the product measures. Integrate the equation for $J_n'$ against nonnegative smooth compactly supported tests and use weak lower semicontinuity of the square term to obtain
 \[
 (L*\psi)'\le-\lambda\psi-\psi^2/2\quad\text{in }\mathcal D'(0,\infty).
 \]
 On the other hand, writing the resolvent identity at fixed $q$ as $q\uparrow\infty$ gives $(L*\phi_\infty^\lambda)'=-\lambda\phi_\infty^\lambda-(\phi_\infty^\lambda)^2/2$. This follows by domination $L^1$ near zero using the bound in~\eqref{eq:riclower} and domination of the square term away from zero. Letting $z=\psi-\phi_\infty^\lambda\ge0$ gives $(L*z)'\le-\phi_\infty^\lambda z\le0$.

 From \eqref{eq:riclower} we obtain $\phi_\infty^\lambda\ge3C_\alpha t^{\alpha-1}/4$ on a short interval. Since $A(1-2\alpha)=C_\alpha/2$, choose $p\in(1-2\alpha,1-\alpha)$ sufficiently close to its left endpoint. Apply Lemma~\ref{l:weighted} with $\beta=\alpha$ and $c=\phi_\infty^\lambda$ to obtain $z=0$. Uniqueness of subsequential limits and absence of atoms at endpoints imply convergence of $U_n(T)$.

 Convolution of measures yields $J_n(t)dt\Rightarrow (L*\phi_\infty^\lambda)(t)dt$. The limiting density is continuous at positive times (truncate near zero in $L^1$ and use bounded $\phi_\infty^\lambda$ away from zero together with $L^1$ translation continuity of $L$). Since $J_n$ is nonincreasing, bracket $J_n(T)$ by left and right interval averages and send the interval width to zero.
\end{proof}

\subsection{Positive finite depths: additional loss from memory}
\begin{lem}[Positive contribution from the initial layer to positive times]\label{l:strictgen}
 Let $\log q_n/C_n\to\theta>0$. For fixed $T>0$ and $t_0=T/2$ there exists $\kappa>0$ independent of $Q$ such that for every fixed $Q>0$ and sufficiently large $n$,
 \[
 z_n:=\phi_{n,q_n}^\lambda-\phi_{n,Q}^\lambda\ge g,\qquad g(t)=\kappa(t-t_0)^+,\quad 0\le t\le T.
 \]
 Consequently, with $\Delta=\int_0^T g(s)ds>0$ and $\widetilde\Delta=(L*g)(T)>0$,
 \begin{align}
 \liminf_n U_n(T)&\ge\int_0^T\phi_\infty^\lambda+2\theta+\Delta,\notag\\
 \liminf_n J_n(T)&\ge(L*\phi_\infty^\lambda)(T)+2\theta L(T)+\widetilde\Delta.\label{eq:strictgen}
 \end{align}
\end{lem}
\begin{proof}
 Put $v_n=\phi_{n,Q}^\lambda$. Since $q_n\ge Q$, $z_n\ge0$. Lemma~\ref{l:layergen} and $\int_0^{\eta_n}v_n\le Q\int_0^{\eta_n} k\to0$ imply $\int_0^{\eta_n}z_n\to2\theta$. By Lemma~\ref{l:resgen} and monotonicity of $m_n$, for some $c_T>0$ and sufficiently large $n$, $m_n(T)/C_n\ge c_T$. Hence on $t\in[t_0,T]$,
 \[
 \frac1{C_n}\int_0^{\eta_n}m_n(t-s)z_n(s)ds\ge c_T\theta.
 \]
 On the other hand, $v_n\le\phi_{n,Q}^0$, and Lemma~\ref{l:ric} give $v_n\le V:=C_\alpha t_0^{\alpha-1}+1$ on $[t_0,T]$ (the threshold for $n$ may depend on $Q$). Let $A_T$ bound $L_n([0,T])$. Since $g(0)=0$, we have $(L_n*g)'=L_n*g'$ almost everywhere. Using $d_n=C_n\ell_n(0)$ and $m_n=-C_n\ell_n'$ gives
 \[
 C_n^{-1}(g'+d_ng-m_n*g)=g'/C_n+\ell_n*g'\le\kappa A_T.
 \]
 Choose $\kappa>0$ so that $\kappa A_T+(\lambda+V)\kappa T+\kappa^2T^2/2<c_T\theta$. The difference equation is
 \[
 z_n'=-(d_n+\lambda C_n)z_n+m_n*z_n-C_nv_nz_n-C_nz_n^2/2.
 \]
 The function $w=z_n-g$ is nonnegative on $[0,t_0]$. On $[t_0,T]$,
 \[
 w'+(d_n+\lambda C_n+C_nv_n+C_n(z_n+g)/2)w=\int_{t_0}^t m_n(t-s)w(s)ds+H_n(t).
 \]
 Here the forcing is
 \begin{align*}
 H_n(t)={}&\int_0^{t_0}m_n(t-s)w(s)\,ds+(m_n*g)(t)-g'(t)\\
 &-(d_n+\lambda C_n+C_nv_n(t))g(t)-\tfrac{C_n}{2}g(t)^2.
 \end{align*}
 Since $g=0$ on $[0,t_0]$, the first term is at least $c_T\theta C_n$ for sufficiently large $n$. The remaining terms are bounded below by $-C_n[\kappa A_T+(\lambda+V)\kappa T+\kappa^2T^2/2]$. The choice of $\kappa$ gives $H_n>0$ almost everywhere. The integrating-factor formula and iteration of the nonnegative Volterra kernel yield $w\ge0$.

 The initial layer $[0,\eta_n]$ and the support of $g$ are disjoint. Thus $U_n(T)-\int_0^T v_n\ge\int_0^{\eta_n}z_n+\Delta$. Similarly $J_n(T)-(L_n*v_n)(T)\ge\ell_n(T)\int_0^{\eta_n}z_n+(L_n*g)(T)$. As $n\to\infty$ use convergence for fixed $Q$ and Lemma~\ref{l:resgen} ($g$ is continuous, $g(0)=0$). Finally let $Q\uparrow\infty$ and apply monotone convergence. Since $\kappa$ does not depend on $Q$, we obtain~\eqref{eq:strictgen}.
\end{proof}

\begin{thm}[Sharp exponential threshold for general parameters]\label{t:general}
 Under the kernel assumptions of Section~\ref{sec:setup}, let $x_0,b,\lambda\ge0$ and $x_0+b>0$ ($\nu=1$). For any $T>0$ and positive window $\varepsilon_n\to0$, put $R_n=\Pp(X_T^n\le\varepsilon_n)/p_0(T)$ and $\theta_n=\log(1/\varepsilon_n)/C_n$. Then
 \[
 R_n\to1\iff\theta_n\to0,\qquad R_n\to0\iff\theta_n\to\infty.
 \]
 In the case $\theta_n\to\theta\in(0,\infty)$,
 \begin{align*}
 0<r_-(\theta,T)&\le\liminf R_n\le\limsup R_n\le r_+(\theta,T)<1,\\
 r_-(\theta,T)&=\frac{\exp[-(b+2x_0AT^{\alpha-1})(\sqrt{2\theta}+DT^{\alpha/2})^2]}{p_0(T)},\\
 r_+(\theta,T)&=\exp[-2\theta(b+x_0 L(T))-b\Delta-x_0\widetilde\Delta].
 \end{align*}
 Here $A,D$ are the constants of Lemma~\ref{l:layergen}, and $\Delta,\widetilde\Delta>0$ are those of Lemma~\ref{l:strictgen}.
\end{thm}
\begin{proof}
 Apply Lemma~\ref{l:laplacewindow}. In the subexponential case Lemma~\ref{l:subgen} and the transform give convergence of both transforms to $p_0(T)$. At positive finite depth use $q_n^-$ for the upper bound, applying~\eqref{eq:strictgen} and~\eqref{eq:atomgen}. For the lower bound use $q_n^+$. Lemma~\ref{l:layergen} together with
 \[
 J_n(T)\le\frac2T\int_{T/2}^T J_n(s)ds\le2AT^{\alpha-1}U_n(T)
 \]
 gives $r_-$. Since $b+x_0L(T)>0$, $r_+<1$.

 If $\theta_n\to\infty$, compare to the window $e^{-aC_n}$ for every fixed $a>0$ and let $\limsup R_n\le e^{-2a(b+x_0L(T))}$ and $a\uparrow\infty$. Necessity follows by subsequence extraction on the extended half-line $[0,\infty]$. If $R_n\to1$, subsequences of positive or infinite depth are excluded; if $R_n\to0$, finite-depth subsequences are excluded.
\end{proof}
 We next identify the full finite-positive-depth profile.

\section{The full continuous-time profile}\label{sec:profile}
 We continue with the same general parameters as above (normalization $\nu=1$).
 Let $u_n=\phi_{n,q_n}^{\lambda}$, $U_n(t)=\int_0^t u_n(s)ds$ and $J_n=L_n*u_n$. We use Lemmas~\ref{l:resgen}--\ref{l:subgen} in the following form.
\begin{align}
 u_n'&=-(d_n+\lambda C_n)u_n+m_n*u_n-C_n u_n^2/2,\quad u_n(0)=q_n C_n,\label{eq:ode}\\
 J_n'&=-\lambda u_n-u_n^2/2,\quad J_n\ge0,\quad u_n\ge0,\label{eq:J}\\
 \E e^{-q_n X_T^n}&=\exp[-x_0 J_n(T)-b U_n(T)].\label{eq:aff}
\end{align}
 $q\mapsto\phi_{n,q}^\lambda$ is nondecreasing. $L_n\to L(t)dt$ converges locally weakly, $\ell_n\to L$ uniformly on compact subsets of positive times. $L_n([0,t])\le A_S t^\alpha$ ($\eta_n\le t\le S$), and $m_n$ is nonincreasing. If $q_n\to\infty$ and $\log q_n/C_n\to\theta\in[0,\infty)$, then
\begin{equation}\label{eq:prior}
 U_n(\eta_n)\to2\theta,\qquad
 U_n(t)\le(\sqrt{U_n(\eta_n)}+D_S t^{\alpha/2})^2\quad (\eta_n\le t\le S).
\end{equation}
 When $\theta=0$ use the limits $U_n(T)\to\int_0^T\phi_\infty^\lambda$ and $J_n(T)\to(L*\phi_\infty^\lambda)(T)$ from Lemma~\ref{l:subgen}. Here $\phi_\infty^\lambda$ is the maximal Riccati solution identified in Lemma~\ref{l:ric}, and $p_0(T)=\exp[-x_0(L*\phi_\infty^\lambda)(T)-b\int_0^T\phi_\infty^\lambda]>0$. We now identify the finite-positive-depth limit.
\subsection{Local compactness at positive times}
\begin{lem}[Local bounds from the resolvent]\label{l:bound}
 Under $q_n\to\infty$ and $\log q_n/C_n\to\theta\in[0,\infty)$, for every $0<\delta<S$ the functions $u_n$ are uniformly bounded and equicontinuous on $[\delta,S]$.
\end{lem}
\begin{proof}
 By $k_n*L_n=1$ we have $k_n*J_n=U_n$. For fixed $0<a<t$ differentiation and integration by parts give
 \begin{equation}\label{eq:split}
 u_n(t)=\int_0^a k_n'(t-s)J_n(s)ds+k_n(t-a)J_n(a)+\int_a^t k_n(t-s)J_n'(s)ds.
 \end{equation}
 From $k_n'\le0$, $J_n\ge0$ and $J_n'\le0$ we have $0\le u_n(t)\le k_n(t-a)J_n(a)$. Monotonicity and Tonelli also yield
 \[
 J_n(a)\le\frac2a\int_{a/2}^a J_n(s)ds\le\frac2a L_n([0,a])U_n(a),\qquad
 \int_0^a J_n(s)ds\le L_n([0,a])U_n(a).
 \]
 By (\ref{eq:prior}) these are uniformly bounded for fixed $a>0$. Taking $a=\delta/2$ gives a uniform bound for $u_n$ on $[\delta,S]$. The same estimate applies to $[a,S]$, and (\ref{eq:J}) gives a uniform absolute bound for $J_n'$ on the same interval.
 Complete monotonicity and $k_n\le k$ imply, for any $v>0$, $|k_n^{(j)}(v)|\le K_j v^{-j} k_n(v/2)$ ($j=1,2$; apply $x^j e^{-x/2}\le K_j$ to each exponential). Thus the first two terms in (\ref{eq:split}) are uniformly Lipschitz on $[\delta,S]$. The third is the convolution of the bounded function $J_n'\ind_{[a,S]}$ extended by zero with $k_n\ind_{(0,S+1)}$. The latter converges in $L^1(\R)$, giving uniform translation continuity and hence equicontinuity of the third term.
\end{proof}
\begin{prop}[Initial layer and limiting equation at positive times]\label{p:limit}
 Let $\theta>0$. Every subsequence has a further subsequence and a nonnegative continuous function $\psi$ such that
 \begin{align}
 u_n&\longrightarrow\psi &&\text{locally uniformly on }(0,\infty),\\
 u_n(t)dt&\longrightarrow 2\theta\delta_0+\psi(t)dt &&\text{locally weakly on }[0,\infty),\label{eq:measure}\\
 \int_0^t\psi(s)ds&\le 2D_S\sqrt{2\theta}\,t^{\alpha/2}+D_S^2t^\alpha &&(0<t\le S).\label{eq:mass}
 \end{align}
 Moreover, $J_n$ converges locally uniformly at positive times to $J=2\theta L+L*\psi$, and
 \begin{equation}\label{eq:forced}
 (L*\psi)'=2\theta(-L')-\lambda\psi-\psi^2/2\qquad(t>0)
 \end{equation}
 holds distributionally (the right-hand side is continuous).
\end{prop}
\begin{proof}
 By Lemma~\ref{l:bound} and \eqref{eq:prior} we may pass to a common subsequence along which $u_n\to\psi$ locally uniformly on $(0,\infty)$ and $u_n(t)dt\to G$ locally weakly on $[0,\infty)$. Thus $G(dt)=\psi(t)dt$ off zero. Every $t>0$ is a continuity point of $G([0,t])$, so for $0<t\le S$,
 \[
  2\theta=\lim_n U_n(\eta_n)\le\lim_n U_n(t)=G([0,t])
  \le(\sqrt{2\theta}+D_S t^{\alpha/2})^2 .
 \]
 First let $t\downarrow0$ to obtain $G(\{0\})=2\theta$, then subtract this atom to get \eqref{eq:mass}.
 Convergence of the convolution measures of $L_n$ and $u_n(t)dt$ (test the product measures against compactly supported continuous $f(s+r)$) gives $J_n(t)dt\to(2\theta L+L*\psi)(t)dt$. The limiting density is continuous at positive times: $\psi$ is $L^1$ near zero, $\psi$ is locally bounded at positive times and $L$ is $L^1_{\rm loc}$. Monotonicity of $J_n$ allows bracketing by left and right interval averages, yielding local uniform convergence by continuity. The right-hand side of (\ref{eq:J}) converges locally uniformly, giving (\ref{eq:forced}).
\end{proof}
\subsection{One-sided comparison, explicit barriers and uniqueness}
\begin{lem}[One-sided fractional Kato inequality]\label{l:kato}
 Let $w\in L^1([0,T])$ be continuous on $(0,T]$, and suppose $D_Lw$ equals a continuous function at positive times. If $D_Lw\le-c(t)w$ ($c$ is continuous at positive times), then
 \[
 D_L(w^+)\le-c(t)w^+\quad\text{in }\mathcal D'(0,T).
 \]
 In particular, for equality $D_Lw=-cw$, we have $D_L|w|\le-c|w|$.
\end{lem}
\begin{proof}
 Extend $w$ by zero to negative times and let $w_\delta$ be its causal smoothing by a smooth nonnegative approximate identity supported in $(0,\delta)$. Integration by parts for smooth causal $v$ gives
 \[
 D_Lv(t)=L(t)v(t)+\int_0^t[-L'(s)]\{v(t)-v(t-s)\}ds.
 \]
 The identity also holds for $v^+$ by local Lipschitz continuity. Convexity gives $v^+(t)-v^+(t-s)\le\ind_{\{v(t)>0\}}(v(t)-v(t-s))$ and hence $D_L(v^+)\le\ind_{\{v>0\}}D_Lv$. We have $w_\delta\to w$ in $L^1([0,T])$ and locally uniformly at positive times. Causal convolution commutes with distributional differentiation, so $D_Lw_\delta\to D_Lw$ holds uniformly on compact sets away from zero. On $w>0$ the right-hand side tends to $D_Lw\le-cw$, on $w<0$ it is zero, and on $w=0$ its limsup is nonpositive by $D_Lw\le0$. The right-hand side is locally bounded. Reverse Fatou against nonnegative tests and distributional convergence on the left prove the one-sided inequality. For equality apply it to $w,-w$ and add.
\end{proof}
 Set $\ell_\alpha=1/[\Gamma(\alpha)\Gamma(1-\alpha)]$, so $L(t)=\ell_\alpha t^{\alpha-1}$. Define the following constants.
\begin{align*}
 A_\alpha&=2\sqrt{\ell_\alpha(1-\alpha)},\\
 B_1&=\ell_\alpha(1-3\alpha/2)\mathrm B(\alpha,\alpha/2),\\
 B_2&=\ell_\alpha(1-2\alpha)\mathrm B(\alpha,\alpha),\qquad
 D_\alpha=\max(B_1,2B_2).
\end{align*}
\begin{thm}[Leading short-time coefficient and large depths]\label{t:w6barriers}
 For any nonnegative continuous function $\psi=\psi_\theta^\lambda$ on $(0,\infty)$ satisfying \eqref{eq:forced} and $\int_0^t\psi(s)ds=O(t^{\alpha/2})$ as $t\downarrow0$,
 \begin{equation}\label{eq:w6barrier}
 A_\alpha\sqrt\theta\,t^{\alpha/2-1}-\lambda
 \le\psi_\theta^\lambda(t)
 \le A_\alpha\sqrt\theta\,t^{\alpha/2-1}+D_\alpha t^{\alpha-1}.
 \end{equation}
 In particular, for fixed $\theta>0$, if $t\downarrow0$, then
 $\psi_\theta^\lambda(t)\sim A_\alpha\sqrt\theta\,t^{\alpha/2-1}$. 
 For fixed $T>0$, if $\theta\to\infty$, then
 \begin{align}
 U_\theta&:=\int_0^T\psi_\theta^\lambda(s)ds=u_T\sqrt\theta+O(1),\notag\\
 J_\theta&:=(L*\psi_\theta^\lambda)(T)=j_T\sqrt\theta+O(1),\label{eq:w6root}\\
 u_T&=\frac{2A_\alpha}{\alpha}T^{\alpha/2},\qquad
 j_T=A_\alpha\ell_\alpha\mathrm B(\alpha,\alpha/2)T^{3\alpha/2-1}.\notag
 \end{align}
\end{thm}
\begin{proof}
 Put $D_L=(L*\cdot)'$, $f=A_\alpha\sqrt\theta\,t^{\alpha/2-1}$, $g_+=f+D_\alpha t^{\alpha-1}$ and $g_-=f-\lambda$. We have $f^2/2=2\theta(-L')$. The beta integral gives
 \[
 D_Lf=-B_1 A_\alpha\sqrt\theta\,t^{3\alpha/2-2},\quad
 D_L(t^{\alpha-1})=-B_2 t^{2\alpha-2},\quad D_L1=L.
 \]
 Consequently, for $\mathfrak F(g):=D_L g+\lambda g+g^2/2-2\theta(-L')$,
 \begin{align*}
 \mathfrak F(g_+)&=A_\alpha\sqrt\theta(D_\alpha-B_1)t^{3\alpha/2-2}
 +(D_\alpha^2/2-D_\alpha B_2)t^{2\alpha-2}+\lambda g_+\ge0,\\
 \mathfrak F(g_-)&=D_Lf-\lambda L-\lambda^2/2\le0.
 \end{align*}

 For the comparison argument, set $w=\psi-g_+$ or $w=g_--\psi$. Both satisfy $D_Lw\le-c(t)w$, $c(t)=\lambda+(\psi+g_\pm)/2\ge0$ ($g_-\ge-\lambda$). Lemma~\ref{l:kato} gives $D_L(w^+)\le-cw^+$. On $w^+>0$ the supersolution case has $c\ge\lambda+g_+\ge f$ and the subsolution case $c\ge\lambda+g_-/2\ge f/2$. The coefficient is immaterial where $w^+=0$, so $c$ may be replaced by $\max(c,f/2)$. The assertion $\int_0^t w^+=O(t^{\alpha/2})$ follows in the supersolution case from $w^+\le\psi$ and the assumed initial mass condition, and in the subsolution case from $w^+\le f$. Since $f(t)/t^{\alpha-1}\to\infty$, apply Lemma~\ref{l:weighted} with $\beta=\alpha/2$. The comparison holds on any finite interval. This proves \eqref{eq:w6barrier}.
 The short-time equivalence follows because the corrections to the leading term have lower order. Integration and convolution with the positive kernel $L$ give, for fixed $T$, corrections in $[-\lambda T,D_\alpha T^\alpha/\alpha]$ and $[-\lambda\ell_\alpha T^\alpha/\alpha,D_\alpha\ell_\alpha\mathrm B(\alpha,\alpha)T^{2\alpha-1}]$, respectively. The beta integral yields \eqref{eq:w6root}.
\end{proof}
\begin{thm}[Uniqueness of the finite-positive-depth profile]\label{t:unique}
 For fixed $\theta>0$ there is at most one nonnegative continuous function on $(0,\infty)$ satisfying \eqref{eq:forced} and $\int_0^t\psi(s)ds=O(t^{\alpha/2})$ as $t\downarrow0$. Thus convergence in Proposition~\ref{p:limit} holds along the full sequence. Denote the limit by $\psi_\theta^\lambda$.
\end{thm}
\begin{proof}
 The difference $w=\psi_1-\psi_2$ satisfies $D_Lw=-cw$ with $c=\lambda+(\psi_1+\psi_2)/2\ge0$. Lemma~\ref{l:kato} yields $D_L|w|\le-c|w|$. We have $\int_0^t|w|=O(t^{\alpha/2})$, and the lower barrier of Theorem~\ref{t:w6barriers} gives $c(t)/t^{\alpha-1}\to\infty$. Fix any $p\in(1-3\alpha/2,1-\alpha)$ and choose $T_1$ sufficiently small so that $c\ge2A(p)t^{\alpha-1}$. By Lemma~\ref{l:weighted}, $w=0$. Existence follows from Proposition~\ref{p:limit}.
\end{proof}
\subsection{Full profile and logarithmic state scale}
\begin{thm}[Full continuous-time profile]\label{t:profile}
 If $\varepsilon_n>0$ tends to zero (not necessarily monotonically) and $\log(1/\varepsilon_n)/C_n\to\theta\in(0,\infty)$, then
 \begin{align}
 \Pp(X_T^n\le\varepsilon_n)&\longrightarrow p_\theta(T),\label{eq:profile}\\
 p_\theta(T)&=\exp\left[-x_0\{2\theta L(T)+(L*\psi_\theta^\lambda)(T)\}-b\left\{2\theta+\int_0^T\psi_\theta^\lambda(s)ds\right\}\right].\notag
 \end{align}
 $p_\theta(T)>0$ is continuous and strictly decreasing on $\theta\ge0$ (at $\theta=0$ it equals the atom mass $p_0(T)$ in equation~\eqref{eq:atomgen}) and tends to zero as $\theta\uparrow\infty$. In particular, if $\theta_2>\theta_1\ge0$,
 \begin{equation}\label{eq:mon}
 p_{\theta_2}(T)\le p_{\theta_1}(T)\exp[-2(\theta_2-\theta_1)(b+x_0L(T))].
 \end{equation}
\end{thm}
\begin{proof}
 Theorem~\ref{t:unique} gives, for $q_n\to\infty$ and $\log q_n/C_n\to\theta>0$, $U_n(T)\to2\theta+\int_0^T\psi_\theta^\lambda$ and $J_n(T)\to2\theta L(T)+L*\psi_\theta^\lambda(T)$. Use transform (\ref{eq:aff}) and Lemma~\ref{l:laplacewindow} to obtain (\ref{eq:profile}). The inequality $\psi_{\theta_2}^\lambda\ge\psi_{\theta_1}^\lambda$ for $\theta_2>\theta_1>0$ follows from monotonicity of finite-kernel Riccati solutions in $q$ and local uniform convergence. For $\theta_1=0$ compare with a fixed $Q$ solution and take $Q\uparrow\infty$ (or use local compactness at $\theta=0$ and Lemma~\ref{l:subgen}). This yields (\ref{eq:mon}).\par
 Continuity follows by a diagonal sequence. Let $\theta_j>0$, $\theta_j\to\theta\in[0,\infty)$ and choose $n_j\uparrow\infty$ sufficiently large that $q_{n_j}=e^{\theta_j C_{n_j}}\ge j$ and $|\E e^{-q_{n_j}X_T^{n_j}}-p_{\theta_j}(T)|\le1/j$. This is possible by transform convergence for each fixed $\theta_j>0$. Apply Theorem~\ref{t:unique} when $\theta>0$ and Lemma~\ref{l:subgen} when $\theta=0$ to this diagonal sequence to obtain $p_{\theta_j}(T)\to p_\theta(T)$. The limit at infinity and strict monotonicity follow from $b+x_0 L(T)>0$ and (\ref{eq:mon}).
\end{proof}
\begin{cor}[Limit on the logarithmic state scale]\label{c:logstate}
 $Z_n=\log(1/X_T^n)/C_n$ converges weakly to $Z$ with law on $[0,\infty)$, mass $1-p_0(T)$ at zero and positive tail $\Pp(Z>\theta)=p_\theta(T)$ ($\theta>0$). Conditional on the subexponential window $a_n\to0$ with $\log(1/a_n)=o(C_n)$, the limit of $Z_n$ has tail $p_\theta(T)/p_0(T)$.
\end{cor}
\begin{proof}
 For sufficiently large $n$, $\ell_n(T)>0$, hence $A=C_n(b+x_0\ell_n(T))>0$. On $[0,T]$ the sum of immigration and memory is at least $A$. Tanaka comparison for the square-root coefficient gives a lower CIR process with initial value $x_0$, immigration $A$, mean reversion $d_n+\lambda C_n$ and diffusion $\nu C_n$. Its noncentral chi-square transition with positive shape has no atom at zero at $T>0$, hence $\Pp(X_T^n=0)=0$. Even if zero were possible, defining $Z_n=+\infty$ would give the same limit. Positive tails follow from Theorem~\ref{t:profile}; negative tails vanish by the uniform first moment and Markov's inequality. The limits $p_\theta\to0$ and $p_\theta\to p_0$ identify the stated law. In the conditional case each fixed positive-depth window is eventually contained in $a_n$, so divide by the limit of the denominator from Theorem~\ref{t:general}.
\end{proof}

 Theorem~\ref{t:localannulus} below gives a local version of this global limit after constructing the immigration mixture.

\section{Boundary-conditioned memory}\label{sec:memory}
 Define the dimensionless continuous-time memory drift by
\begin{equation}\label{eq:memory}
 M_n(t)=\frac{(m_n*X^n)(t)}{\nu^2C_n^2}=\int_0^{t/\eta_n}\eta_n^2m_n(\eta_n u)\frac{X^n_{t-\eta_n u}}{s_n}\,du.
\end{equation}
 We have $M_n\ge0$. The following estimates concern continuous time.
\subsection{Vanishing conditional memory at a fixed time}
 In this subsection take general parameters $x_0,b,\lambda\ge0$, $x_0+b>0$ and normalize to $\nu=1$. For general $\nu>0$ use $X^n/\nu^2$, $(x_0,b)/\nu^2$ and the window $a_n/\nu^2$; the same conclusion holds for the dimensionless memory drift $(m_n*X^n)/(\nu^2C_n^2)$.
\begin{thm}[Vanishing boundary-conditioned memory]\label{t:memoryfixed}
 Let $a_n\to0$, $\log(1/a_n)/C_n\to\theta\in[0,\infty)$ and $a_n d_n/C_n^2\to0$. For every fixed $T>0$,
 \[
 \E\left[\frac{(m_n*X^n)(T)}{C_n^2}\,\middle|\,X_T^n\le a_n\right]\longrightarrow0.
 \]
\end{thm}
\begin{proof}
 Write $D=C_n^2$, $a=a_n$ and $q=1/a$. Apply It\^o's formula to $F_a(x)=a(1-e^{-x/a})$ and differentiate in time. For fixed $n,q$, continuity of coefficients and paths and moment bounds justify differentiation at every positive time (the expected drift and diffusion integrands are continuous). Dropping the immigration term from $x_0,b\ge0$ yields
 \begin{align}
 \E[e^{-X_T^n/a}(m_n*X^n)(T)/D]
 &\le D^{-1}\frac{d}{dT}\E F_a(X_T^n)\notag\\
 &\quad+\frac{(d_n+\lambda C_n)a}{eD}+\frac12\E[(X_T^n/a)e^{-X_T^n/a}].\label{eq:fluxfixed}
 \end{align}
 By the transform formula the numerator in the first term is
 \[
 a\E[e^{-qX_T^n}]\{x_0 J_n'(T)+b u_n(T)\}\le ab u_n(T).
 \]
 Here $J_n'\le0$. The local bound of Lemma~\ref{l:bound} makes the first term tend to zero. The second also vanishes by assumption. By $xe^{-x}\le2(e^{-x/2}-e^{-x})$ the last term is bounded by a difference of two Laplace transforms. The arguments $q/2,q$ have the same limiting depth; for $\theta>0$ use Theorem~\ref{t:unique} and the transform, and for $\theta=0$ use Lemma~\ref{l:subgen}, giving the limit $p_\theta(T)$ for both. Using $m_n*X^n\ge0$ and $\ind_{\{x\le a\}}\le e\,e^{-x/a}$ makes the unconditional weighted expectation in the numerator tend to zero. The denominator tends to $p_\theta(T)>0$ by Theorem~\ref{t:profile} or Theorem~\ref{t:general}.
\end{proof}
 For windows $a_n=o(\eta_n^{2H})$, the memory-kernel average of the nonnegative past path vanishes in conditional expectation.
\begin{cor}[Vanishing time-averaged memory drift]\label{t:memory}
 Under the assumptions of Theorem~\ref{t:memoryfixed}, we have
\[\E\int_0^T\ind_{\{X_t^n\le a_n\}}M_n(t)dt\to0.\] For an independent uniform time $S$ on $[t_0,T]$ ($0<t_0<T$), we have
\[\E[M_n(S)\mid X_S^n\le a_n]\to0.\]
\end{cor}
\begin{proof}
 Integrate \eqref{eq:fluxfixed} in time. Boundedness of $F_a$ bounds the derivative term by $a/C_n^2$, and the linear drift term also vanishes. The last term is bounded by the integral of $\E e^{-X_t^n/(2a)}-\E e^{-X_t^n/a}$, which tends to zero by pointwise convergence at each $t>0$ to the same profile and dominated convergence. The passage to indicators is as in Theorem~\ref{t:memoryfixed}. The denominator tends to $(T-t_0)^{-1}\int_{t_0}^T p_\theta(t)dt>0$. General $\nu$ follows by normalization.
\end{proof}
\subsection{Moving observation times}
 We again take general parameters $x_0,b,\lambda\ge0$, $x_0+b>0$ and $\nu>0$. The following uses the general threshold theorem (Theorem~\ref{t:general}) and Theorem~\ref{t:profile}. The case $\nu\ne1$ is handled by normalization to $X/\nu^2$ and $(x_0,b)/\nu^2$. Let $p_\theta(t)$ be the limiting small-ball probability under this normalization.
\begin{lem}[Small-ball probabilities at moving times]\label{l:moving}
 Let $a_n\to0$, $\log(1/a_n)/C_n\to\theta\in[0,\infty)$ and $t_n\to t>0$. For every fixed $c>0$, $\Pp(X_{t_n}^n\le c a_n)\to p_\theta(t)$.
\end{lem}
\begin{proof}
 Lemma~\ref{l:bound}, Proposition~\ref{p:limit} and Theorem~\ref{t:unique} give local uniform convergence of $U_n$ and $J_n$ at positive times for $\log q_n/C_n\to\theta>0$. Local uniform convergence of $U_n$ also follows from mass convergence and density convergence away from zero. For $\theta=0$ the same follows from pointwise convergence in Lemma~\ref{l:subgen}, monotonicity of $U_n$ and $J_n$, and continuity of their limits. Apply Lemma~\ref{l:laplacewindow} with window $ca_n$ and weight $G_n=1$.
\end{proof}

\section{Exponential mixtures of memory immigration and local limits}\label{sec:w6}
 Using the full profile of Section~\ref{sec:profile}, we analyze the joint limit of logarithmic depth and random Feller immigration, conditional memory, and both tails of the immigration law.
\subsection{Limiting Feller immigration law and exponential mixture}\label{subsec:inflowmix}
 Take general parameters and fix $T>0$. Write the Feller-scale immigration in the regularized equation as
\[
 I_n(t)=b+x_0\ell_n(t)+\frac{(m_n*X^n)(t)}{C_n},\qquad B_T=b+x_0L(T)>0.
\]
 Freezing the immigration on a short terminal interval gives a conditional CIR transform.
\begin{lem}[Terminal CIR transform and uniform replacement of coefficients]\label{l:terminalcir}
 Starting from nonnegative input $(V_n^-,\widehat I_n)$, evolve exactly for time $\tau_n>0$ a CIR process with frozen immigration $C_n\widehat I_n$, linear decay $a_n>0$ and diffusion $\sigma_n=\nu C_n$. Denote the terminal value by $V_n$ and set $S_n=\sigma_n^2(1-e^{-a_n\tau_n})/(2a_n)$, $Q_n=e^{-a_n\tau_n}/S_n$. The transform conditional on the input information is
 \begin{equation}\label{eq:terminalcir}
 \E[e^{-qV_n}\mid\text{input information}]=\exp\left[-\frac{Q_n S_n q}{1+S_n q}V_n^- -\frac{2\log(1+S_n q)}{\nu^2 C_n}\widehat I_n\right].
 \end{equation}
 If $\log S_n=o(C_n)$ and $\log q_n/C_n\to\theta>0$, the right-hand side can be replaced by $\exp[-Q_nV_n^--2\theta\widehat I_n/\nu^2]$ uniformly over all inputs. This replacement also holds in expectations weighted by any input-measurable $|G_n|\le1$.
\end{lem}
\begin{proof}
 The scalar Riccati solution $v_w(q)=q e^{-a_nw}/(1+q\sigma_n^2(1-e^{-a_nw})/(2a_n))$ and $\int_0^{\tau_n}v_wdw=(2/\sigma_n^2)\log(1+S_nq)$ give the conditional transform. Since $S_nq_n\to\infty$, the ratios of both coefficients before and after replacement tend to one. For positive coefficients $c,c'$, $\sup_{x\ge0}|e^{-cx}-e^{-c'x}|\le |c-c'|/(e\min(c,c'))$, independently of the input law. For $\theta=0$, uniform replacement of the immigration coefficient by zero is generally impossible; total mass requires a separate argument.
\end{proof}
\begin{lem}[Short-time immigration freezing and weighted transforms]\label{l:inflowfreeze}
 For fixed $r>2/\alpha-1$ take $\tau_n=C_n^{-r}$, $s_n^*=T-\tau_n$ (for sufficiently large $n$), $a=d_n+\lambda C_n$, $\sigma=\nu C_n$,
 \[
 S_n=\frac{\sigma^2}{2a}(1-e^{-a\tau_n}),\qquad Q_n=\frac{e^{-a\tau_n}}{S_n}.
 \]
 These quantities specify the terminal interval. For every fixed $\theta>0,u\ge0$,
 \begin{align}
 &\E\left[e^{-e^{\theta C_n}X_T^n-uI_n(T)}\right]\notag\\
 &\quad-\E\left[e^{-Q_nX_{s_n^*}^n-(2\theta/\nu^2+u)I_n(s_n^*)}\right]\longrightarrow0.\label{eq:inflowfreeze}
 \end{align}
 Moreover, $\E e^{-Q_nX_{s_n^*}^n}\to p_0(T)$.
\end{lem}
\begin{proof}
 Uniform first moments, monotonicity of $m_n\ge0$ and $C_n\ell_n'=-m_n$ imply, for $0\le v\le t\le T$,
 \begin{align*}
 C_n\E|I_n(t)-I_n(v)|
 &\le x_0m_n(0)(t-v)\\
 &\quad+K\left[\int_0^v(m_n(v-z)-m_n(t-z))dz+\int_v^t m_n(t-z)dz\right]\\
 &\le K m_n(0)(t-v)\le Kd_n^2(t-v).
 \end{align*}
 Consequently, $\sup_{s_n^*\le t\le T}\E|I_n(t)-I_n(s_n^*)|\le K\tau_nd_n^2/C_n=o(1)$.
 For fixed $n$, set $s=s_n^*$, $q=e^{\theta C_n}$. Put $v_w(q)=q e^{-aw}/(1+q\sigma^2(1-e^{-aw})/(2a))$. On $s\le t\le T$ define
 \[
 F_t=\exp\left[-v_{T-t}(q)X_t^n-C_nI_n(s)\int_0^{T-t}v_w(q)dw\right].
 \]
 The quantity $I_n(s)$ is $\mathcal F_s$-measurable and nonnegative, and $0<F_t\le1$. It\^o's formula gives
 \[
 dF_t=-C_nF_tv_{T-t}(q)(I_n(t)-I_n(s))dt-\sigma F_tv_{T-t}(q)\sqrt{X_t^n}\,d\mathcal W_t.
 \]
 For fixed kernel and argument the stochastic integral is a true martingale by first moments. For any $\mathcal F_s$-measurable $|G|\le1$,
 \[
 |\E[G(F_T-F_s)]|\le Kd_n^2\tau_n\int_0^{\tau_n}v_w(q)dw
 =\frac{2Kd_n^2\tau_n}{\nu^2C_n^2}\log(1+S_nq).
 \]
 Since $a\tau_n\to0$, $S_n\sim\nu^2C_n^2\tau_n/2$ and $\log S_n=O(\log C_n)$, the right-hand side is $O_\theta(\tau_nd_n^2/C_n)=o(1)$.
 Choose $G=e^{-uI_n(s)}$. Apply the uniform replacement of Lemma~\ref{l:terminalcir} to $F_s$. Finally $|e^{-uI_n(T)}-e^{-uI_n(s)}|\le u|I_n(T)-I_n(s)|$ gives \eqref{eq:inflowfreeze}. By $Q_n\asymp C_n^{r-2}\to\infty$ we have $\log Q_n/C_n\to0$. Moving-time transform convergence in the proof of Lemma~\ref{l:moving} yields $\E e^{-Q_n X_s^n}\to p_0(T)$.
\end{proof}

\begin{thm}[Boundary immigration law and exponential mixture of logarithmic states]\label{t:inflowmix}
 There is a unique finite nonnegative measure $\mu_T$ on $[B_T,\infty)$ such that
 \begin{equation}\label{eq:inflowmix}
 \mu_T([B_T,\infty))=p_0(T),\qquad p_\theta(T)=\int e^{-2\theta z/\nu^2}\mu_T(dz)\quad(\theta\ge0).
 \end{equation}
 If $\varepsilon_n\to0$ and $\log(1/\varepsilon_n)/C_n\to\theta\in[0,\infty)$, then as finite measures,
 \begin{equation}\label{eq:inflowtilt}
 \Pp(X_T^n\le\varepsilon_n,\ I_n(T)\in dz)\ \Rightarrow\ e^{-2\theta z/\nu^2}\mu_T(dz).
 \end{equation}
 In particular, conditional on a subexponential window, $(\log(1/X_T^n)/C_n,I_n(T))$ converges weakly to a probability law. Its limit $(Z,I)$ satisfies $I\sim\mu_T/p_0(T)$, and conditional on $I=z$, $Z$ is exponential with rate $2z/\nu^2$.
\end{thm}
\begin{proof}
 In the notation of Lemma~\ref{l:inflowfreeze} define $\mu_{n,T}(dz)=\E[e^{-Q_nX_{s_n^*}^n};I_n(s_n^*)\in dz]$. Its mass tends to $p_0(T)$, and $I_n(s_n^*)\ge b+x_0\ell_n(s_n^*)\to B_T$. For any weak subsequential limit $\bar\mu$ on the compactification $[0,\infty]$, that lemma ($u=0$) and transform convergence in Theorem~\ref{t:profile} give
 \[
 \int_{[0,\infty)}e^{-2\theta z/\nu^2}\bar\mu(dz)=p_\theta(T)\quad(\theta>0).
 \]
 By monotone convergence as $\theta\downarrow0$ and by $p_\theta\to p_0$, $\bar\mu$ has no mass at infinity. Uniqueness of Laplace transforms implies convergence of the full sequence to the same finite measure $\mu_T$. The support bound and total mass give~\eqref{eq:inflowmix}.
 Moreover, for every $u\ge0,\theta>0$, Lemma~\ref{l:inflowfreeze} and the preceding weak convergence yield
 \begin{equation}\label{eq:jointlap}
 \lim_n\E[e^{-e^{\theta C_n}X_T^n-uI_n(T)}]=p_{\theta+\nu^2u/2}(T).
 \end{equation}
 If the depth of $\varepsilon_n$ is $\theta>0$, apply Lemma~\ref{l:laplacewindow} with weight $G_n=e^{-uI_n(T)}$ and depth $\theta\pm\delta$ to obtain the window transform limit $p_{\theta+\nu^2u/2}(T)$. For $\theta=0$, for any fixed $\delta>0$ the exponential window $e^{-\delta C_n}$ is eventually contained in $\varepsilon_n$. The difference in probabilities tends to $p_0(T)-p_\delta(T)$, so letting $\delta\downarrow0$ gives the same conclusion. Since the limiting transform is continuous at $u=0$ with positive mass, the continuity theorem for Laplace transforms of finite measures (or the same compactification argument) yields~\eqref{eq:inflowtilt}.
 For the conditional law in a subexponential window, tightness of the $I_n(T)$ marginal follows from~\eqref{eq:inflowtilt} and tightness of logarithmic depth from Corollary~\ref{c:logstate}. For each $\theta>0$ and $u\ge0$ the conditional expectation $\E[\ind_{\{\log(1/X_T^n)/C_n>\theta\}}e^{-uI_n(T)}\mid X_T^n\le\varepsilon_n]$ tends to $p_{\theta+\nu^2u/2}(T)/p_0(T)$ (strict and non-strict inequalities are bracketed by nearby depths). The logarithmic-depth marginal has no atom at $\theta\ge0$. Every subsequential limit thus has the same positive tails and weighted immigration measures. By \eqref{eq:inflowmix} its law is the stated conditional exponential distribution.
\end{proof}

\begin{cor}[Joint boundary convergence at moving terminal times]\label{c:movingjoint}
Let $T_n\to T>0$ and $a_n\to0$ with $\log(1/a_n)/C_n\to\theta\ge0$. Then, as finite measures,
\[
 \Pp(X_{T_n}^n\le a_n,\ I_n(T_n)\in dz)\Rightarrow e^{-2\theta z/\nu^2}\mu_T(dz).
\]
In the basic model $x_0=\lambda=0$, for every compact interval $J\subset(0,\infty)$, $\theta>0$ and $B>b$, the infimum over $t\in J$ of $\Pp(X_t^n\le e^{-\theta C_n},\ b\le I_n(t)\le B)$ is bounded below by a positive constant for all sufficiently large $n$.
\end{cor}
\begin{proof}
Choose $r>2/\alpha-1$ and $\tau_n=C_n^{-r}$ as in Lemma~\ref{l:inflowfreeze}, now with $s_n^*=T_n-\tau_n$. Its immigration-variation estimate holds with one constant on a bounded interval containing all $T_n$. The frozen CIR coefficients depend on $n,\tau_n$, not on $T_n$, so $Q_n\asymp C_n^{r-2}$ and the transform replacement error is $O(\tau_n d_n^2/C_n)=o(1)$ for each fixed positive depth and tilt. The locally uniform convergence of $U_n,J_n$ at positive times, used in Lemma~\ref{l:moving}, gives the unweighted Laplace limits at $T_n$ and $s_n^*$, including the subexponential argument $Q_n$. Define $\mu_n(dz)=\E[e^{-Q_n X_{s_n^*}^n}; I_n(s_n^*)\in dz]$. Its mass converges to $p_0(T)$; its Laplace transform at $2\theta/\nu^2$ converges to $p_\theta(T)$ for each $\theta>0$. Continuity at zero and uniqueness of Laplace transforms give $\mu_n\Rightarrow\mu_T$. Applying the frozen transform with an additional tilt $u\ge0$ now gives the limit $p_{\theta+\nu^2u/2}(T)$. Lemma~\ref{l:laplacewindow} with weight $e^{-uI_n(T_n)}$ yields the stated convergence for $\theta>0$. For $\theta=0$ the difference between the window and the smaller window $e^{-\delta C_n}$ is bounded in mass by a quantity tending to $p_0(T)-p_\delta(T)$, by Lemma~\ref{l:moving}; send $\delta\downarrow0$. For the uniform lower bound, suppose along a subsequence there are $t_n\in J$ at which the stated probabilities tend to zero. Compactness gives a further subsequence with $t_n\to T_*\in J$. Apply the first assertion at $T_*$ with $a_n=e^{-\theta C_n}$. In the basic model Corollary~\ref{c:inflowstrict} gives $\inf\operatorname{supp}\mu_{T_*}=b$, so $\int_{(-\infty,B)}e^{-2\theta z/\nu^2}\mu_{T_*}(dz)>0$. Since $I_n\ge b$, the Portmanteau lower bound on the open set $(-\infty,B)$ contradicts the assumed convergence to zero. No continuity of the support endpoint as a function of time is required.
\end{proof}

The initial Riccati mass $2\theta$ appears in the terminal CIR transform as the coefficient $2\theta/\nu^2$ of immigration. By \eqref{eq:jointlap}, adding an immigration tilt $u$ shifts the depth by $\nu^2u/2$.

\subsection{Effective Feller immigration and conditional memory}
\begin{thm}[Integral representation of effective Feller immigration]\label{t:effective}
 $p_\theta(T)$ is $C^\infty$ and completely monotone at positive depths, and log-convex on $\theta\ge0$. Put
\[\mu_{T,\theta}(dz)=e^{-2\theta z/\nu^2}\mu_T(dz)/p_\theta(T).\] For every $\theta>0$,
 \begin{align}
 b_{\rm eff}(\theta)&=-\frac{\nu^2}{2}(\log p_\theta(T))'=B_T+\frac{bU_\theta'+x_0J_\theta'}2,\label{eq:beff}\\
 b_{\rm eff}(\theta)&=\int z\,\mu_{T,\theta}(dz),\qquad b_{\rm eff}'(\theta)=-\frac2{\nu^2}\operatorname{Var}_{\mu_{T,\theta}}(z)\le0,\label{eq:inflowvariance}\\
 -\log\frac{p_\theta(T)}{p_0(T)}&=\frac2{\nu^2}\int_0^\theta b_{\rm eff}(u)du.\label{eq:beffint}
 \end{align}
 $U_\theta,J_\theta$ are nondecreasing, concave and smooth at positive depths.
\end{thm}
\begin{proof}
 The Laplace representation in Theorem~\ref{t:inflowmix} admits derivatives of all orders on compact positive depth intervals (polynomials are dominated by the exponential weight). Logarithmic differentiation yields~\eqref{eq:inflowvariance}. Equation~\eqref{eq:beff} follows from the profile. Using $-\log p_\theta=(2b\theta+bU_\theta)/\nu^2$ for $x_0=0,b>0$ and then the case $b=0,x_0>0$ gives concavity and smoothness of $U,J$ directly. Riccati quantities do not depend on $b,x_0$. Monotonicity follows from argument comparison. Integrate over positive depths and send the lower endpoint to zero using $p_\theta\to p_0$ and $b_{\rm eff}\ge0$.
\end{proof}
 For general parameters set $q=e^{\theta C_n}$, $\theta>0$ and put $P_n(\theta)=\E e^{-qX_T^n}$, $M_n^*(\theta)=\E[e^{-qX_T^n}(m_n*X^n)(T)/C_n]$ and $H_n^*(\theta)=\E[\ind_{\{X_T^n\le e^{-\theta C_n}\}}(m_n*X^n)(T)/C_n]$.
\begin{thm}[First moment of boundary-conditioned memory on the Feller scale]\label{t:w6memory}
 For all $\theta>0$,
 \begin{equation}\label{eq:w6deriv}
 M_n^*(\theta),H_n^*(\theta)\longrightarrow M^*(\theta):=-\frac{\nu^2}{2}p_\theta'(T)-B_Tp_\theta(T).
 \end{equation}
 Consequently,
 \begin{equation}\label{eq:w6positive}
 \lim_n\E\left[\frac{(m_n*X^n)(T)}{C_n}\,\middle|\,X_T^n\le e^{-\theta C_n}\right]=b_{\rm eff}(\theta)-B_T.
 \end{equation}
 The conditional first moment on this positive-depth window converges to the corresponding first moment of the limiting measure, and the corresponding conditional first moments are uniformly integrable.
\end{thm}
\begin{proof}
 Let $a=q^{-1}$ and $F_a(x)=a(1-e^{-x/a})$. It\^o's formula and $\partial_\theta P_n=-C_n\E[qX_T^ne^{-qX_T^n}]$ give
 \begin{align}
 M_n^*(\theta)&=-\tfrac{\nu^2}{2}\partial_\theta P_n(\theta)-(b+x_0\ell_n(T))P_n(\theta)+R_n(\theta),\notag\\
 R_n(\theta)&=C_n^{-1}\partial_T\E F_a(X_T^n)+\frac{d_n+\lambda C_n}{C_n}\E[X_T^n e^{-qX_T^n}].\label{eq:w6exact}
 \end{align}
 In time differentiation keep $n,q,a$ fixed. The transform gives $\partial_T\E F_a(X_T^n)=aP_n(x_0J_n'(T)+bu_n(T))/\nu^2$ (normalized Riccati argument $\nu^2q$). Lemma~\ref{l:bound} and monotonicity in the argument bound $u_n(T),J_n'(T)$ uniformly on compact positive depth intervals $[l,u]$. Thus $\sup_{[l,u]}|R_n|\le K e^{-l C_n}(1+d_n)/C_n=o(1)$. Integration yields
 \begin{equation}\label{eq:w6int}
 \lim_n\int_l^u M_n^*(\theta)d\theta=\frac{\nu^2}{2}(p_l-p_u)-B_T\int_l^u p_\theta d\theta=\int_l^u M^*(\theta)d\theta.
 \end{equation}
 Since $M_n^*$ is nonnegative and nonincreasing, and $M^*$ is continuous by Theorem~\ref{t:effective}, bracketing each point by left and right interval averages gives pointwise convergence. Apply~\eqref{eq:weightedsandwich} of Lemma~\ref{l:laplacewindow} with weight $(m_n*X^n)(T)/C_n$ and argument $e^{(\theta\pm\delta)C_n}$. The expected weight is $O(d_n/C_n)$ and the lower-bound error $O(d_n/C_n)e^{-e^{\delta C_n}}=o(1)$. Continuity gives $H_n^*(\theta)\to M^*(\theta)$. The denominator tends to $p_\theta>0$. Conditional weak convergence in Theorem~\ref{t:inflowmix}, \eqref{eq:inflowvariance} and nonnegativity imply uniform integrability from first-moment convergence. This fails for subexponential windows (Corollary~\ref{c:inflowstrict}). Higher moments are treated in Theorem~\ref{t:inflowallmom}.
\end{proof}

\subsection{Three-term deep-boundary expansion}
\begin{thm}[Refined barriers for the limiting Riccati solution]\label{t:three}
 For fixed $T>0,\lambda\ge0$ there is $K_T,\theta_0>0$ such that for $\theta\ge\theta_0,\ 0<t\le T$,
 \begin{align}
 |\psi_\theta^\lambda(t)-A_\alpha\sqrt\theta\,t^{\alpha/2-1}-B_1t^{\alpha-1}+\lambda|
 &\le K_T\theta^{-1/2}\zeta(t),\label{eq:three}\\
 \zeta(t)&=t^{3\alpha/2-1}+\lambda t^{\alpha/2}+\lambda^2t^{1-\alpha/2}.\notag
 \end{align}
\end{thm}
\begin{proof}
 Let $f=A_\alpha\sqrt\theta\,t^{\alpha/2-1}$ and $g_0=f+B_1t^{\alpha-1}-\lambda$. Substituting into the operator $\mathfrak F$ of Theorem~\ref{t:w6barriers} gives
 \[
 \mathfrak F(g_0)=B_1(B_1/2-B_2)t^{2\alpha-2}-\lambda\ell_\alpha t^{\alpha-1}-\lambda^2/2.
 \]
 Put $W(t)=t^{2\alpha-2}+\lambda t^{\alpha-1}+\lambda^2$ and $e=K\theta^{-1/2}\zeta$, so $fe=KA_\alpha W$. Also $\mathfrak F(g_0\pm e)=\mathfrak F(g_0)\pm D_Le\pm(f+B_1t^{\alpha-1})e+e^2/2$. The monomial beta integral $D_L t^q=\ell_\alpha\mathrm B(\alpha,q+1)(\alpha+q)t^{\alpha+q-1}$ ($q>-1$) yields $|D_Le|\le K\theta^{-1/2}K_T' W$. Since $\zeta=t^{1-\alpha/2}W$, $\zeta^2/W=t^\alpha+\lambda t+\lambda^2t^{2-\alpha}$ is bounded on $(0,T]$, hence $e^2\le K^2\theta^{-1}K_T''W$. First choose $KA_\alpha>2\sup_{0<t\le T}|\mathfrak F(g_0)|/W(t)$, then take $\theta$ sufficiently large. Since $B_1>0$, $\mathfrak F(g_0+e)\ge0$ and $\mathfrak F(g_0-e)\le0$. By $e/f=O_T(\theta^{-1})$ and $\lambda/f=O_T(\theta^{-1/2})$ the subsolution can also be bounded below by $f/2$. The positive part of the comparison difference satisfies the mass condition $O(t^{\alpha/2})$ of Theorem~\ref{t:w6barriers}; the coefficient is nonnegative and at least $f/4$ near zero. Apply one-sided Kato and Lemma~\ref{l:weighted} on the finite interval to obtain~\eqref{eq:three}.
\end{proof}
\begin{cor}[Three-term expansion and deep-boundary derivative asymptotics]\label{c:w6deep}
 For the full profile with general parameters, as $\theta\to\infty$,
 \begin{align}
 -\log p_\theta(T)&=\frac{2B_T}{\nu^2}\theta+\frac{bu_T+x_0j_T}{\nu^2}\sqrt\theta+\frac{\kappa_T}{\nu^2}+O(\theta^{-1/2}),\label{eq:w6deep}\\
 \kappa_T&=b\left(\frac{B_1 T^\alpha}{\alpha}-\lambda T\right)+x_0\ell_\alpha\left(B_1\mathrm B(\alpha,\alpha)T^{2\alpha-1}-\frac{\lambda T^\alpha}{\alpha}\right).\notag
 \end{align}
 $U_\theta,J_\theta$ are nondecreasing and concave, with left and right derivatives $U'_{\theta,\pm}=u_T/(2\sqrt\theta)+O(\theta^{-1})$ and $J'_{\theta,\pm}=j_T/(2\sqrt\theta)+O(\theta^{-1})$.
\end{cor}
\begin{proof}
 Integrate \eqref{eq:three} in time and convolve with $L$. Since $\zeta$ is integrable at zero and bounded near $T>0$, the remainder is $O(\theta^{-1/2})$. Beta integrals give the constant term. Monotonicity follows from comparison in the argument, concavity and smoothness from Theorem~\ref{t:effective}. For concave $V(\theta)=v\sqrt\theta+v_0+O(\theta^{-1/2})$, secants to $\theta\pm\sqrt\theta$ bracket the left and right derivatives. The secants of the leading term differ from $v/(2\sqrt\theta)$ by $O(\theta^{-1})$; the remainder difference divided by width $\sqrt\theta$ is also $O(\theta^{-1})$. Apply this to $U,J$.
\end{proof}

\subsection{Divergence of effective Feller immigration at shallow depths}
 Put $U_0=\int_0^T\phi_\infty^\lambda$ and $J_0=(L*\phi_\infty^\lambda)(T)$.
\begin{thm}[Infinite right derivative at zero]\label{t:shallow}
 For every $T>0,\lambda\ge0$,
 \[
 U'_+(0)=J'_+(0)=+\infty.
 \]
 Consequently for general parameters with $x_0+b>0$, $b_{\rm eff}(\theta)\to+\infty$ as $\theta\downarrow0$ (also when defined by one-sided derivatives).
\end{thm}
\begin{proof}
 First, $\phi_\infty^\lambda$ has a continuous representative at positive times by Lemmas~\ref{l:bound} and \ref{l:subgen}. For this representative $\psi_\theta^\lambda\to\phi_\infty^\lambda$ holds locally uniformly at positive times as $\theta\downarrow0$. Given $\theta_j\downarrow0$, use Theorem~\ref{t:unique} to choose $n_j\uparrow\infty$ with $q_j=e^{\theta_j C_{n_j}}\to\infty$ so that the difference of $\phi_{n_j,q_j}^\lambda$ and $\psi_{\theta_j}^\lambda$ on $[1/j,j]$ is at most $1/j$. The assertion follows from local compactness in Lemma~\ref{l:bound} and identification of the subexponential limit in Lemma~\ref{l:subgen}.
 Put $z_\theta=\psi_\theta^\lambda-\phi_\infty^\lambda\ge0$. Suppose $U'_+(0)<\infty$. By continuity at zero, the concavity of $U$ extends to $[0,\infty)$ (Theorems~\ref{t:profile} and~\ref{t:effective}). The nonnegative measures $\mu_\theta(ds)=z_\theta(s)\,ds/\theta$ thus have uniformly bounded mass,
 \[
 \mu_\theta([0,T])=\frac{U_\theta-U_0}{\theta}\le U'_+(0),\qquad \theta>0.
 \]
 Write subsequential limits as $\mu=m_0\delta_0+\mu_0$, $\mu_0(\{0\})=0$. The difference equation is
 \[
 D_L(z_\theta/\theta)+(\lambda+\phi_\infty^\lambda+z_\theta/2)z_\theta/\theta=2(-L').
 \]
 Against tests in $C_c^\infty(0,T)$ the derivative of the causal convolution passes to the weak measure limit (the convolution of the differentiated test with $L$ is continuous on $[0,T]$). On each compact subinterval of $(0,T)$, $z_\theta\to0$ uniformly while $z_\theta/\theta$ has bounded integral. Hence $z_\theta^2/(2\theta)\to0$ in $L^1_{\mathrm{loc}}(0,T)$ and therefore in $\mathcal D'(0,T)$. Passing to the limit gives
 \[
 D_L\mu_0+(\lambda+\phi_\infty^\lambda)\mu_0=(2+m_0)(-L')\quad\text{in }\mathcal D'(0,T).
 \]
 Here $D_L\mu$ is the distributional derivative of the convolution measure, and the contribution of the atom at zero is $m_0L'$.
 Take nonnegative nonzero $\chi\in C_c^\infty(1,2)$ and test with $\chi_\varepsilon(t)=\chi(t/\varepsilon)$ ($2\varepsilon<T$). From $\|\chi_\varepsilon'\|_\infty\lesssim\varepsilon^{-1}$ and $\int_0^{2\varepsilon}L\lesssim\varepsilon^\alpha$ we have $|\langle D_L\mu_0,\chi_\varepsilon\rangle|\le K\varepsilon^{\alpha-1}\mu_0([0,2\varepsilon])$. The bound $\phi_\infty^\lambda(t)\le C_\alpha t^{\alpha-1}$ of Lemma~\ref{l:ric} gives the same bound for the second term. The left-hand side is therefore $o(\varepsilon^{\alpha-1})$, whereas the right-hand side is
 \[
 (2+m_0)\ell_\alpha(1-\alpha)\varepsilon^{\alpha-1}\int_1^2 u^{\alpha-2}\chi(u)du
 \]
 with positive leading coefficient, a contradiction. Hence $U'_+(0)=\infty$. From $J_\theta-J_0\ge L(T)(U_\theta-U_0)$ follows $J'_+(0)=\infty$. Monotonicity of one-sided derivatives by concavity and~\eqref{eq:beff} give the conclusion.
\end{proof}

\subsection{Asymptotics at both ends of the immigration law}
\begin{cor}[Strict monotonicity, support and mean of the immigration measure]\label{c:inflowstrict}
 The lower endpoint of the support of $\mu_T$ is $B_T$, and $\mu_T(\{B_T\})=0$, $\int z\,\mu_T(dz)=\infty$. At positive depths $b_{\rm eff}(\theta)>B_T$, $b_{\rm eff}'(\theta)<0$, and
 \[
 b_{\rm eff}(\theta)=B_T+\frac{bu_T+x_0j_T}{4\sqrt\theta}+O(\theta^{-1})\quad(\theta\to\infty).
 \]
\end{cor}
\begin{proof}
 The deep expansion in Corollary~\ref{c:w6deep} gives $-\log p_\theta/\theta\to2B_T/\nu^2$ and $e^{2B_T\theta/\nu^2}p_\theta\to0$ ($bu_T+x_0j_T>0$). The former shows that the lower endpoint is no larger than $B_T$; the latter excludes an atom at $B_T$. Thus even after positive-depth tilting the law is non-degenerate, and the variance in~\eqref{eq:inflowvariance} is strictly positive. Theorem~\ref{t:shallow} and monotone convergence give infinite mean. The deep derivative estimate follows from Corollary~\ref{c:w6deep} and~\eqref{eq:beff}.
\end{proof}
\begin{cor}[Exponential asymptotics at the lower endpoint of immigration]\label{c:inflowloweredge}
 Put $D_T=bu_T+x_0j_T>0$. Then
 \begin{equation}\label{eq:inflowloweredge}
 \lim_{y\downarrow0}y\log\mu_T([B_T,B_T+y])=-\frac{D_T^2}{8\nu^2}.
 \end{equation}
\end{cor}
\begin{proof}
 Write $\widetilde\mu_T$ for the measure shifted to $y=z-B_T$ and $F(s)$ for its Laplace transform. By Theorem~\ref{t:inflowmix} and Corollary~\ref{c:w6deep},
 \[
 \log F(s)=\log(e^{sB_T}p_{\nu^2 s/2}(T))=-D_T\sqrt{s}/(\nu\sqrt2)-\kappa_T/\nu^2+O(s^{-1/2}).
 \]
 De Bruijn's exponential Tauberian theorem (\cite{BGT}, Theorem 4.12.9) gives equivalence of $-\log F(s)\sim A\sqrt{s}$ and $-\log\widetilde\mu_T([0,y])\sim A^2/(4y)$. Substitute $A=D_T/(\nu\sqrt2)$. This is a logarithmic asymptotic only; we make no claim on the existence of a density or on the multiplicative prefactor.
\end{proof}
\begin{prop}[Infinite divisibility of immigration and the small-jump exponent]\label{p:inflowID}
 For fixed $T,\lambda,\nu,\alpha$ make dependence on immigration and initial value $(b,x_0)$ explicit. The probability measures $\mu_T/p_0(T)$ form a convolution semigroup in $(b,x_0)$ (set $(0,0)$ to $\delta_0$). In particular, with $I\sim\mu_T/p_0(T)$, $I-B_T$ is nonnegative and infinitely divisible. Its Laplace exponent
 \begin{align*}
 \Phi_T(s)&=-\log\E e^{-s(I-B_T)}\\
 &=\nu^{-2}\{b(U_{\nu^2s/2}-U_0)+x_0(J_{\nu^2s/2}-J_0)\}
 \end{align*}
 has the drift-free and killing-free L\'evy--Khintchine representation
 \begin{equation}\label{eq:inflowLK}
 \Phi_T(s)=\int_{(0,\infty)}(1-e^{-sy})\Pi_T(dy).
 \end{equation}
 For $D_T=bu_T+x_0j_T$,
 \begin{equation}\label{eq:inflowlevytail}
 \Pi_T((y,\infty))\sim\frac{D_T}{\nu\sqrt{2\pi}}y^{-1/2}\quad(y\downarrow0),\qquad \int_{(1,\infty)}y\Pi_T(dy)=\infty.
 \end{equation}
 Further, for $t>0$ let $I^{(t)}$ denote the limiting immigration with $(b,x_0)$ replaced by $(tb,tx_0)$. As $t\downarrow0$,
 \begin{equation}\label{eq:inflowstable}
 t^{-2}(I^{(t)}-tB_T)\Rightarrow S_{1/2},\qquad \E e^{-s S_{1/2}}=\exp[-D_T\sqrt{s}/(\nu\sqrt2)].
 \end{equation}
 Here $I^{(t)}$ has the normalized immigration law at the fixed observation time $T$ for the scaled parameters.
\end{prop}
\begin{proof}
 The normalized Laplace transform from Theorems~\ref{t:profile} and \ref{t:inflowmix} is $\exp[-sB_T-\Phi_T(s)]$. Since Riccati quantities do not depend on $b,x_0$, parameter addition corresponds to products and proportional scaling to powers of transforms. Uniqueness yields the convolution semigroup. For the excess, $e^{-t\Phi_T(s)}$ is also a probability Laplace transform for every $t>0$ and tends to one at $t\downarrow0$. By the nonnegative convolution semigroup L\'evy--Khintchine theorem (\cite{SSV}, Theorems 3.2, 5.2), $\Phi_T$ is a Bernstein function with killing $\Phi_T(0)=0$ and drift $\lim_{s\to\infty}\Phi_T(s)/s=0$; the latter follows from $\Phi_T(s)\sim D_T\sqrt{s}/(\nu\sqrt2)$ in Corollary~\ref{c:w6deep}. Tonelli gives $\Phi_T(s)/s=\int_0^\infty e^{-sy}\Pi_T((y,\infty))dy$. Karamata's Tauberian and monotone density theorems at zero (\cite{BGT}, \S1.7) yield the first formula of \eqref{eq:inflowlevytail}. The infinite right derivative at zero follows from Theorem~\ref{t:shallow}, and $\int_{(0,1]}y\Pi_T(dy)<\infty$ gives the second formula. Finally use $t\Phi_T(s/t^2)\to D_T\sqrt s/(\nu\sqrt2)$ in the continuity theorem for Laplace transforms.
\end{proof}
 The semigroup parameter scales $(b,x_0)$ at fixed maturity $T$. No independence of increments in physical time is implied.
\begin{prop}[Shallow divergence and upper tail of immigration]\label{p:inflowtail}
 For $0<\beta<1$ and a positive slowly varying function $\mathcal L_{\rm sv}$, the statements $\mu_T((y,\infty))\sim y^{-\beta}\mathcal L_{\rm sv}(y)$ ($y\to\infty$) and
 \begin{equation}\label{eq:inflowtail}
 b_{\rm eff}(\theta)\sim\frac{\beta\Gamma(1-\beta)}{p_0(T)}\left(\frac{2\theta}{\nu^2}\right)^{\beta-1}\mathcal L_{\rm sv}\left(\frac{\nu^2}{2\theta}\right)\quad(\theta\downarrow0)
 \end{equation}
 are equivalent.
\end{prop}
\begin{proof}
 Set $s=2\theta/\nu^2$, $F_I(s)=p_{\nu^2 s/2}(T)$ and $D(s)=p_0(T)-F_I(s)$. Tonelli gives $D(s)=s\int_0^\infty e^{-sy}\mu_T((y,\infty))dy$. By Karamata's Tauberian and monotone density theorems (\cite{BGT}, \S1.7), the tail assumption is equivalent to $D(s)\sim\Gamma(1-\beta)s^\beta\mathcal L_{\rm sv}(1/s)$. Since $D'$ is nonnegative and nonincreasing, secant bounds give $D'(s)\sim\beta\Gamma(1-\beta)s^{\beta-1}\mathcal L_{\rm sv}(1/s)$. The converse follows from $D(s)=\int_0^s D'(u)du$ and Karamata's integration theorem. Finally use $D'(s)=F_I(s)b_{\rm eff}(\nu^2 s/2)$ and $F_I(s)\to p_0(T)$.
\end{proof}
 The power exponent and two-sided upper-tail bounds are identified in Theorem~\ref{t:shallowpower}; regular variation and the asymptotic constant are established subsequently. The exponential mixture with random Feller immigration is a conditional joint limit at a single time. It gives neither pointwise convergence of the conditional transition kernels for each immigration value at finite $n$ nor the joint immigration law of two solutions.

\subsection{Higher moments and immigration density at positive depths}
\begin{thm}[All fixed-order moments of boundary-conditioned immigration]\label{t:inflowallmom}
 For general parameters and any fixed $p>0$, $\varepsilon_n\to0$ and $\log(1/\varepsilon_n)/C_n\to\theta>0$,
 \begin{equation}\label{eq:inflowallmom}
 \E[I_n(T)^p\mid X_T^n\le\varepsilon_n]
 \longrightarrow \int z^p\,\mu_{T,\theta}(dz).
 \end{equation}
 The same convergence holds for the $p$-th moment of $(m_n*X^n)(T)/C_n$ (replace $z^p$ on the right by $(z-B_T)^p$). In particular,
 \[
 \lim_n\operatorname{Var}(I_n(T)\mid X_T^n\le\varepsilon_n)=-\frac{\nu^2}{2}b_{\rm eff}'(\theta).
 \]
 When $\theta=0$, the conditional moments of $p\ge1$ diverge to $+\infty$.
\end{thm}
\begin{proof}
 First prove $\sup_{n,t\le T}\|X_t^n\|_j<\infty$ for every fixed $j\ge2$. All moments for finite kernels are finite by linear growth. Drop $-\lambda k_n*X^n\le0$ in the Volterra representation and use nonnegativity to obtain $X_t^n\le x_0+b\int_0^t k_n+|\nu\int_0^t k_n(t-u)\sqrt{X_u^n}d\mathcal W_u|$. BDG, weighted Jensen and $\int_0^T k_n^2\le\int_0^T t^{-2\alpha}dt$ imply that $M_j=\sup_{t\le T}\E|X_t^n|^j$ satisfies $M_j\le K_j(1+M_j^{1/2})$, hence is bounded uniformly in the kernel. Jensen gives other positive orders.
 Write $A_n=1+d_n/C_n$. Minkowski's inequality and the monotonicity calculation of Lemma~\ref{l:inflowfreeze} applied to $L^j$ give, for $j\ge1$,
 \[
 \sup_{t\le T}\|I_n(t)\|_j\le K_j A_n,\qquad
 \|I_n(t)-I_n(s)\|_j\le K_j d_n^2|t-s|/C_n.
 \]
 Fix integer $k\ge1$ and choose the terminal length in Lemma~\ref{l:inflowfreeze} as $\tau_n=C_n^{-r}$, $r>2/\alpha-1+k(1/\alpha-1)$. With $s=T-\tau_n,F_t,v$ from that lemma, integrate It\^o's formula against the nonnegative input weight $G=I_n(s)^k$. For fixed $n,q$ higher moments make the weighted stochastic integral a true martingale. Cauchy--Schwarz gives $\E[G|I_n(t)-I_n(s)|]\le K_k A_n^k d_n^2\tau_n/C_n$. Hence for $q=e^{\eta C_n}$ and $\eta>0$,
 \[
 |\E[G(F_T-F_s)]|\le K_{k,\eta}A_n^k d_n^2\tau_n/C_n=o(1).
 \]
 Also $|x^k-y^k|\le k|x-y|(x+y)^{k-1}$ and H\"older's inequality yield $\E|I_n(T)^k-I_n(s)^k|\le K_k A_n^{k-1}d_n^2\tau_n/C_n=o(1)$.
 The two coefficients of $F_s$ satisfy the ratio convergence in Lemma~\ref{l:terminalcir}. The expression $z^k e^{-c z}$ and its coefficient derivatives are uniformly bounded when $c$ is near a positive constant, so uniform replacement is valid also with weight $z^k$. Therefore
 \[
 \E[I_n(T)^k e^{-e^{\eta C_n}X_T^n}]
 -\E[I_n(s)^k e^{-Q_nX_s^n-2\eta I_n(s)/\nu^2}]=o(1).
 \]
 Weak convergence of the input measures from Lemma~\ref{l:inflowfreeze} and Theorem~\ref{t:inflowmix} holds for this $r$ as well, and the test $z^ke^{-2\eta z/\nu^2}$ is bounded continuous. Thus the weighted transform on the left tends to $\int z^ke^{-2\eta z/\nu^2}\mu_T(dz)$.
 Taking $\eta=\theta/2$ and using $q\varepsilon_n\to0$ gives
 \[
 \E[I_n(T)^k\ind_{\{X_T^n\le\varepsilon_n\}}]
 \le e^{q\varepsilon_n}\E[I_n(T)^k e^{-q X_T^n}]=O(1).
 \]
 For any $p>0$ choose integer $k>p$. Since the window probability tends to $p_\theta(T)>0$, the conditional $p$-th moments are uniformly integrable. Weak convergence in Theorem~\ref{t:inflowmix} yields~\eqref{eq:inflowallmom}. The same truncation and uniform integrability apply after subtracting the bare immigration $b+x_0\ell_n(T)\to B_T$. The variance identity follows from Theorem~\ref{t:effective}. For $\theta=0$, conditional weak convergence and infinite mean from Corollary~\ref{c:inflowstrict} make the liminf of truncated moments arbitrarily large ($p\ge1$).
\end{proof}
\begin{prop}[Smooth density of limiting immigration]\label{p:inflowdensity}
 $I\sim\mu_T/p_0(T)$ has a $C^\infty$ density $f_T$ on $\R$. There exists $K,A>0$ such that for every integer $j\ge0$,
 \begin{equation}\label{eq:inflowdensity}
 \|f_T^{(j)}\|_\infty\le K A^j(2j+1)!.
 \end{equation}
 $f_T$ and all its derivatives vanish on and below $B_T$. The positively tilted law $\mu_{T,\theta}$ also has a smooth density. The joint limit of Theorem~\ref{t:inflowmix} conditional on subexponential windows has joint density on $w>0,z>B_T$
 \[
 f_{Z,I}(w,z)=\frac{2z}{\nu^2}e^{-2zw/\nu^2}f_T(z).
 \]
\end{prop}
\begin{proof}
 By Proposition~\ref{p:inflowID}, the characteristic function $\varphi(u)$ of $Y=I-B_T$ is
 \[
 -\log|\varphi(u)|=\int_{(0,\infty)}(1-\cos(uy))\Pi_T(dy).
 \]
 Set $c_T=D_T/(\nu\sqrt{2\pi})>0$, so $\Pi_T((y,\infty))\sim c_T y^{-1/2}$. Thus for $|u|\to\infty$,
 \[
 \Pi_T((|u|^{-1},2|u|^{-1}])\sim c_T(1-2^{-1/2})\sqrt{|u|}.
 \]
 A positive lower bound of $1-\cos v$ on $[1,2]$ gives $|\varphi(u)|\le K_0e^{-c\sqrt{|u|}}$ (enlarge the constant to cover all real $u$). Fourier inversion gives existence of the density and all derivatives, and
 \[
 \|f_T^{(j)}\|_\infty\le \frac{K_0}{\pi}\int_0^\infty u^j e^{-c\sqrt{u}}du
 =\frac{2K_0}{\pi c^{2j+2}}\Gamma(2j+2).
 \]
 This gives~\eqref{eq:inflowdensity}. The support endpoint and continuity imply that the density is identically zero on $z<B_T$; smoothness implies vanishing of all derivatives at $B_T$. The tilted density is $p_0 e^{-2\theta z/\nu^2}f_T(z)/p_\theta$. The final formula follows from the conditional exponential density.
\end{proof}
 This density estimate relies on the small jumps of the L\'evy measure; it identifies neither the upper-tail exponent nor the multiplicative density asymptotics at the lower endpoint.

\subsection{Local limit in logarithmic depth and the joint immigration measure}
\begin{lem}[Local logarithmic width for the terminal CIR kernel]\label{l:localcirband}
 Consider the terminal kernel of Lemma~\ref{l:terminalcir}. Assume $\widehat\mu_n(dz)=\E[e^{-Q_n V_n^-};\widehat I_n\in dz]\Rightarrow\mu_T(dz)$ and $\log S_n=o(C_n)$. Set $q_n\to\infty$, $\log q_n/C_n\to\theta\ge0$ and $q_n S_n/C_n\to\infty$. Fix $0<a_1<a_2<\infty$ and a bounded nonnegative continuous function $\chi$. For $\theta=0$ assume that $\chi$ has compact support. Then
 \begin{equation}\label{eq:localcirband}
 C_n\E\big[\chi(\widehat I_n)(e^{-a_1 q_n V_n}-e^{-a_2 q_n V_n})\big]
 \longrightarrow D_\theta(\chi)\log(a_2/a_1),\quad
 D_\theta(\chi)=\frac{2}{\nu^2}\int z\chi(z)e^{-2\theta z/\nu^2}\mu_T(dz).
 \end{equation}
 For any $0<r<R<\infty$, the corresponding annular probability satisfies
 \begin{equation}\label{eq:localcirannulus}
 C_n\E[\chi(\widehat I_n);r\le q_n V_n\le R]
 \longrightarrow D_\theta(\chi)\log(R/r).
 \end{equation}
\end{lem}
\begin{proof}
 Fix inputs $x=V_n^-$ and $z=\widehat I_n$, and set $A_n(t)=S_n t q_n/(1+S_n t q_n)$, $u_n(t)=2\log(1+S_n t q_n)/(\nu^2 C_n)$. The conditional transform is $H_n(t)=\exp[-Q_n A_n(t)x-u_n(t)z]$. For $t\in[a_1,a_2]$ the exact identity is
 \[
 -C_n t H_n'(t)=H_n(t)\left[\frac{C_nQ_n A_n(t)x}{1+S_n t q_n}
 +\frac{2z}{\nu^2}A_n(t)\right].
 \]
 After multiplication by $H_n(t)$, the first term in brackets is bounded above by $C_n/(e(1+S_n t q_n))=o(1)$ uniformly over inputs and $t\in[a_1,a_2]$, since $ye^{-y}\le1/e$ for $y\ge0$. In the second term $A_n\to1$ and $u_n\to2\theta/\nu^2$ hold uniformly on $[a_1,a_2]$. For $\theta>0$ use uniform boundedness and continuity in coefficients of $z\chi(z)e^{-u_n(t)z}$; for $\theta=0$ use compact support of $\chi$. Replace $e^{-Q_n A_n(t)x}$ uniformly by $e^{-Q_nx}$ and apply weak convergence. The weighted expectation with $\chi(z)$ tends to $D_\theta(\chi)$. Integrate over $dt/t$ to obtain~\eqref{eq:localcirband}.
 To pass to annular probabilities, set $Y_n=q_nV_n$, $w(y)=e^{-y}-e^{-2y}$ and use the finite nonnegative measure $\zeta_n(dy)=C_n\E[\chi(\widehat I_n)w(Y_n);Y_n\in dy]$. For all $t\ge0$ its transform converges to $D_\theta(\chi)\log((t+2)/(t+1))$ by \eqref{eq:localcirband}. This is the transform of the finite measure $D_\theta(\chi)w(y)dy/y$ and includes $t=0$, so weak convergence follows. On $[r,R]$ the function $w$ is positive with bounded reciprocal, and the limiting measure has no atoms at either endpoint. Testing against $\ind_{[r,R]}/w$ yields~\eqref{eq:localcirannulus}.
\end{proof}

\begin{thm}[Continuous-time local limit in logarithmic depth]\label{t:localannulus}
 For general parameters let $q_n\to\infty$ and $\log q_n/C_n\to\theta\in[0,\infty)$. When $\theta=0$ assume in addition $q_n C_n/d_n^2\to\infty$. For any $0<r<R<\infty$,
 \begin{equation}\label{eq:localannulus}
 C_n\Pp(r\le q_n X_T^n\le R,\ I_n(T)\in dz)
 \longrightarrow \frac{2\log(R/r)}{\nu^2}z e^{-2\theta z/\nu^2}\mu_T(dz)
 \end{equation}
 holds. For $\theta>0$ this is weak convergence of finite measures (including all immigration moments of fixed order $p>0$); for $\theta=0$ it is vague convergence. In particular, when $\theta>0$,
 \[
 C_n\Pp(r/q_n\le X_T^n\le R/q_n)\to -p_\theta'(T)\log(R/r)
 =\frac{2b_{\rm eff}(\theta)}{\nu^2}p_\theta(T)\log(R/r).
 \]
 When $\theta=0$ the annular probability itself tends to zero but $C_n\Pp(r/q_n\le X_T^n\le R/q_n)\to+\infty$.
\end{thm}
\begin{proof}
 Set $C=C_n,d=d_n$. For $\theta>0$ take $\tau_n=C^{-r_*}$ (fixed $r_*>2/\alpha$), and for $\theta=0$ take $\tau_n=(d^2 q_n C)^{-1/2}$. Both satisfy $\tau_n d^2\to0$, $q_n C\tau_n\to\infty$, $\log\tau_n=o(C)$ and $(d+\lambda C)\tau_n\to0$. Put $s=T-\tau_n$ and let $S_n,Q_n$ be the coefficients of Lemma~\ref{l:terminalcir}. Then $S_n\sim\nu^2 C^2\tau_n/2\to0$, $Q_n\to\infty$, $\log S_n=o(C)$ and $q_n S_n/C\to\infty$.
 Denote by $V_n$ the value obtained from true input $(X_s^n,I_n(s))$ by an independent terminal CIR step. The weighted input measure converges weakly to $\mu_T$. Indeed its mass tends to $p_0(T)$ by the moving-time subexponential transform (proof of Lemma~\ref{l:moving}). The It\^o estimate of Lemma~\ref{l:inflowfreeze} is bounded by $Kd^2\tau_n C^{-2}\log(1+S_n q)$ for any step length, tending to zero for $q=e^{\eta C}$ (fixed $\eta>0$). Uniform replacement in Lemma~\ref{l:terminalcir} and the transform limit in Theorem~\ref{t:profile} yield convergence of the positive-argument transform of the input measure to $p_\eta(T)$. The uniqueness argument of Theorem~\ref{t:inflowmix} gives weak convergence.
 Take bounded nonnegative Lipschitz $\chi$ with compact support when $\theta=0$. For each fixed $a>0$ multiply the It\^o estimate above by input weight $\chi(I_n(s))$ and use $\E|I_n(T)-I_n(s)|\le Kd^2\tau_n/C$ to get
 \[
 C\left|\E[\chi(I_n(T))e^{-a q_n X_T^n}]-\E[\chi(I_n(s))e^{-a q_n V_n}]\right|
 \le K_\chi d^2\tau_n\left[1+C^{-1}\log(1+S_n a q_n)\right]=o(1).
 \]
 The last bound follows from the boundedness of $\log q_n/C$. Thus the transform-difference limit in Lemma~\ref{l:localcirband} applies also to the true terminal value. Repeat the finite-measure argument using $w$ in that lemma to identify the annular probability weighted by $\chi(I_n(T))$. For $\theta>0$ we may also use $\chi=1$, so total mass convergence together with vague convergence against compactly supported Lipschitz tests gives weak convergence. For $\theta=0$ compactly supported tests give vague convergence.
 For moment convergence at positive depths fix an integer $k\ge1$, use the weight $\chi(z)=z^k$ and choose $\tau_n=C^{-r_*}$ with $r_*>2/\alpha+k(1/\alpha-1)$. The uniform state moments and $L^j$ immigration estimate of Theorem~\ref{t:inflowallmom} imply, with $A_n=1+d/C$, that the It\^o and weight-replacement errors multiplied by $C$ are $O_k(A_n^k d^2\tau_n)=o(1)$. The terms $z^k e^{-u_n(t)z}$ and $z^{k+1}e^{-u_n(t)z}$ in the conditional terminal-transform derivative are uniformly bounded by positive-depth tilting. The same transform-difference and $w$ argument gives integer moment convergence for the annular measures. Any $p>0$ follows by truncation using an integer $k>p$ bound.
 For $\theta=0$ both window probabilities tend to $p_0(T)$ (the lower endpoint of the closed interval may also be bounded using window $r/2$), so the annular probability vanishes. However $\int z\mu_T(dz)=\infty$ (Corollary~\ref{c:inflowstrict}); increasing nonnegative compactly supported Lipschitz weights to one makes the liminf of the annular probability multiplied by $C$ arbitrarily large.
\end{proof}
 At positive depth the theorem gives the first-order asymptotics for a local logarithmic window. In shallow windows the rescaled probability diverges. The argument gives no comparison of its rate with $-p'_{\zeta_n}(T)$ when $\zeta_n=\log q_n/C_n\downarrow0$. In particular, for any positive sequence $h_n\downarrow0$ satisfying $h_n C_nd_n^2\to0$ and $\log(1/h_n)=o(C_n)$, the choice $q_n=(\nu^2C_n^2h_n)^{-1}$ gives an annular probability that decays more slowly than $1/C_n$.

\begin{cor}[Uniform local limits on compact positive depth intervals]\label{c:localuniform}
 Let $0<\delta<M<\infty$ and $0<r<R<\infty$. Put $Z_n=\log(1/X_T^n)/C_n$ and $f_Z(\theta)=-p'_\theta(T)>0$. Then
 \[
 \sup_{\theta\in[\delta,M]}\left|C_n\Pp\left(\theta-\frac{\log R}{C_n}\le Z_n\le\theta-\frac{\log r}{C_n}\right)-f_Z(\theta)\log(R/r)\right|\to0.
 \]
 The same uniform convergence holds with any fixed bounded continuous immigration test or fixed power $z^p$ ($p>0$), replacing density $f_Z$ on the right by the corresponding $D_\theta(\chi)$. Here $D_\theta(\chi)$ is defined in Lemma~\ref{l:localcirband}.
\end{cor}
\begin{proof}
 If uniform convergence fails, choose $\theta_n\in[\delta,M]$ with error bounded away from zero. Pass to a subsequence with $\theta_n\to\theta\in[\delta,M]$. Then $q_n=e^{C_n\theta_n}$ satisfies Theorem~\ref{t:localannulus}. Weak or moment convergence at positive depth makes the left side converge to $D_\theta(\chi)\log(R/r)$. By exponential weighting, $D_\theta(\chi)$ is continuous on $[\delta,M]$, a contradiction. Split signed bounded continuous tests into positive and negative parts.
\end{proof}
 The logarithmic interval has width $\log(R/r)/C_n$. At positive depths its mass is asymptotic to this width times the density of the limiting depth.

\subsection{Observations separated by exponentially short intervals}
At a single time, a depth $\theta$ probes the state on the scale $e^{-\theta C_n}$. We now let the time between observations shrink on the same logarithmic scale. For $\kappa>0$ put
\[
 d_\kappa(\theta_1,\theta_2)
 =\max\{\theta_1,\theta_2,\theta_1+\theta_2-\kappa\}.
\]

\begin{thm}[Two-time boundary law]\label{t:twotime}
Let $t_{1,n}<t_{2,n}$ tend to $T>0$, with $\Delta_n=t_{2,n}-t_{1,n}$ and
$C_n^{-1}\log(1/\Delta_n)\to\kappa\in(0,\infty)$. Suppose $a_{i,n}>0$ tend to zero with $C_n^{-1}\log(1/a_{i,n})\to\theta_i\in[0,\infty)$ for $i=1,2$. Then
\[
 \Pp(X_{t_{1,n}}^n\le a_{1,n},\,X_{t_{2,n}}^n\le a_{2,n},\,I_n(t_{1,n})\in dz)
 \ \Rightarrow\
 e^{-2d_\kappa(\theta_1,\theta_2)z/\nu^2}\mu_T(dz)
\]
as finite measures. The same limit holds with $I_n(t_{2,n})$ in place of $I_n(t_{1,n})$.
\end{thm}
\begin{proof}
Fix $r_1,r_2>0$ and put $q_i=r_i/a_{i,n}$, $a=d_n+\lambda C_n$ and
\[
 S=\frac{\nu^2 C_n^2}{2a}(1-e^{-a\Delta_n}),\qquad
 Q=q_1+\frac{e^{-a\Delta_n}q_2}{1+Sq_2},\qquad
 u_n=\frac{2\log(1+Sq_2)}{\nu^2 C_n}.
\]
In the proof of Lemma~\ref{l:inflowfreeze}, use the interval $[t_{1,n},t_{2,n}]$ and the weight $G=e^{-q_1 X_{t_{1,n}}^n-u I_n(t_{1,n})}$, $u\ge0$. The immigration increment has $L^1$ norm at most $K d_n^2\Delta_n/C_n$ throughout this interval. Integrating the CIR Riccati coefficient gives
\begin{align*}
 &\left|\E e^{-q_1 X_{t_{1,n}}^n-q_2 X_{t_{2,n}}^n-u I_n(t_{1,n})}
       -\E e^{-Q X_{t_{1,n}}^n-(u+u_n)I_n(t_{1,n})}\right|\\
 &\hspace{35mm}\le K d_n^2\Delta_n C_n^{-2}\log(1+Sq_2)=o(1).
\end{align*}
Here $d_n$ grows polynomially and $S\sim\nu^2 C_n^2\Delta_n/2$. In particular $\log S/C_n\to-\kappa$. Keeping the full denominator $1+Sq_2$ gives
\[
 u_n\to u_*=\frac{2}{\nu^2}(\theta_2-\kappa)_+,\qquad
 C_n^{-1}\log Q\to d=\max\{\theta_1,\min(\theta_2,\kappa)\}.
\]
Indeed, $0\le \log(1+x)-(\log x)_+\le\log 2$ for $x>0$. Applying this inequality first to $Sq_2$ and then to the ratio of the two summands of $Q$ gives both limits even when $\theta_2=\kappa$.

Since $Q\ge q_1\to\infty$, Corollary~\ref{c:movingjoint} implies
\[
 \E[e^{-Q X_{t_{1,n}}^n}\ind_{\{I_n(t_{1,n})\in dz\}}]
 \ \Rightarrow\ e^{-2dz/\nu^2}\mu_T(dz).
\]
Indeed, integrate the window measures with thresholds $y/Q$ against $e^{-y}dy$ on $(0,\infty)$ and apply dominated convergence to each bounded continuous test. These finite measures are tight. Thus we can use the varying test $e^{-(u+u_n)z}$ by first restricting $z$ to a compact set. This also covers $u=u_*=0$. The joint transform tends to
\[
 \int e^{-(u+2d_\kappa(\theta_1,\theta_2)/\nu^2)z}\mu_T(dz),
\]
because $d+(\theta_2-\kappa)_+=d_\kappa(\theta_1,\theta_2)$.

Write $W_n$ for the indicator of the two windows and $H_n=\exp(-q_1X_{t_{1,n}}^n-q_2X_{t_{2,n}}^n)$. Then
$H_n-e^{-\min(r_1,r_2)}\le W_n\le e^{r_1+r_2}H_n$.
Multiply by $e^{-u I_n(t_{1,n})}$ and take expectations. After passing to the limit in $n$, send both $r_i$ to infinity in the lower bound and to zero in the upper bound. This proves convergence of the Laplace transforms including their masses at $u=0$. The immigration increment estimate gives the same transforms at $t_{2,n}$.
\end{proof}

In particular, given $X_{t_{1,n}}^n\le e^{-\theta C_n}$, the probability of being in the same window at $t_{2,n}$ tends to
\[
 \begin{cases}
  1,&0<\theta\le\kappa,\\
  p_{2\theta-\kappa}(T)/p_\theta(T),&\theta>\kappa .
 \end{cases}
\]
The limiting pair of depths can be sampled as follows. With probability $1-p_0(T)$ both limiting depths are zero. Otherwise draw $z$ from $\mu_T/p_0(T)$, then draw independent exponentials $E,E_1,E_2$ of rate $2z/\nu^2$. Use $(E,E)$ if $E\le\kappa$ and $(\kappa+E_1,\kappa+E_2)$ otherwise. The joint survival function at positive depths is exactly $p_{d_\kappa(\theta_1,\theta_2)}(T)$. Indeed, below $\kappa$ the two tests use the same exponential. Above $\kappa$ both excesses must pass their respective tests, after the common event $E>\kappa$. When only one threshold exceeds $\kappa$, that threshold alone determines the probability. The marginal limits follow from Corollary~\ref{c:movingjoint} at positive depths and the first moment bound, which makes negative depths bounded away from zero negligible. These limits give tightness of the pair, and its joint survival function and marginals determine its law. The conditional probability above concerns the two observation times. The state may leave the window between them.

\begin{cor}[A fixed number of observations]\label{c:several}
Let $m\ge2$ be fixed and let $t_{1,n}<\cdots<t_{m,n}$ tend to $T>0$. Write
$\Delta_{i,n}=t_{i+1,n}-t_{i,n}$ and suppose that
\[
 \frac{\log(1/\Delta_{i,n})}{C_n}\to\kappa_i\in(0,\infty),\qquad
 a_{i,n}\to0,\qquad \frac{\log(1/a_{i,n})}{C_n}\to\theta_i\in[0,\infty),
\]
where the lag condition applies for $i<m$ and all widths are positive. Define
\[
 r_m=\theta_m,\qquad
 r_i=\max\{\theta_i,\min(r_{i+1},\kappa_i)\}\quad(i=m-1,\ldots,1),\qquad
 D=r_1+\sum_{i=1}^{m-1}(r_{i+1}-\kappa_i)_+ .
\]
Then
\[
 \Pp\bigl(X_{t_{i,n}}^n\le a_{i,n}\text{ for all }1\le i\le m\bigr)\longrightarrow p_D(T).
\]
In particular, if all depths equal $\theta$ and all lag exponents equal $\kappa$, then $D=\theta+(m-1)(\theta-\kappa)_+$.
\end{cor}
\begin{proof}
Fix $c>0$. Suppress $n$ in the times and lags and set $q_i=c/a_{i,n}$, $a=d_n+\lambda C_n$ and
$S_i=\nu^2 C_n^2(1-e^{-a\Delta_i})/(2a)$. Starting from $Q_m=q_m$ and $u_m=0$, put
\[
 Q_i=q_i+\frac{e^{-a\Delta_i}Q_{i+1}}{1+S_iQ_{i+1}},\qquad
 u_i=u_{i+1}+\frac{2}{\nu^2 C_n}\log(1+S_iQ_{i+1}).
\]
Since $\log S_i/C_n\to-\kappa_i$, the logarithmic estimates in the proof of Theorem~\ref{t:twotime} give, by backward induction,
\[
 \frac{\log Q_i}{C_n}\to r_i,\qquad
 u_i\longrightarrow\frac{2}{\nu^2}\sum_{j=i}^{m-1}(r_{j+1}-\kappa_j)_+ .
\]

Write $H_n=\exp(-\sum_{i=1}^m q_i X_{t_i}^n)$. In the expectation of $H_n$, eliminate the times in decreasing order. At step $i$ move the factor $e^{-u_{i+1}I_n(t_{i+1})}$ to time $t_i$ by replacing $I_n(t_{i+1})$ with $I_n(t_i)$. The error is at most $K u_{i+1}d_n^2\Delta_i/C_n$. All factors at times up to $t_i$ are measurable there and bounded by one. The frozen CIR estimate in Theorem~\ref{t:twotime} therefore replaces
\[
 e^{-q_iX_{t_i}^n-Q_{i+1}X_{t_{i+1}}^n-u_{i+1}I_n(t_i)}
 \quad\text{by}\quad e^{-Q_iX_{t_i}^n-u_iI_n(t_i)}
\]
inside the expectation with error at most $K d_n^2\Delta_i C_n^{-2}\log(1+S_iQ_{i+1})$. Both errors tend to zero since $u_{i+1}=O(1)$, $\log(1+S_iQ_{i+1})=O(C_n)$ and $\Delta_i$ decays exponentially. Summing over the fixed number of steps gives
\[
 \E H_n=\E e^{-Q_1X_{t_1}^n-u_1 I_n(t_1)}+o(1)\longrightarrow p_D(T).
\]
For the limit, $Q_1\ge q_1\to\infty$, so the integration against $e^{-y}dy$ in the proof of Theorem~\ref{t:twotime} applies also when $r_1=0$. The immigration tilt adds $D-r_1$ to the first depth.
For the joint indicator $W_n$, we have $H_n-e^{-c}\le W_n\le e^{mc}H_n$. After taking limits in $n$, let $c\to\infty$ in the lower bound and $c\downarrow0$ in the upper bound.
\end{proof}

\subsection{Occupation times and logarithmic depth}
Fix $T,\kappa,\theta>0$ and put $\Delta_n=e^{-\kappa C_n+o(C_n)}$ and $a_n=e^{-\theta C_n+o(C_n)}$. On $0\le t\le1$ define
\[
 H_n(t)=\ind_{\{X^n_{T+t\Delta_n}\le a_n\}},\qquad
 O_n(t)=\int_0^t H_n(u)\,du .
\]
Thus $\Delta_n O_n(t)$ is the time spent in $[0,a_n]$ between $T$ and $T+t\Delta_n$.

\begin{thm}[Occupation of an exponential window]\label{t:occupation}
Let $r=\min(\theta,\kappa)$ and set
\[
 \Xi_n=\ind_{\{X_T^n\le e^{-rC_n}\}}\exp\{-2(\theta-r)I_n(T)/\nu^2\}.
\]
Then
\[
 \E\sup_{0\le t\le1}|O_n(t)-t\Xi_n|^2\longrightarrow0,\qquad
 O_n\Rightarrow(t\mapsto t\Xi)\quad\text{in }C[0,1]
\]
with the uniform topology. For bounded continuous $f$,
\[
 \E f(\Xi)=(1-p_r(T))f(0)
 +\int f(e^{-2(\theta-r)z/\nu^2})e^{-2rz/\nu^2}\mu_T(dz).
\]
\end{thm}
\begin{proof}
Apply Corollary~\ref{c:movingjoint} at time $T$ and depth $r$ to the test $f(e^{-2(\theta-r)z/\nu^2})-f(0)$. This gives $\Xi_n\Rightarrow\Xi$ and hence $\E\Xi_n^2\to p_{2\theta-r}(T)$. For distinct fixed offsets $u,v\in[0,1]$ the lag $|u-v|\Delta_n$ has exponent $\kappa$. Since $d_\kappa(\theta,\theta)=2\theta-r$, Theorem~\ref{t:twotime} gives
\[
 \E[H_n(u)H_n(v)]\to p_{2\theta-r}(T).
\]
For $u>0$, use the same theorem at depths $r,\theta$ with the immigration weight at $T$. As $d_\kappa(r,\theta)=\theta$,
\[
 \E[\Xi_n H_n(u)]\longrightarrow
 \int e^{-2(\theta-r)z/\nu^2} e^{-2\theta z/\nu^2}\mu_T(dz)=p_{2\theta-r}(T).
\]
Bounded convergence on $[0,t]^2$ and $[0,t]$ yields $\E O_n(t)^2\to t^2p_{2\theta-r}(T)$ and $\E[\Xi_n O_n(t)]\to t p_{2\theta-r}(T)$. The diagonal and the offset zero have measure zero in the respective integrals. Expanding the square gives $\E|O_n(t)-t\Xi_n|^2\to0$.
The difference has derivative $H_n(t)-\Xi_n\in[-1,1]$ almost everywhere and is absolutely continuous. Its supremum in absolute value is bounded by the maximum on $\{j/m:0\le j\le m\}$ plus $1/m$. Taking $n\to\infty$ for fixed $m$ and then $m\to\infty$ proves the uniform estimate. The map $x\mapsto(t\mapsto tx)$ is continuous, so the asserted weak convergence follows.
\end{proof}

When $\theta\le\kappa$, $\Xi$ is Bernoulli with parameter $p_\theta(T)$. For $\theta>\kappa$, the event $\{\Xi>0\}$ has probability $p_\kappa(T)$, and on this event $\Xi<1$ almost surely since $B_T>0$. In either case $\E\Xi=p_\theta(T)$.

\begin{prop}[Oscillations of the logarithmic depth]\label{p:depthosc}
For $L>\kappa$, define
\[
 D_n(t)=\min\{L,\max\{0,C_n^{-1}\log(1/X^n_{T+t\Delta_n})\}\},\qquad 0\le t\le1,
\]
with value $L$ at zeros of the state. The laws of $D_n$ are not tight in $D[0,1]$ with the Skorokhod $J_1$ topology.
\end{prop}
\begin{proof}
Fix $\kappa<x<y<L$. By Corollary~\ref{c:movingjoint} and Theorem~\ref{t:twotime}, for every fixed $u\in(0,1]$,
\[
 \lim_{n\to\infty}\Pp(D_n(0)\ge y,\,D_n(u)<x)
 =p_y(T)-p_{x+y-\kappa}(T)=:c>0.
\]
The strict inequality follows from Theorem~\ref{t:profile}. The constant $c$ is independent of $u$.
Every $J_1$-compact set $K$ satisfies
\[
 \lim_{\delta\downarrow0}\sup_{f\in K}\sup_{0\le u\le\delta}|f(u)-f(0)|=0 .
\]
Indeed, if this failed, a sequence in $K$ with oscillations bounded away from zero at times tending to zero would have a $J_1$-convergent subsequence. The associated time changes fix zero and converge uniformly to the identity, so right continuity of the limit at zero rules out these oscillations. Choose $\delta>0$ small enough that the two suprema give a bound strictly below $y-x$. Taking $u=\delta$ gives $\liminf_n\Pp(D_n\notin K)\ge c$ for every such $K$.
\end{proof}

\section{Indicial roots and logarithmic-time renewal theory}
 Recall that $C_\alpha=2B_2$ is the coefficient of the maximal solution in Lemma~\ref{l:ric}. For $p\in(1-\alpha,1)$ put $B(p)=\ell_\alpha(p-\alpha)\mathrm B(\alpha,1-p)$. We have $B(1-\alpha)=B_2=C_\alpha/2$; $B$ is strictly increasing by monotonicity of the beta integrand and diverges as $p\uparrow1$. Hence
\begin{equation}\label{eq:shallowroot}
 B(p_*)=C_\alpha,\quad 1-\alpha<p_*<1,\qquad \beta_*=\frac{p_*+\alpha-1}{\alpha}\in(0,1)
\end{equation}
 is uniquely determined.
\begin{lem}[Long-time estimates for the difference without mean reversion]\label{l:shallowpower0}
 Let $z_1(t)=\psi_1^0(t)-C_\alpha t^{\alpha-1}$. There is $0<c<K<\infty$ such that for sufficiently large $t$, $ct^{-p_*}\le z_1(t)\le Kt^{-p_*}$.
\end{lem}
\begin{proof}
 Solutions on finite intervals agree by uniqueness in Theorem~\ref{t:unique}, defining a solution on $(0,\infty)$. Comparison and Theorem~\ref{t:w6barriers} give $z_1\ge0$ and $z_1=O(t^{\alpha/2-1})$ near zero. The difference equation is
 \[
 \mathcal A z_1+z_1^2/2=2(-L'),\qquad \mathcal A g=D_Lg+C_\alpha t^{\alpha-1}g.
 \]
 The beta integral gives $D_Lt^{-p}=-B(p)t^{\alpha-p-1}$ ($\alpha<p<1$). In particular $\mathcal A t^{-p_*}=0$. Choose $p_*<p_2<\min(1,2p_*+\alpha-1)$ (possible by $p_*>1-\alpha$). Let smooth cutoff $\chi\in[0,1]$ be zero for $t\le2$ and one for $t\ge3$, and set
 \[
 H_+=(1-\chi)t^{\alpha/2-1}+\chi(t^{-p_*}-t^{-p_2}),\qquad H_-=\chi(t^{-p_*}+t^{-p_2}).
 \]
 We have $H_+>0,H_-\ge0$. The cutoff correction to the sum or difference of pure powers is an integrable function $R$ supported in $[0,3]$; for $t>6$ it satisfies $D_L R(t)=\int_0^3L'(t-s)R(s)ds=O(t^{\alpha-2})$. Thus with $D=B(p_2)-C_\alpha>0$,
 \[
 \mathcal A H_\pm=\pm D t^{\alpha-p_2-1}+O(t^{\alpha-2}).
 \]
 Since $p_2<1$ the leading term decays more slowly than forcing $2(-L')$. Also $p_2<2p_*+\alpha-1$ gives $H_-^2=o(t^{\alpha-p_2-1})$. For sufficiently large fixed $t_0>6$, $\mathcal A H_+\ge (D/2)t^{\alpha-p_2-1}$ and $\mathcal A H_-\le-(D/2)t^{\alpha-p_2-1}$. Choose $K\ge1$ large so that $KH_+\ge z_1$ on $(0,t_0]$ (use the near-zero estimate and elsewhere continuity and $H_+>0$), and $\mathcal A(KH_+)+(KH_+)^2/2\ge2(-L')$ on $[t_0,\infty)$. Conversely choose $0<c\le1$ small so that $\mathcal A(cH_-)+(cH_-)^2/2\le2(-L')$ on $(0,\infty)$: use the negative leading term and quadratic estimate in the tail; on $[2,t_0]$ use boundedness of $H_-,D_LH_-$ and $-L'>0$; on $(0,2]$ use causality and $H_-=0$.
 For comparison use one-sided Kato (Lemma~\ref{l:kato}). The positive difference $(z_1-KH_+)^+$ from the supersolution is zero on $(0,t_0]$, and $D_L$ is nonpositive for $t>t_0$ (the difference coefficient is $C_\alpha t^{\alpha-1}+(z_1+KH_+)/2\ge0$). The Kato proof applies locally on open intervals of positive times. Convolution of this positive part with $L$ is zero at $t_0$ and continuous, then nonincreasing and nonnegative, hence identically zero. Similarly the positive difference $(cH_--z_1)^+$ from the subsolution is zero on $(0,2]$. Thus $cH_-\le z_1\le KH_+$. The result follows from $H_\pm(t)\sim t^{-p_*}$.
\end{proof}
\begin{thm}[Shallow power divergence and two-sided upper-tail bounds]\label{t:shallowpower}
 Fix $T>0,\lambda\ge0$. Let $U_\theta,J_\theta$ be the quantities in Theorem~\ref{t:w6barriers} and $U_0,J_0$ those in Theorem~\ref{t:shallow}. For $\beta_*$ from~\eqref{eq:shallowroot},
 \begin{equation}\label{eq:shallowUJ}
 U_\theta-U_0\asymp\theta^{\beta_*},\qquad J_\theta-J_0\asymp\theta^{\beta_*}\qquad(\theta\downarrow0).
 \end{equation}
 Consequently for general $x_0,b,\nu$ ($x_0+b>0$),
 \begin{align}
 p_0(T)-p_\theta(T)&\asymp\theta^{\beta_*},& b_{\rm eff}(\theta)&\asymp\theta^{\beta_*-1},\label{eq:shallowprofpower}\\
 \mu_T((y,\infty))&\asymp y^{-\beta_*}&(y&\to\infty).\label{eq:shallowtailpower}
 \end{align}
 The constants in the two-sided bounds may depend on $T$ and $\lambda$.
\end{thm}
\begin{proof}
 First take $\lambda=0$. Put $a=\theta^{1/\alpha}$. Homogeneity of $L$ makes $a^{\alpha-1}\psi_1^0(t/a)$ a solution with forcing $2\theta(-L')$ in~\eqref{eq:forced} and satisfying the mass condition of type \eqref{eq:mass}. The uniqueness proof requires only the initial mass condition $O(t^{\alpha/2})$, with no restriction on its constant. Uniqueness (Theorem~\ref{t:unique}) and $\phi_\infty^0=C_\alpha t^{\alpha-1}$ yield
 \[
 z_\theta^0(t):=\psi_\theta^0(t)-\phi_\infty^0(t)=a^{\alpha-1}z_1(t/a).
 \]
 Lemma~\ref{l:shallowpower0} gives $\int_0^T z_\theta^0\asymp a^\alpha(T/a)^{1-p_*}\asymp\theta^{\beta_*}$. Near zero $z_1$ is integrable. A lower bound for $(L*z_\theta^0)(T)$ is $L(T)\int_0^Tz_\theta^0$. For the upper bound split at fixed sufficiently large $t_0$ into $[0,at_0]$ and $[at_0,T]$. The former is $O(a^\alpha)=O(\theta)$ ($at_0<T/2$), the latter at most $K\theta^{\beta_*}\int_0^TL(T-s)s^{-p_*}ds$, with finite beta integral. This proves the case $\lambda=0$.

 For general $\lambda$ put $z_\theta^\lambda=\psi_\theta^\lambda-\phi_\infty^\lambda\ge0$ and $c_\lambda=\lambda+\phi_\infty^\lambda\ge0$. Then
 \[
 D_Lz_\theta^\lambda+c_\lambda z_\theta^\lambda+(z_\theta^\lambda)^2/2=2\theta(-L').
 \]
 By \eqref{eq:riclower}, $|c_\lambda-c_0|\le D_\lambda:=\lambda(1+C_\alpha\pi/\sin(\pi\alpha))$. The estimate $D_L(k*z)=z$ follows from $L*k=1$. Thus $z_\theta^0+D_\lambda k*z_\theta^0$ is a nonnegative supersolution of the difference equation with $c_\lambda$, while conversely $z_\theta^\lambda+D_\lambda k*z_\theta^\lambda$ is a supersolution for $c_0$. For example the former residual is $(c_\lambda-c_0+D_\lambda)z_\theta^0$ plus nonnegative terms. The initial mass of the positive difference is $O(t^{\alpha/2})$ (the integral of $k*z$ is at most $t^{1-\alpha}\int_0^t z/(1-\alpha)$). The comparison coefficient is nonnegative and bounded below near zero by a positive multiple of $t^{\alpha/2-1}$ by Theorem~\ref{t:w6barriers} and~\eqref{eq:riclower}. Apply one-sided Kato and Lemma~\ref{l:weighted} to obtain
 \[
 z_\theta^\lambda\le z_\theta^0+D_\lambda k*z_\theta^0,\qquad z_\theta^0\le z_\theta^\lambda+D_\lambda k*z_\theta^\lambda.
 \]
 Integrating in time compares the integrals with constant $1+D_\lambda\int_0^T k$. Convolving with $L$ compares them with constant $1+D_\lambda/L(T)$ by $L*k=1$ and $\int_0^Tz\le(L*z)(T)/L(T)$. Thus~\eqref{eq:shallowUJ} holds also for general $\lambda$.

 Set $F(\theta)=-\log(p_\theta/p_0)$. The profile gives $F(\theta)=(2B_T\theta+b(U_\theta-U_0)+x_0(J_\theta-J_0))/\nu^2$, hence $c\theta^{\beta_*}\le F(\theta)\le K\theta^{\beta_*}$ and $p_0-p_\theta=p_0(1-e^{-F(\theta)})\asymp\theta^{\beta_*}$. Since $F$ is concave and $F(0)=0$, $F'(\theta)\le F(\theta)/\theta$. Fix $M>1$ so that $cM^{\beta_*}>2K$. Concavity bounds $F'(\theta)$ below by the secant slope from $\theta$ to $M\theta$, so $F'(\theta)\ge(F(M\theta)-F(\theta))/((M-1)\theta)\gtrsim\theta^{\beta_*-1}$. The effective immigration identity~\eqref{eq:beff} yields~\eqref{eq:shallowprofpower}.

 Finally $D(s)=p_0-p_{\nu^2s/2}=\int(1-e^{-sz})\mu_T(dz)\asymp s^{\beta_*}$. The relation $D(1/y)\ge(1-e^{-1})\mu_T((y,\infty))$ gives the upper-tail bound and $\int_{[0,y]}z\mu_T(dz)\le\int_0^y\mu_T((t,\infty))dt\le K_1y^{1-\beta_*}$ for $y\ge1$. For fixed $\varepsilon\in(0,1)$, $D(\varepsilon/y)\le K_1\varepsilon y^{-\beta_*}+\mu_T((y,\infty))$. The lower bound $D(\varepsilon/y)\ge c_1\varepsilon^{\beta_*}y^{-\beta_*}$ and $\beta_*<1$ give the lower-tail bound on choosing fixed $\varepsilon$ sufficiently small.
\end{proof}
\begin{cor}[Shallow density and moment threshold]\label{c:shallowmoment}
 $f_Z(\theta)=-p_\theta'(T)\asymp\theta^{\beta_*-1}$ as $\theta\downarrow0$. For $I\sim\mu_T/p_0(T)$ and $r>0$, the conditions $\E I^r<\infty$ and $r<\beta_*$ are equivalent. In particular,
\[\lim_{y\to\infty}\log\mu_T((y,\infty))/\log y=-\beta_*,\]
and $\beta_*$ is independent of $\lambda,b,x_0,\nu,T$.
\end{cor}
\begin{proof}
 Use $f_Z=2p_\theta b_{\rm eff}/\nu^2$ and Theorem~\ref{t:shallowpower}. For moments apply the two-sided tail bounds to $\E I^r=r\int_0^\infty y^{r-1}\Pp(I>y)dy$.
\end{proof}
 The next subsection identifies the asymptotic constant and establishes regular variation.

 The endpoint limits of the exponent are explicit. Put $p=1-\alpha+\alpha\beta$. For fixed $0<\beta<1$, as $\alpha\downarrow0$ we have $B(p)\to(2-\beta)/(1-\beta)$ and $C_\alpha\to4$ by the beta expansion at zero. Bracketing the root by strict monotonicity yields $\beta_*\to2/3$. On the other hand for $\alpha\uparrow1/2$, $C_\alpha\to0$, and $B(p)$ corresponding to any fixed $\beta>0$ has a positive limit. The same comparison gives $\beta_*\to0$.

\subsection{Logarithmic-time renewal equation and shallow asymptotic constant}
 Write $p=p_*$, $\beta=\beta_*$ and $r_0=1-p$ for short. We have $r_0,\alpha\beta>0$. Removing the critical power in logarithmic time $x=\log t$ yields a causal renewal operator associated with a zero of the Mellin multiplier.
\begin{lem}[Logarithmic-time operator and potential kernel]\label{l:logrenewal}
 Set $\rho(y)=\ell_\alpha(1-\alpha)e^{-r_0y}(1-e^{-y})^{\alpha-2}$ ($y>0$) and $R(y)=\int_y^\infty\rho(v)dv$ ($y>0$, zero for negative arguments). With $F(x)=e^{px}z(e^x)$,
 \begin{equation}\label{eq:logop}
 e^{(p+1-\alpha)x}\mathcal A z(e^x)=\mathcal D F(x),\qquad
 \mathcal D F=(R*F)'=\int_0^\infty(F(x)-F(x-y))\rho(y)dy .
 \end{equation}
 The equality is distributional ($z$ locally continuous at positive times and integrable at zero; the last integral is interpreted distributionally). In logarithmic time $x\in\R$, a causal kernel $K$ acts on the entire past by
 \[
 (K*F)(x)=\int_0^\infty K(y)F(x-y)\,dy .
 \]
 We extend causal kernels by zero on $(-\infty,0)$ and write $1$ for the kernel $\ind_{[0,\infty)}$ in convolution identities. The symbol is
 \[
 \kappa(s)=\int_0^\infty(1-e^{-sy})\rho(y)dy=C_\alpha-B(p-s),\quad
 m=\int_0^\infty y\rho(y)dy=B'(p)>0
 \]
 with $\operatorname{Re}\kappa(i\tau)>0$ ($\tau\ne0$). A causal potential density $u$ exists with
 \begin{equation}\label{eq:logpotential}
 \widehat u(s)=1/\kappa(s)\ (s>0),\qquad u*R=1,\qquad
 u(y)=1/m+O(e^{-r_0 y})\quad(y\ge1).
 \end{equation}
 Here $u$ is nonnegative, completely monotone and locally integrable.
\end{lem}
\begin{proof}
 Write the Marchaud formula of Lemma~\ref{l:kato} with $s/t=r\in(0,1)$ and substitute $z(t)=t^{-p}F(\log t)$. Because $D_Lt^{-p}+C_\alpha t^{\alpha-1}t^{-p}=0$ the constant part of $F(x)$ cancels; put $r=e^{-y}$ to obtain \eqref{eq:logop}. The distributional version follows by duality against tests. For small $y$ the difference is controlled by the test translation difference $O(y)$, with $\int_0^1y\rho(y)dy<\infty$. The remote-history term for large $y$ is integrable over compact $x$ by $\int_{-\infty}^a e^{r_0v}|F(v)|dv=\int_0^{e^a}|z(t)|dt<\infty$. Smooth local approximation therefore passes to distributions. Fubini (test differences cancel small jumps) gives the derivative of $R*F$. We have $R\in L^1(0,\infty)$. Acting on pure powers gives the symbol identity (first real $s$ near zero, then analytic continuation), and differentiation gives $m=B'(p)$. Since $\rho>0$ the real-part assertion on the imaginary axis follows.

 We have $\rho(y)=\ell_\alpha(1-\alpha)\sum_{j\ge0} a_j e^{-(r_0+j)y}$ and $a_j=(2-\alpha)_j/j!>0$. Hence $\rho$ is completely monotone and $\kappa$ a complete Bernstein function. The Stieltjes representation of the reciprocal of a nonzero complete Bernstein function (\cite{SSV}, Chapter 7) gives
 \[
 1/\kappa(s)=\frac1{ms}+\int_{(0,\infty)}\frac{\sigma(dr)}{s+r},\qquad
 \int\frac{\sigma(dr)}{1+r}<\infty.
 \]
 The coefficient of $1/s$ is $s/\kappa(s)\to1/m$; the constant term is zero by $\kappa(s)\uparrow\infty$, from infinite activity of $\rho$. The function $\kappa(s)=\ell_\alpha(1-\alpha)\sum_j a_j s/[(r_0+j)(r_0+j+s)]$ is analytic on $\operatorname{Re}s>-r_0$ (uniform convergence on compacts, $a_j=O((1+j)^{1-\alpha})$). On the real interval $(-r_0,0)$ it is negative and has no zeros; off the real axis its imaginary part has the sign of $\operatorname{Im}s$ (by each term $s/(r_j+s)$). Hence $1/\kappa$ is analytic in this half-plane except at zero, and Stieltjes inversion gives $\sigma((0,r_0))=0$. Put $u(y)=1/m+\int e^{-ry}\sigma(dr)$: it is locally integrable, completely monotone, and $u(y)-1/m\le e^{-r_0(y-1)}(u(1)-1/m)$ ($y\ge1$). Finally $\widehat R(s)=\kappa(s)/s$ and uniqueness of Laplace transforms give $u*R=1$.
\end{proof}
\begin{thm}[Exact critical-power asymptotics without mean reversion]\label{t:shallowconstant0}
 There is $c_*=c_*(\alpha)\in(0,\infty)$ such that for every $0<\gamma<\min(1-p,\alpha\beta)$,
 \begin{equation}\label{eq:longexact}
 z_1(t)=c_* t^{-p}+O(t^{-p-\gamma})\qquad(t\to\infty).
 \end{equation}
 Set $F(x)=e^{px}z_1(e^x)$, and take smooth $\chi\in[0,1]$ zero on $x\le0$ and one on $x\ge1$.
 \begin{align}
 g(x)={}&\chi(x)\left(2\ell_\alpha(1-\alpha)e^{-r_0x}-\tfrac12 e^{-\alpha\beta x}F(x)^2\right)\notag\\
 &+\int_0^\infty \rho(y)[\chi(x)-\chi(x-y)]F(x-y)dy .\label{eq:renewforcing}
 \end{align}
 Then $c_*=m^{-1}\int_0^\infty g(x)dx$. This representation is independent of the cutoff.
\end{thm}
\begin{proof}
 Lemma~\ref{l:logrenewal} gives $\mathcal D F=2\ell_\alpha(1-\alpha)e^{-r_0x}-e^{-\alpha\beta x}F^2/2$. The function $F$ is bounded between positive constants at $x\ge1$ (Lemma~\ref{l:shallowpower0}), and at $x\to-\infty$ satisfies $O(e^{(p+\alpha/2-1)x})$ (Theorem~\ref{t:w6barriers}). Expanding the product difference for cutoff $\widetilde F=\chi F$ gives $\mathcal D\widetilde F=g$. This holds distributionally too: the commutator integral converges by $O(y)\rho(y)$ for small $y$ and $\int_{-\infty}^1 e^{r_0v}F(v)dv<\infty$ for remote history. We have $g=0$ on $(-\infty,0]$, locally bounded continuous. The commutator at $x\ge2$ is $O(e^{-r_0x})$ (integrate over $x-y<1$). Thus $|g(x)|\le K e^{-\min(r_0,\alpha\beta)x}$ ($x\ge2$). By $\mathcal D\widetilde F=(R*\widetilde F)'$, zero history and \eqref{eq:logpotential}, $\widetilde F=u*g$. For example Laplace transformation at positive arguments gives $\widehat{\widetilde F}=\widehat g/\kappa$ and uniqueness gives the representation. The convolution is continuous and the equality holds pointwise.

 Split $u=1/m+v$. Since $v\ge0$, local integrability and $v(y)=O(e^{-r_0y})$ ($y\ge1$) give $\int_0^\infty e^{\gamma y}v(y)dy<\infty$. From $g=O(e^{-\gamma x})$ on $[0,\infty)$ follows $v*g=O(e^{-\gamma x})$. Also $m^{-1}\int_0^x g=c_*+O(e^{-\gamma x})$. From $\widetilde F=F$ on $[1,\infty)$ and the positive two-sided estimates we have $0<c_*<\infty$. Uniqueness of this limit also shows independence of the cutoff. Return to $t=e^x$ to conclude.
\end{proof}
\begin{thm}[General mean reversion and the outer linear solution]\label{t:shallowconstantlambda}
 Put $c_\lambda(t)=\lambda+\phi_\infty^\lambda(t)$ and $c_0(t)=C_\alpha t^{\alpha-1}$. For each $\lambda\ge0$ there is a nonnegative continuous function $\zeta^\lambda$ such that
 \begin{align}
 D_L\zeta^\lambda+c_\lambda\zeta^\lambda&=0\quad(t>0),\notag\\
 t^p\zeta^\lambda(t)&=c_*+O(t^{1-\alpha})\quad(t\downarrow0),\label{eq:outermatch}\\
 \theta^{-\beta}z_\theta^\lambda(t)&\longrightarrow\zeta^\lambda(t)\quad\text{locally uniformly at positive times}.\notag
 \end{align}
 The locally continuous solution satisfying this matching condition at zero is unique. Moreover,
 \begin{equation}\label{eq:exactUJ}
 \frac{U_\theta-U_0}{\theta^\beta}\to\int_0^T\zeta^\lambda(t)dt,\qquad
 \frac{J_\theta-J_0}{\theta^\beta}\to(L*\zeta^\lambda)(T).
 \end{equation}
 For $\lambda=0$ we have $\zeta^0(t)=c_*t^{-p}$, and the right sides are $c_*T^{1-p}/(1-p)$ and $c_*\ell_\alpha\mathrm B(\alpha,1-p)T^{\alpha-p}$ respectively.
\end{thm}
\begin{proof}
 Put $a=\theta^{1/\alpha}$, $F_\theta^\lambda(x)=\theta^{-\beta}t^p z_\theta^\lambda(t)$ ($t=e^x$), $d_\theta=F_\theta^\lambda-F_\theta^0$ and $V(x)=t^{1-\alpha}(c_\lambda(t)-c_0(t))$. We have $|V(x)|\le D_\lambda t^{1-\alpha}$ (proof of Theorem~\ref{t:shallowpower}). Self-similarity and Theorem~\ref{t:shallowconstant0} give $F_\theta^0(x)=F(\log(t/a))\to c_*$ locally uniformly.

 Fix $T$ and $0<a<\min(1,T)$. The two-way comparison in Theorem~\ref{t:shallowpower} and $k*k(t)=\mathrm B(1-\alpha,1-\alpha)t^{1-2\alpha}\le K_T k(t)$ give
 \[
 |z_\theta^\lambda-z_\theta^0|\le K_T k*z_\theta^0\quad(0<t\le T).
 \]
 By $z_1(t)=O(t^{\alpha/2-1})$ near zero and Lemma~\ref{l:shallowpower0}, $z_\theta^0(t)\le K\sqrt\theta\,t^{\alpha/2-1}$ ($t\le a$) and $z_\theta^0(t)\le K\theta^\beta t^{-p}$ ($t\ge a$). For $t\le a$ use the beta integral; for $t\ge2a$ split the convolution into $s\le a$ and $s\ge a$ to obtain $\theta^{-\beta}t^p(k*z_\theta^0)(t)\le K_T a^{1-\alpha}(t/a)^{p-\alpha/2}$ ($t\le a$) and $\le K_T t^{1-\alpha}$ ($t\ge2a$). The initial history in the latter is $K\theta^{1-\beta}t^{p-\alpha}=Ka^{1-p}t^{p-\alpha}\le Kt^{1-\alpha}$. The same upper bound for $a\le t\le2a$ follows by the self-similar convolution estimate on a fixed interval. Therefore
 \begin{equation}\label{eq:outerbound}
 |d_\theta(x)|\le K_T\begin{cases}a^{1-\alpha}(t/a)^{p-\alpha/2},&t\le a,\\t^{1-\alpha},&a\le t\le T.\end{cases}
 \end{equation}
 Also $F_\theta^\lambda\le K_T(t/a)^{p+\alpha/2-1}$ ($t\le a$) and $\le K_T$ ($t\ge a$). These follow from the same bound for $F_\theta^0$ and \eqref{eq:outerbound} (for small $t$ the latter power is larger by $1-\alpha$).

 The difference equation and \eqref{eq:logop} yield
 \[
 \mathcal D d_\theta=-V(F_\theta^0+d_\theta)-N_\theta,\qquad
 N_\theta=\tfrac12\theta^\beta t^{1-\alpha-p}(F_\theta^\lambda+F_\theta^0)d_\theta .
 \]
 On $t\le a$ we have $|N_\theta|\le K_T a^{1-\alpha}(t/a)^{p-\alpha}$, and on $t\ge a$ we have $|N_\theta|\le K_T\theta^\beta t^{2-2\alpha-p}$. Also $p-\alpha>0$ and $2-2\alpha-p>0$. Set $\|h\|_\eta=\sup_{x\le\log T}e^{-\eta x}|h(x)|$ with $0<\eta<\min(1-\alpha,p-\alpha,2-2\alpha-p)$; then $\|N_\theta\|_\eta\to0$ (the former by $O(a^{1-\alpha-\eta})$ and the latter by $O_T(\theta^\beta)$). Likewise $\|V(F_\theta^0-c_*)\|_\eta\to0$: bound $t\le a$ by $K a^{1-\alpha}(t/a)^{p-\alpha/2}+Kt^{1-\alpha}$, use $K t^{1-\alpha}$ for $a\le t\le\delta$ and local uniform convergence for $[\delta,T]$.

 Write the right-hand side as $h_\theta$; then $d_\theta,h_\theta=O(e^{\eta x})$ as $x\to-\infty$. Thus $R*d_\theta=1*h_\theta$ (the integration constant is zero at negative infinity). By $u*R=1$, Fubini and distributional differentiation, $d_\theta=u*h_\theta$. All causal convolutions converge absolutely by exponential weights, for instance $\int_0^\infty u(y)e^{-\eta y}dy=1/\kappa(\eta)<\infty$. Hence
 \begin{equation}\label{eq:outervolterra}
 d_\theta=-u*\{Vd_\theta+VF_\theta^0+N_\theta\}.
 \end{equation}
 This linear Volterra operator is stably invertible in the indicated weighted space. Indeed on $x\le X_0$ choose $X_0$ small so that $\sup_{x\le X_0}|V(x)|/\kappa(\eta)<1/2$ and use a contraction. Divide $[X_0,\log T]$ into finitely many intervals of length $l$ such that $\sup_{x\le\log T}|V(x)|\int_0^l u(y)dy<1/2$, move known history to the right-hand side and repeat the contraction. The history operator on each interval is bounded in the exponentially weighted norm, giving stability. Thus the solution of \eqref{eq:outervolterra} converges in this norm to $d=-u*\{V(c_*+d)\}$.

 Define $\zeta^\lambda(t)=t^{-p}(c_*+d(\log t))$. It is nonnegative by convergence, and for each fixed $t>0$ we eventually have $a<t$, so the second bound in \eqref{eq:outerbound} gives $|d(\log t)|\le K_Tt^{1-\alpha}$. The convolution identity and \eqref{eq:logop} give the equation for \eqref{eq:outermatch}. Conversely the difference of solutions with this matching condition belongs to the exponentially weighted space, so the same inverse yields uniqueness. Solutions on finite intervals agree. For $t\ge a$, $\theta^{-\beta}z_\theta^\lambda\le K_Tt^{-p}$, and the integral over $t\le a$ is $O(\theta^{1-\beta})\to0$. For convolution with $L$ set $a<T/2$, bound the contribution of $t\le a$ by $L(T/2)$ times its mass, and dominate the remainder by $L(T-t)t^{-p}$. Dominated convergence gives \eqref{eq:exactUJ}. For $\lambda=0$, $V=0$ implies $d=0$, and beta integration gives the explicit formula.
\end{proof}
\begin{cor}[Exact shallow and upper-tail asymptotics]\label{c:shallowexact}
 Put $K_T^\lambda=\nu^{-2}(b\int_0^T\zeta^\lambda+x_0(L*\zeta^\lambda)(T))>0$. As $\theta\downarrow0$,
 \begin{align*}
 -\log(p_\theta/p_0)&\sim K_T^\lambda\theta^\beta,&
 p_0-p_\theta&\sim p_0K_T^\lambda\theta^\beta,\\
 b_{\rm eff}(\theta)&\sim\frac{\nu^2}{2}\beta K_T^\lambda\theta^{\beta-1},&
 f_Z(\theta)&\sim p_0\beta K_T^\lambda\theta^{\beta-1}.
 \end{align*}
 Moreover as $y\to\infty$,
 \[
 \mu_T((y,\infty))\sim\frac{p_0K_T^\lambda(\nu^2/2)^\beta}{\Gamma(1-\beta)}y^{-\beta},\qquad
 \Pi_T((y,\infty))\sim\frac{K_T^\lambda(\nu^2/2)^\beta}{\Gamma(1-\beta)}y^{-\beta}.
 \]
 Here $\Pi_T$ denotes the L\'evy measure of excess immigration in Proposition~\ref{p:inflowID}.
\end{cor}
\begin{proof}
 Since $\zeta^\lambda$ is nonnegative and positive sufficiently near zero, $K_T^\lambda>0$ ($b+x_0>0$). By the profile formula and \eqref{eq:exactUJ},
 \[
 -\log(p_\theta/p_0)
 =\nu^{-2}\{2B_T\theta+b(U_\theta-U_0)+x_0(J_\theta-J_0)\}
 \sim K_T^\lambda\theta^\beta ,
 \]
 since $\theta=o(\theta^\beta)$. By concavity bracket the derivative by secants at $(1\pm\varepsilon)\theta$ and let $\varepsilon\downarrow0$ to get $[-\log(p_\theta/p_0)]'\sim\beta K_T^\lambda\theta^{\beta-1}$. The effective immigration identity and $p_\theta\to p_0$ give the others. For the tail, Tonelli's theorem gives
 \[
 \int_0^\infty e^{-sy}\mu_T((y,\infty))\,dy
 =\frac{p_0-p_{\nu^2s/2}}s
 \sim p_0 K_T^\lambda(\nu^2/2)^\beta s^{\beta-1}\qquad(s\downarrow0).
 \]
 The integrand multiplying $e^{-sy}$ is nonincreasing. Karamata's Tauberian and monotone density theorems (\cite{BGT}, Section 1.7) therefore give the tail with denominator $\Gamma(1-\beta)$. The Laplace exponent of excess immigration is $-\log(p_{\nu^2s/2}/p_0)-B_Ts\sim K_T^\lambda(\nu^2/2)^\beta s^\beta$. Dividing by $s$ and using the same Tauberian theorem for the transform of the L\'evy tail proves the final formula.
\end{proof}
 For $\lambda=0$, the constant is determined by the full history in equation~\eqref{eq:renewforcing}.

\section{Discrete spectrum and the second shallow asymptotic term}
The pole-zero interlacing below is related to the meromorphic L\'evy framework of \cite{KKP}; here the renewal exponent is determined by linearizing the fractional Riccati equation around its maximal solution.
 Write $a=\alpha\beta=p+\alpha-1$ and $r_0=1-p$ (hence $a+r_0=\alpha$).
\begin{lem}[Discrete spectrum of the potential kernel]\label{l:spectral23}
 The symbol $\kappa$ of Lemma~\ref{l:logrenewal} extends meromorphically to the plane, with poles $-r_j=-r_0-j$ ($j\ge0$) and simple zeros at $0$ and $-\rho_k\in(-r_k,-r_{k-1})$ ($k\ge1$). The Stieltjes measure is discrete, with
 \[
 u(y)=1/m+\sum_{k\ge1}w_k e^{-\rho_k y},\quad w_k=1/\kappa'(-\rho_k)>0,
 \quad \rho_1=1-a>2a.
 \]
 In particular $v=u-1/m$ is $O(e^{-\rho_1 y})$ for $y\ge1$, and for $0<r<\rho_1$,
 \begin{equation}\label{eq:spectralcancel23}
 -1/(mr)+\int_0^\infty e^{ry}v(y)dy=1/\kappa(-r).
 \end{equation}
 At poles of $\kappa$ the right-hand side denotes the analytically continued reciprocal, with value zero.
\end{lem}
\begin{proof}
 The series of Lemma~\ref{l:logrenewal} converges uniformly on compact sets avoiding poles (tail $O(j^{-1-\alpha})$). For nonreal $s$ each term has imaginary part of the sign of $\operatorname{Im}s$, excluding zeros. On each interval between consecutive real poles, $\kappa$ increases from $-\infty$ to $+\infty$, with $\kappa'(s)>0$ throughout. On $(-r_0,\infty)$ the only zero is zero. Stieltjes inversion gives $\sigma((b,c))=0$ whenever $0<b<c$ and the reciprocal is analytic on $(-c,-b)$; residues at simple poles of the reciprocal give the corresponding atomic masses. The points $-r_j$ are regular zeros of the reciprocal. This proves the discrete expansion and exponential bound ($v(y)\le v(1)e^{-\rho_1(y-1)}$ for $y\ge1$).
 By Lemma~\ref{l:logrenewal}, $\kappa(s)=B(p)-B(p-s)$, an identity that extends meromorphically. The gamma recurrence gives $B(2-\alpha)=\ell_\alpha(2-2\alpha)\Gamma(\alpha)\Gamma(\alpha-1)/\Gamma(2\alpha-1)=2B(1-\alpha)=C_\alpha$. Since $2-\alpha\in(1,2)$, the first zero is identified by $p+\rho_1=2-\alpha$. Moreover $p>1-\alpha$ implies $\mathrm B(\alpha,1-p)>\mathrm B(\alpha,\alpha)$. The indicial equation gives $p-\alpha<2(1-2\alpha)$, hence $a<1-2\alpha$. Together with $a<\alpha$ this gives $a<1/3$ and $2a<1-a$. Finally extend $1/\kappa(s)-1/(ms)=\widehat v(s)$ to $\operatorname{Re}s>-\rho_1$ and substitute $s=-r$.
\end{proof}
\begin{thm}[Second shallow asymptotic term without mean reversion]\label{t:secondshallow23}
 For the constant $c_*$ in Theorem~\ref{t:shallowconstant0},
 \begin{equation}\label{eq:secondshallow23}
 z_1(t)=c_* t^{-p}+c_2 t^{-p-a}+O(t^{-p-2a}),\qquad
 c_2=-\tfrac12c_*^2(1/\kappa)(-a).
 \end{equation}
 When $a=r_0$ ($\beta=1/2$), $c_2=0$; for $\beta<1/2$ we have $c_2>0$, and for $\beta>1/2$ we have $c_2<0$.
\end{thm}
\begin{proof}
 Use $g$ from Theorem~\ref{t:shallowconstant0}. For $x\ge2$ the commutator is $\int_{-\infty}^1\rho(x-v)(1-\chi(v))F(v)dv$. Uniformly $\rho(x-v)=\ell_\alpha(1-\alpha)e^{-r_0(x-v)}[1+O(e^{-(x-v)})]$, and $\int_{-\infty}^1e^{r_0v}|F(v)|dv<\infty$. Combining the commutator and forcing gives $A_0e^{-r_0x}+O(e^{-(r_0+1)x})$ (with finite constant $A_0$). Thus $g(x)=A_0e^{-r_0x}-e^{-ax}F(x)^2/2+O(e^{-(r_0+1)x})$.
 For a causal input $f$ put $\mathcal T f=u*f-m^{-1}\int_0^\infty f$. If $f(x)=O(e^{-rx})$ ($r<\rho_1$), then $\mathcal T f=O(e^{-rx})$ (tail integral of the constant part and $\int e^{ry}v(y)dy<\infty$). Also if $f_r(x)=e^{-rx}\ind_{\{x\ge0\}}$,
 \[
 \mathcal T f_r(x)=e^{-rx}\left[-1/(mr)+\int_0^\infty e^{ry}v(y)dy\right]+O(e^{-\rho_1 x}).
 \]
 This identity subtracts the exponential tail of $y>x$; by Lemma~\ref{l:spectral23} the coefficient is $(1/\kappa)(-r)$, vanishing at $r=r_0$. Since $r_0+1>\rho_1$ and $a<\rho_1$, we have $\mathcal T(A_0f_{r_0})=O(e^{-\rho_1x})$ and $\mathcal T(g-A_0f_{r_0})=O(e^{-ax})$. Thus $F-c_*=\mathcal Tg=O(e^{-ax})$ for $x\ge1$. Substituting into the nonlinear term yields $g-A_0f_{r_0}+c_*^2f_a/2=O(e^{-2ax})$ ($r_0+1>2a$). By $2a<\rho_1$, repeating the estimate gives $F=c_*+c_2e^{-ax}+O(e^{-2ax})$. If $a=r_0$, the reciprocal vanishes, giving $c_2=0$. Otherwise $a<\rho_1$ and the signs between poles give the stated sign. Return to $t=e^x$.
\end{proof}
\begin{cor}[Second term of the integrated profile]\label{c:secondU23}
 Let $\lambda=0$ and $K_1=c_* T^{1-p}/(1-p)$. If $\beta<1/2$,
 \[
 U_\theta-U_0=K_1\theta^\beta+\frac{c_2T^{1-p-a}}{1-p-a}\theta^{2\beta}+o(\theta^{2\beta}).
 \]
 If $\beta>1/2$, $K_3=\int_0^\infty(z_1(t)-c_*t^{-p})dt$ converges absolutely and
 \[
 U_\theta-U_0=K_1\theta^\beta+K_3\theta+\frac{c_2T^{1-p-a}}{1-p-a}\theta^{2\beta}+O(\theta^{3\beta}).
 \]
 For $\beta=1/2$ the same $K_3$ exists, and $U_\theta-U_0=K_1\theta^\beta+K_3\theta+O(\theta^{3\beta})$. No $\theta\log(1/\theta)$ term arises in this case.
\end{cor}
\begin{proof}
 By self-similarity in Theorem~\ref{t:shallowpower}, $U_\theta-U_0=\theta\int_0^{T/\theta^{1/\alpha}}z_1(t)dt$. Integrate Theorem~\ref{t:secondshallow23}. The condition $p+a<1$ is equivalent to $2\beta<1$; the integrated remainder is $O(\theta^{3\beta})$ ($3\beta<1$), $O(\theta\log(1/\theta))$ ($3\beta=1$), or $O(\theta)$ ($3\beta>1$). For $2\beta>1$ subtract the upper tail from the full integral of the difference to obtain the coefficient (the denominator is negative). If $2\beta=1$, then $c_2=0$, so the difference tail is $O(t^{-p-2a})$, $p+2a>1$, and there is no logarithmic term. Integrability at zero follows from $p<1$ and the short-time estimates.
\end{proof}
 \begin{cor}[Linear term of the integrated profile at intermediate tail indices]\label{c:w25int}
 Let $\lambda=0$ and $1/3<\beta_*<1/2$. Write the coefficients of Theorem~\ref{t:secondshallow23} as $c_*,c_2$, $a=\alpha\beta_*$ and $p=p_*$. Then
 \[
 U_\theta-U_0=\frac{c_*T^{1-p}}{1-p}\theta^{\beta_*}
 +\frac{c_2T^{1-p-a}}{1-p-a}\theta^{2\beta_*}
 +K_3'\theta+O(\theta^{3\beta_*}),
 \]
 where $K_3'=\int_0^\infty(z_1(t)-c_*t^{-p}-c_2t^{-p-a})dt$.
\end{cor}
\begin{proof}
 Since $p+a<1<p+2a$ the difference is integrable at zero ($z_1$ itself is integrable), and at infinity it is integrable by $O(t^{-p-2a})$. Use self-similarity $U_\theta-U_0=\theta\int_0^{T/\theta^{1/\alpha}}z_1(t)dt$ and integrate the two powers. Applying $O(t^{-p-2a})$ to the tail integral of the difference yields remainder $O(\theta(T/\theta^{1/\alpha})^{1-p-2a})=O(\theta^{3\beta_*})$.
\end{proof}

\paragraph{Coefficients of higher-order shallow expansions.}
 Consider the formal series $\sum_{j\ge0}b_j e^{-jax}$ for $F(x)$, with $b_0=c_*$ and $b_1=c_2$ in the notation of Theorem~\ref{t:secondshallow23}. For $0<ka<\rho_1$, we match powers of $e^{-ax}$ in the nonlinear term $-e^{-ax}F^2/2$ and apply~\eqref{eq:spectralcancel23} to obtain the formal recursion
 \[
 b_k=-\tfrac12(1/\kappa)(-ka)\sum_{i+j=k-1}b_i b_j.
 \]
 The analytically continued reciprocal vanishes at $-r_0$, so $b_k=0$ if $ka=r_0$. At $ka=\rho_1$ the reciprocal has a pole and the recursion no longer applies. A full asymptotic expansion remains open.

\begin{rem}[Rate of matched approximation with mean reversion]\label{r:matchedrate}
 Use the notation of the proof of Theorem~\ref{t:shallowconstantlambda} and put $A=\theta^{1/\alpha}$. The transition layer of the inner solution $F_\theta^0$ occurs at $t\asymp A$. Choose $0<\eta<\min(1-\alpha-a,p-\alpha,2-2\alpha-p)$; this range is nonempty because $a=\alpha\beta_*<\alpha$, $1-\alpha<p<1$, and $0<\alpha<1/2$. For $t\ge A$, Theorem~\ref{t:secondshallow23} gives $|V(F_\theta^0-c_*)|\le K\theta^\beta t^{1-\alpha-a}$ and $|N_\theta|\le K\theta^\beta t^{2-2\alpha-p}$. Both weighted norms over $t\le A$ are $O(A^{1-\alpha-\eta})=O(\theta^\beta)$ by the existing estimates of Theorem~\ref{t:shallowconstantlambda}. Apply its stable inverse to the difference equation to obtain $\|d_\theta-d\|_\eta=O_T(\theta^\beta)$. Thus a composite approximation on the entire interval is
\[
 \sup_{0<t\le T}\left|\theta^{-\beta}t^p z_\theta^\lambda(t)
 -F(\log(t/A))-t^p\zeta^\lambda(t)+c_*\right|=O_T(\theta^\beta).
\]
 On compact positive-time sets the normalized outer solution converges at rate $O(\theta^\beta)$. The inner term provides uniformity down to zero.
\end{rem}

\section{Moving shallow depths and polynomial windows}
\subsection{Construction of geometric exponential-sum kernels}
\begin{prop}[Admissible kernels with a squared logarithmic number of factors]\label{p:w8kernel}
 Positive finite exponential sums satisfying the assumptions can be constructed with $\mathsf J_n=O((\log C_n)^2)$.
\end{prop}
\begin{proof}
 Let $k(t)=\int_0^\infty e^{-xt}\mu(dx)$ and $\mu(dx)=x^{\alpha-1}dx/\Gamma(\alpha)$. Send $L_*>e$ to infinity and partition $[0,L_*]$ into the first interval $[0,L_*^{-1}]$ followed by geometric intervals with ratio $1+1/\log L_*$ (truncate the last at $L_*$). Concentrate mass $w_i=\mu(I_i)$ of each interval $I_i$ at its right endpoint $\lambda_i$. The resulting $k_n$ satisfies $0<k_n\le k$. For any fixed $t>0$, the right endpoint corresponding to $x>0$ converges to $x$ and the integrand is bounded by $e^{-xt}$; dominated convergence gives $k_n(t)\to k(t)$. Also
 \[
 C_n=\frac{L_*^\alpha}{\alpha\Gamma(\alpha)},\quad \eta_n=C_n^{-1/\alpha}=c_\alpha/L_*,\quad
 \frac{\alpha}{\alpha+1}L_*\le d_n=\frac{\sum_i w_i\lambda_i}{C_n}\le L_*.
 \]
 The largest rate is $L_*$, so $\Lambda_n\eta_n=O(1)$. Except on the first interval the right endpoint is at most $2x$; on the first we have $e^{-\lambda_i t}\ge e^{-S}e^{-2xt}$ ($t\le S$). Hence for $\eta_n\le t\le S$,
 \[
 k_n(t)\ge \frac{e^{-S}t^{-\alpha}}{\Gamma(\alpha)}\int_0^{L_*t}e^{-2u}u^{\alpha-1}du\ge c_S t^{-\alpha}.
 \]
 The number of intervals is at most $2+\lceil 2\log L_*/\log(1+1/\log L_*)\rceil$. By $\log C_n=\alpha\log L_*+O(1)$ the claim follows.
\end{proof}
\subsection{Moving-depth deficits and finite-kernel scaling}
\begin{prop}[Exact scaling of the finite-kernel Riccati equation]\label{p:scaling23}
 Let $A>0$, $\widetilde k_n(t)=A^\alpha k_n(At)$ and $\widetilde C_n=A^\alpha C_n$. Using the normalized Riccati solution $\phi_{n,q}^\lambda$ defined in Lemma~\ref{l:affgen}, equation~\eqref{eq:ric},
 \[
 A^{1-\alpha}\phi_{n,q}^\lambda(At)=\widetilde\phi_{n,\widetilde q}^{\widetilde\lambda}(t),\quad
 \widetilde q=A^{1-2\alpha}q,\quad \widetilde\lambda=A^{1-\alpha}\lambda .
 \]
 The observation time becomes $T/A$ and the regularization width $\eta_n/A=\widetilde C_n^{-1/\alpha}$. In particular with $\theta_n=\log q_n/C_n$ and $A=\theta_n^{1/\alpha}$,
 \[
 \frac{\log\widetilde q_n}{\widetilde C_n}=1+\frac{(1-2\alpha)\log\theta_n}{\alpha\theta_n C_n}.
 \]
\end{prop}
\begin{proof}
 Substitute $t\mapsto At$ into the finite-kernel integral form $\phi=qk_n-k_n*(\lambda\phi+\phi^2/2)$ and scale the integration variable by $A$. The quadratic coefficient is $A^{1-\alpha}A^{1-\alpha}A^{2\alpha-2}=1$, and the linear and initial terms have the displayed coefficients. Uniqueness for the finite kernel proves the identity.
\end{proof}
 For example, if $q_n=C_n^\gamma$ ($\gamma>0$), the last ratio is $1-(1-2\alpha)/(\alpha\gamma)+o(1)$, which is not equal to one in general. Reduction of moving shallow depths to a fixed exponent requires adjustment of the initial argument and uniformity up to growing time $T/A$. Relative kernel error alone does not resolve these.
\begin{lem}[Outer relative error of geometric exponential sums]\label{l:relativekernel23}
 For the right-endpoint quadrature of Proposition~\ref{p:w8kernel}, let $L_*$ be the largest node and $\delta=1/\log L_*$. For any $t>0$,
 \[
 0\le 1-\frac{k_n(t)}{k(t)}\le 1-(1+\delta)^{-\alpha}+\frac{t}{L_*}
 +\frac{\int_{(1+\delta)L_* t}^\infty e^{-u}u^{\alpha-1}du}{\Gamma(\alpha)}.
 \]
 Consequently for $B\ge1$ and fixed $T>0$,
 \[
 \sup_{B/L_*\le t\le T}\left|1-k_n(t)/k(t)\right|
 \le K_\alpha((\log L_*)^{-1}+T/L_*+e^{-B}).
 \]
 The same estimate holds on the rescaled interval $[B/(AL_*),T/A]$. However, at $t=\eta_n=C_n^{-1/\alpha}$ the relative error does not vanish.
\end{lem}
\begin{proof}
 The corresponding right endpoint satisfies $\lambda_i\le(1+\delta)x+L_*^{-1}$ throughout ($x\in I_i$). Thus
 \[
 k_n(t)\ge e^{-t/L_*}\int_0^{L_*}e^{-(1+\delta)xt}x^{\alpha-1}dx/\Gamma(\alpha).
 \]
 Change variables and use $1-e^{-v}\le v$ for the first estimate. For $B\ge1$ the tail integral is bounded by a constant times $e^{-B}$. Relative error is invariant under scaling. Conversely $k_n(t)\le\int_0^{L_*}e^{-xt}\mu(dx)$ and $L_*\eta_n=(\alpha\Gamma(\alpha))^{1/\alpha}$ is fixed, so the truncated tail gives a positive lower bound on relative error there.
\end{proof}
 Thus when $\widetilde C_n\to\infty$, choosing $B_n\to\infty$ sufficiently slowly makes the relative error vanish over the whole rescaled outer interval, whose left endpoint also tends to zero. The next subsections control the inner regularization layer and propagate Riccati differences over growing observation times.

\subsection{Finite-kernel joint transforms and moving-depth initial mass}
 Normalize to $\nu=1$. To recover general $\nu$ divide $X,I,b,x_0$ by $\nu^2$ and multiply transform arguments by $\nu^2$. Here $q,s$ are Laplace arguments for state and immigration.
\begin{prop}[Finite-kernel joint transform of state and immigration]\label{p:w24joint}
 For $q,s\ge0$ there is a unique nonnegative continuous solution $u=u_{n;q,s}^\lambda$, with
 \begin{align}
 u'&=-(d+\lambda C)u+m*u-Cu^2/2+s m,\quad u(0)=qC,\notag\\
 J(t)&=(L_n*u)(t)+s\ell_n(t),\quad J'=-\lambda u-u^2/2,\quad J\ge0.\label{eq:w24jointJ}
 \end{align}
 $u$ is nondecreasing in each of $q,s$. Putting $M_{n,T}(q,s)=\E e^{-qX_T^n-sI_n(T)}$,
 \begin{equation}\label{eq:w24jointtransform}
 M_{n,T}(q,s)=\exp[-b(s+U(T))-x_0J(T)],\qquad U(t)=\int_0^t u(v)dv.
 \end{equation}
 In particular the transform of the continuous-time input measure $\widehat\mu_n$ is $M_{n,T-\tau_n}(Q_n,s)$, expressing its deficit without terminal freezing.
\end{prop}
\begin{proof}
 Construct a local solution as a finite-factor ODE. Nonnegative memory kernel, forcing and initial value give nonnegativity and monotonicity by comparison as in Lemma~\ref{l:affgen}. The linear equation without the square term is a supersolution, so continuation holds on finite intervals. From $C\ell_n'=-m$ and $C\ell_n(0)=d$ directly calculate $J'$. The quantity $J\ge0$ follows from the convolution representation.
 Put $r(t)=s m(t)/C$ and $F=\lambda u+u^2/2$. The resolvent of the first kind yields
 \[
 u=qk_n+k_n*r-k_n*F,\qquad q+\int_0^T(r-F)=J(T)-s\ell_n(T).
 \]
 The first formula is equivalent to the differential form ($(L_n*u)'=r-F$, $u(0)=qC$); the second follows from $J(0)=q+s\ell_n(0)$ and $\int_0^T r=s(\ell_n(0)-\ell_n(T))$. Substitute into the Volterra equation and perform the same Fubini calculation as in Lemma~\ref{l:affgen} to get
 \begin{align*}
 qX_T^n+\int_0^T r(T-v)X_v^n dv={}&x_0\left(q+\int_0^T(r-F)\right)+bU(T)\\
 &+\int_0^T u(T-v)\sqrt{X_v^n}d\mathcal W_v+\tfrac12\int_0^T u(T-v)^2X_v^n dv.
 \end{align*}
 Add the deterministic part $s(b+x_0\ell_n(T))$ of $sI_n(T)$. For fixed $n,q,s,T$ the coefficient $u$ is bounded, so the stopping and measure-change proof in Lemma~\ref{l:affgen} applies to the stochastic exponential, giving mean one. This proves~\eqref{eq:w24jointtransform}.
\end{proof}
\begin{lem}[Quantitative initial Riccati mass]\label{l:w24mass}
 Let $\lambda$ vary in a bounded nonnegative range. Put $C=C_n,\eta=C^{-1/\alpha}$ and
 \[
 B_n(q)=\frac2C\log(1+q C^2\eta/2).
 \]
 For sufficiently large $n$, uniformly in $q,s\ge0$,
 \begin{equation}\label{eq:w24mass}
 B_n(q)-K/C\le U(\eta)\le B_n(q)+K\sqrt{(B_n(q)+s)/C}+K/C.
 \end{equation}
 In particular, if $e_n=\log C_n/C_n$, $\kappa_{\rm ker}=(1-2\alpha)/\alpha$, $q_n\asymp C_n^\gamma$ ($\gamma>\kappa_{\rm ker}$), and $s_n=\vartheta e_n$ ($\vartheta\ge0$), then uniformly on bounded sets of $\vartheta$,
 \begin{equation}\label{eq:w24masspoly}
 \frac{s_n+U(\eta_n)}{e_n}=2(\gamma-\kappa_{\rm ker})+\vartheta+O((\log C_n)^{-1/2}).
 \end{equation}
\end{lem}
\begin{proof}
 Put $a=d+\lambda C$. Comparison with the ODE without forcing and memory gives
 \[
 U(\eta)\ge(2/C)\log(1+(qC^2\eta/2)(1-e^{-a\eta})/(a\eta)).
 \]
 Since $a\eta$ is bounded, $(1-e^{-a\eta})/(a\eta)$ is bounded below by a positive constant. The difference between this lower bound and $B_n(q)$ is $O(C^{-1})$. For the upper bound use $u'\le -Cu^2/2+\Lambda^2(U(\eta)+s)$ on $[0,\eta]$ from $m(0)\le\Lambda^2$ and $U(t)\le U(\eta)$. Adding $\Lambda\sqrt{2(U(\eta)+s)/C}$ to $u_0(t)=qC/(1+qC^2t/2)$ gives a supersolution. Integrate to get $U(\eta)\le B_n(q)+K\sqrt{(U(\eta)+s)/C}$ ($\Lambda\eta=O(1)$). With $W=U(\eta)+s$ we have $\sqrt W\le\sqrt{B_n(q)+s}+K/\sqrt C$; substitute into the original inequality for~\eqref{eq:w24mass}. Then $q C^2\eta\asymp C^{\gamma-\kappa_{\rm ker}}$ and $B_n(q)=2(\gamma-\kappa_{\rm ker})e_n+O(1/C)$ imply~\eqref{eq:w24masspoly}.
\end{proof}
\begin{thm}[Fixed-time limit with additional initial-layer mass]\label{t:w24fixed}
 Assume the kernel conditions of Section~\ref{sec:setup}. Let $\lambda_n,s_n,q_n\ge0$ with $\lambda_n\to\lambda$, $s_n\to s$ and $B_n(q_n)\to b_0$. Assume $w_0=s+b_0>0$. Then
 \begin{align}
 s_n\delta_0+u_{n;q_n,s_n}^{\lambda_n}(t)dt&\Rightarrow w_0\delta_0+\psi_{w_0/2}^\lambda(t)dt,\notag\\
 u_{n;q_n,s_n}^{\lambda_n}(t)&\to\psi_{w_0/2}^\lambda(t),\notag\\
 J_{n;q_n,s_n}(t)&\to w_0 L(t)+(L*\psi_{w_0/2}^\lambda)(t).\label{eq:w24fixed}
 \end{align}
 The first is local weak convergence, the latter two locally uniform at positive times.
\end{thm}
\begin{proof}
 Put $W_n(t)=s_n+U_n(t)$. Lemma~\ref{l:w24mass} gives $W_n(\eta_n)\to w_0$. By $J_n\ge0$, $J_n'\le0$ and $J_n=(L_n*u_n)+s_n\ell_n$, the interval averaging of Lemma~\ref{l:layergen} gives $\int_t^{2t}u_n^2\le4A t^{\alpha-1}W_n(t)$ for $t\ge\eta_n$. Hence $W_n(t)\le(\sqrt{W_n(\eta_n)}+D t^{\alpha/2})^2$ and local mass boundedness.
 For positive-time compactness modify the identity in Lemma~\ref{l:bound}. Since $L_n*(s_n\delta_0+u_n dt)=s_n C_n^{-1}\delta_0+J_n(t)dt$, $k_n*J_n=W_n-s_n k_n/C_n$. Differentiation gives
 \begin{align*}
 u_n(t)={}&s_n k_n'(t)/C_n+\int_0^a k_n'(t-v)J_n(v)dv\\
 &+k_n(t-a)J_n(a)+\int_a^t k_n(t-v)J_n'(v)dv.
 \end{align*}
 The first term is nonpositive and vanishes uniformly on positive-time compact sets by derivative bounds. By $\int_0^tJ_n\le L_n([0,t])W_n(t)$ and monotonicity the remainder satisfies the same local bounds and equicontinuity as Lemma~\ref{l:bound} ($\lambda_n$ is bounded).
 Along a subsequential limit, $W_n(\eta_n)\to w_0$ and the dyadic bound identify the mass at zero as exactly $w_0$. Convolution-measure convergence gives $w_0L+L*\psi$ as the limit of $J_n(t)dt$ (the vanishing initial term $s_n/C_n$ is harmless). Monotonicity yields local uniform convergence at positive times. Passing to the limit in the equation for $J_n'$ gives $D_L\psi=w_0(-L')-\lambda\psi-\psi^2/2$ and $\int_0^t\psi\le2D\sqrt{w_0}\,t^{\alpha/2}+D^2t^\alpha$. Uniqueness in Theorem~\ref{t:unique} identifies the full sequence. There is no need to assume $q_n\to\infty$ itself.
\end{proof}
\begin{cor}[Inner limit with polynomial arguments and immigration tilting]\label{c:w24poly}
 Let $e_n=\log C_n/C_n$, $A_n=e_n^{1/\alpha}$, $q_n\asymp C_n^\gamma$ ($\gamma>\kappa_{\rm ker}$), and $s_n=\vartheta e_n$ ($\vartheta\ge0$). Assume in addition $A_n^\alpha k_n(A_n t)\to t^{-\alpha}$ ($t>0$), which holds for the geometric exponential sums of Lemma~\ref{l:relativekernel23}. Put $\theta_b=\gamma-\kappa_{\rm ker}>0$. Then
 \begin{align*}
 A_n^{1-\alpha}u_{n;q_n,s_n}^\lambda(A_n t)&\to\psi_{\theta_b+\vartheta/2}^0(t),\\
 e_n^{-1}\left(s_n+U_{n;q_n,s_n}^\lambda(A_n R)\right)&\to 2\theta_b+\vartheta+\int_0^R\psi_{\theta_b+\vartheta/2}^0(t)dt
 \end{align*}
 (the former locally uniformly at positive times and the latter for fixed $R>0$). When $x_0=0,b>0$, write $P_\theta(R)=2\theta+\int_0^R\psi_\theta^0$. Then
 \begin{equation}\label{eq:w24mesodeficit}
 \frac{M_{n,A_nR}(q_n,0)-M_{n,A_nR}(q_n,\vartheta e_n)}{e_n}
 \longrightarrow b\{P_{\theta_b+\vartheta/2}(R)-P_{\theta_b}(R)\}.
 \end{equation}
\end{cor}
\begin{proof}
 Apply the scaling in Proposition~\ref{p:scaling23} to Proposition~\ref{p:w24joint}. We have $\widetilde m(t)=A_n^2m_n(A_n t)$; the additional mass is $\widetilde s_n=A_n^{-\alpha}s_n=\vartheta$, $\widetilde C_n=\log C_n$, $\widetilde\lambda=A_n^{1-\alpha}\lambda\to0$. The rescaled kernel assumptions follow from $\widetilde\eta_n=\eta_n/A_n$, $\widetilde d_n=A_nd_n$, $\widetilde\Lambda_n=A_n\Lambda_n$ and the additional hypothesis (the general kernel assumptions alone do not ensure relative kernel error at moving times). For geometric exponential sums Lemma~\ref{l:relativekernel23} gives this since $A_n L_*\asymp(\log C_n)^{1/\alpha}\to\infty$. The lower kernel bound transfers from the original fixed time interval. We have $\widetilde q\widetilde C^2\widetilde\eta=q C^2\eta$ and $\widetilde B(\widetilde q)=B_n(q)/e_n\to2\theta_b$. Theorem~\ref{t:w24fixed} gives the first formula, and convergence of the integral measures gives the second. For $x_0=0$ use~\eqref{eq:w24jointtransform} and a first-order exponential expansion for the two tilts to obtain~\eqref{eq:w24mesodeficit}.
\end{proof}

\subsection{Second initial-layer term and competing baseline mass for geometric kernels}
\begin{prop}[Square-root correction to initial mass]\label{p:w25sqrt}
 Use the kernels of Proposition~\ref{p:w8kernel} with $\nu=1$, $q_n\asymp C_n^\gamma$ ($\gamma>\kappa_{\rm ker}$), $s_n=\vartheta\log C_n/C_n$ and $\vartheta\ge0$. Put $D_*= (\alpha\Gamma(\alpha))^{1/\alpha}$ and
 \[
 K_*(t)=\alpha\int_0^1 e^{-D_*xt}x^{\alpha-1}dx,
 \quad D=-K_*'(0),\quad K_*'=-DK_*+\mathfrak m*K_*
 \]
 and define $\mathfrak m$ by this identity. With $W=2(\gamma-\kappa_{\rm ker})+\vartheta$, on compact positive-time sets $[\delta,1]$,
 \[
 \frac{C_n\eta_n u_{n;q_n,s_n}(\eta_n t)}{\sqrt{\log C_n}}
 \longrightarrow \sqrt{2W\mathfrak m(t)}.
 \]
 Moreover,
 \begin{equation}\label{eq:w25mass}
 U_{n;q_n,s_n}(\eta_n)=B_n(q_n)+\frac{\sqrt{\log C_n}}{C_n}\sqrt{2W}\int_0^1\sqrt{\mathfrak m(t)}dt+o\left(\frac{\sqrt{\log C_n}}{C_n}\right).
 \end{equation}
\end{prop}
\begin{proof}
 The function $K_n(t)=k_n(\eta_n t)/C_n$ is an exponential sum with probability weights, and the right-endpoint quadrature error for nodes divided by $L_*$ vanishes uniformly. Thus $K_n$ and all fixed-order derivatives converge uniformly on finite intervals to $K_*$ and its derivatives. Put $D_n^0=\eta_n d_n$, $\mathfrak m_n=\eta_n^2 m_n(\eta_n\cdot)$; then $K_n'=-D_n^0K_n+\mathfrak m_n*K_n$. Differentiating yields
 \[
 \mathfrak m_n=K_n''+D_n^0 K_n'-\mathfrak m_n*K_n'.
 \]
 Uniform stability of second-kind Volterra equations (apply Gronwall to the difference) yields $\mathfrak m_n\to\mathfrak m$ uniformly on finite intervals. The function $\mathfrak m_n$ is a nonnegative exponential sum with rates at most $D_*$, and $\mathfrak m_n(0)=K_n''(0)-(D_n^0)^2\to\operatorname{Var}(D_*Z)>0$ (density $\alpha x^{\alpha-1}$ of $Z$ on $(0,1)$). Hence $\mathfrak m(t)>0$ for finite $t$.

 Write $L_c=\log C_n$, $R=C_n\eta_nu(\eta_n\cdot)$ and $r=q_nC_n^2\eta_n$. We have $R'=-D_nR+\mathfrak m_n*R-R^2/2+\vartheta L_c\mathfrak m_n$, $D_n=D_n^0+\lambda C_n\eta_n=O(1)$, $R(0)=r$. Let $y=r/(1+rt/2)$ and $y_D$ solve $y_D'=-D_n y_D-y_D^2/2$ and $y_D(0)=r$. The proof of Lemma~\ref{l:w24mass} gives $y_D\le R\le y+K\sqrt{L_c}$ on $[0,1]$. Also $0\le y-y_D\le D_n$: $w=y-y_D$ satisfies $w'=D_ny_D-(y+y_D)w/2$, and on $w=D_n$ the right-hand side is nonpositive. Hence $|R-y|/\sqrt{L_c}$ is uniformly bounded. We have $y(t)dt/L_c\Rightarrow 2(\gamma-\kappa_{\rm ker})\delta_0$ on $[0,1]$ (for each fixed $t>0$, $\int_0^ty=2\log(1+rt/2)$). The same weak convergence therefore holds for $R(t)dt/L_c$. On $t\in[\delta,1]$ the convergence $(\mathfrak m_n*R)(t)/L_c\to2(\gamma-\kappa_{\rm ker})\mathfrak m(t)$ is uniform: split the integral into $[0,\epsilon]$ and $[\epsilon,t]$ and use uniform continuity of the former kernel and vanishing mass of the latter.

 Put $Y=R/\sqrt{L_c}$. Then $Y'=\sqrt{L_c}(f_n-Y^2/2)-D_nY$ and $f_n=(\mathfrak m_n*R)/L_c+\vartheta\mathfrak m_n\to W\mathfrak m$ hold locally uniformly away from zero. The quantity $Y$ is uniformly bounded on $[\delta/2,1]$. For each small fixed $\epsilon>0$, bracket $f_n-D_nY/\sqrt{L_c}$ on $[t-\epsilon,t]$ by constants above and below its limit $W\mathfrak m(t)$. Choose $\epsilon$ so the lower constant is positive. The constant-forcing ODE $v'=\sqrt{L_c}(c-v^2/2)$ converges uniformly from bounded nonnegative initial values to its positive equilibrium $\sqrt{2c}$ after time $\epsilon$. Comparison followed by $n\to\infty$ and $\epsilon\downarrow0$ yields the local uniform convergence. We have $y(t)/\sqrt{L_c}\to0$ for $t>0$, so the uniform bound and dominated convergence yield $\int_0^1(R-y)/\sqrt{L_c}\to\sqrt{2W}\int_0^1\sqrt{\mathfrak m}$. Since $\int_0^1 y=C_nB_n(q_n)$, we obtain~\eqref{eq:w25mass}.
\end{proof}

\begin{lem}[Separation of amplitude and shape in geometric right-endpoint quadrature]\label{l:w25shape}
 For the kernels of Proposition~\ref{p:w8kernel} put $h_* =\log(1+1/\log L_*)$ and $a_{\rm quad}=(1-e^{-\alpha h_*})/(\alpha h_*)$ (write $a_{\rm quad}$ for the quadrature amplitude, distinct from the shallow matching constant $c_*$). If $tL_*e^{-h_*}\ge1$,
 \[
 \left|\frac{k_n(t)}{k(t)}-a_{\rm quad}\right|
 \le K_\alpha\left[e^{-\pi^2/h_*}
 +(t/L_*)^{\alpha+1}+e^{-tL_*e^{-h_*}}\right].
 \]
 In particular $a_{\rm quad}=1-\alpha h_*/2+O(h_*^2)$. The amplitude of $k\mapsto ck$ ($c>0$) is absorbed exactly in the Riccati equation by $\phi_{q}^{ck,\lambda}=c^{-1}\phi_{c^2q}^{k,c\lambda}$.
\end{lem}
\begin{proof}
 Let $\lambda_j=L_*^{-1}e^{jh_*}$ ($j\in\mathbb Z$); the right-endpoint weights on the infinite grid are $\lambda_j^\alpha(1-e^{-\alpha h_*})/(\alpha\Gamma(\alpha))$. Apply Poisson summation to $f(x)=e^{\alpha x-e^x}$. The infinite sum divided by $t^{-\alpha}$ equals
 \[
 \frac{1-e^{-\alpha h_*}}{\alpha h_*\Gamma(\alpha)}
 \sum_{k\in\mathbb Z}\Gamma(\alpha-2\pi i k/h_*)e^{2\pi i k\log(t/L_*)/h_*}.
 \]
 With the convention $\widehat f(\xi)=\int_{\mathbb R}e^{-i\xi x}f(x)dx$, the Fourier transform is $\Gamma(\alpha-i\xi)$. The lattice is shifted by $\log(t/L_*)$, so the phase in the sum has the positive sign shown above. Only the infinite grid is used in this identity; the last finite cell may be unaligned. The rapid decay of $f$ and its derivatives justifies Poisson summation. The term $k=0$ equals $a_{\rm quad}$. By Stirling's formula and $\alpha<1/2$, the sum of the absolute values of the nonzero Fourier modes is $O_\alpha(e^{-\pi^2/h_*})$. The error of concentrating the mass of $[0,L_*^{-1}]$ at its right endpoint is at most $t L_*^{-1}\mu([0,L_*^{-1}])$ by Lipschitz continuity of the exponential; dividing by $t^{-\alpha}$ gives the second term. Let $\lambda_J$ be the largest point of the geometric grid not exceeding $L_*$. Since $\lambda_J\ge L_*e^{-h_*}$ and each right-endpoint sum is bounded by the corresponding integral, the combined error from upper truncation and the last partial cell is at most $2\int_{L_*e^{-h_*}}^\infty e^{-tx}\mu(dx)$. Under $\alpha<1$ this gives the third term. The final identity follows by substitution into the equation for $c\phi^{ck,\lambda}$.
\end{proof}
\noindent This separates the amplitude-free error in the middle interval into a term exponentially small in the inverse geometric spacing and endpoint errors. At the inner boundary, the upper truncation error remains. The next subsection transfers these estimates to the resolvent operator.

\subsection{Amplitude-free resolvents and preparation for propagation over growing times}
 We use the geometric exponential sums of Proposition~\ref{p:w8kernel}, with $c_n=a_{\rm quad}$, $\eta=\eta_n$, $L_*$ the largest node and $h_*$ the logarithmic spacing. Here $L(t)=\ell_\alpha t^{\alpha-1}$ is the limiting first-kind resolvent density.
\begin{lem}[Relative error of the amplitude-free resolvent]\label{l:w26res}
 Put $\varepsilon_*=e^{-\pi^2/h_*}$ and
 \[
 E_n(t)=\varepsilon_*+(t/L_*)^{\alpha+1}+(\eta/t)^{1-\alpha}.
 \]
 Then, for fixed $T>0$, sufficiently large $n$ and $8\eta\le t\le T$,
 \begin{align*}
 \left|c_n L_n([0,t])-\frac{\ell_\alpha}{\alpha}t^\alpha\right|&\le K_T t^\alpha E_n(t),\\
 |c_n\ell_n(t)-L(t)|&\le K_T t^{\alpha-1}E_n(t)^{1/2},\\
 |c_nm_n(t)/C_n+L'(t)|&\le K_T t^{\alpha-2}E_n(t)^{1/4}.
 \end{align*}
\end{lem}
\begin{proof}
 Write $C=C_n$ for short. Lemma~\ref{l:w25shape}, $k_n\le k$ and $L_*\asymp\eta^{-1}$ imply for all $0<t\le 2T$ (with constant $c>0$)
 \[
 |c_nk(t)-k_n(t)|\le Kt^{-\alpha}\{\varepsilon_*+(t/L_*)^{\alpha+1}+e^{-ct/\eta}\}.
 \]
 For small $t$, $e^{-ct/\eta}$ is bounded below by a constant, so the same estimate holds. Put $R_n=(c_nk-k_n)*L_n$. For $t\ge2\eta$ split the convolution into $[0,t/2]$ and $(t/2,t]$. The former is bounded by $K_T(\varepsilon_*+(t/L_*)^{\alpha+1}+e^{-ct/(2\eta)})$ using $L_n([0,t/2])\le K_Tt^\alpha$ in Lemma~\ref{l:resgen}. For the latter use $\ell_n(s)\le K_T t^{\alpha-1}$ ($s\ge t/2$), from monotonicity and the estimate of $L_n([0,t/2])$. Since $\int_0^{t/2}v^{-\alpha}e^{-cv/\eta}dv\le K\eta^{1-\alpha}$, we obtain $|R_n(t)|\le K_T E_n(t)$. For $t<2\eta$, $C^{-1}=\eta^\alpha$ and $\ell_n(0)=d_n/C\lesssim\eta^{\alpha-1}$ give $|R_n(t)|\le K(1+(\eta/t)^\alpha)$.
 By $k_n*L_n=1$, $k*L=1$ (the right-hand side is a constant function) and associativity of convolution,
 \[
 (L*R_n)(t)=c_n L_n([0,t])-\int_0^tL(s)ds.
 \]
 Absolute integrability follows from locally bounded measures and integrable kernels. When $t\ge4\eta$ the contribution from $s<2\eta$ is at most $K_T t^{\alpha-1}\eta$; on the remainder use $|R_n(s)|\le K_T E_n(s)$. In particular $\int_0^t(t-s)^{\alpha-1}(\eta/s)^{1-\alpha}ds=\eta^{1-\alpha} t^{2\alpha-1}\mathrm B(\alpha,\alpha)$, proving the first estimate.
 For the density use differences of the monotone primitive. Put $H_n(t)=c_nL_n([0,t])$ and take forward and backward differences of $H_n$ with $0<\delta\le1/4$; $c_n\ell_n(t)$ lies between them. The difference between the limiting difference quotient of $H(t)=\ell_\alpha t^\alpha/\alpha$ and $L(t)$ is $O(t^{\alpha-1}\delta)$, while the error in the difference quotient from the first estimate is $O(t^{\alpha-1} E_n(t)/\delta)$ ($E_n$ is comparable in the neighborhood). Set $\delta=\min(1/4,E_n(t)^{1/2})$. Apply exactly the same differences to the nonincreasing function $\ell_n$ and its negative derivative $m_n/C$ (also nonincreasing). Using the second estimate and taking $\delta=\min(1/4,E_n(t)^{1/4})$ gives the third. At endpoints use the first estimate at $t\ge 2\eta$ or $\ell_n(t)\le\ell_n(0)$ and $m_n(t)\le m_n(0)$ at constant multiples of the regularization width. For right differences at $T$ use the estimate on $2T$.
\end{proof}
\begin{cor}[Integrated resolvent error in logarithmic time]\label{c:w26log}
 Let $e_n=\log C_n/C_n$ and $A_n=e_n^{1/\alpha}$. For fixed $R>0$ and $T>0$,
 \[
 \int_{A_nR}^{T}\left(\frac{|c_n\ell_n(t)-L(t)|}{t^{\alpha-1}}+
 \frac{|c_nm_n(t)/C_n+L'(t)|}{t^{\alpha-2}}\right)\frac{dt}{t}\longrightarrow0.
 \]
\end{cor}
\begin{proof}
 We have $A_nR/\eta_n=R(\log C_n)^{1/\alpha}\to\infty$. Apply Lemma~\ref{l:w26res}. The estimate $\varepsilon_*^{1/4}\log(T/(A_nR))\to0$ follows from $h_*^{-1}\asymp\log L_*$ and $C_n\asymp L_*^\alpha$. The logarithmic-time integrals of the other two terms are bounded by $K_T(T/L_*)^{(\alpha+1)/4}$ and $K(\eta_n/(A_nR))^{(1-\alpha)/4}$, respectively. The terms with density exponent $1/2$ vanish likewise.
\end{proof}
\begin{prop}[Resolvent operator error on test functions]\label{p:w26op}
 Let $p=p_*\in(0,1)$ and fix $0<\xi<\min(\alpha,(1-\alpha)/4)$. Assume $f_n\in C^1([0,T])$ and, for some $a_n\ge8\eta_n$ and $a_n\to0$,
 \[
 \int_0^{a_n}|f_n(v)|dv\le K a_n^{1-p},\qquad
 |f_n(t)|+t|f_n'(t)|\le Kt^{-p}\quad(a_n\le t\le T).
 \]
 Put $D_{L_n}f=(L_n*f)'$ and $D_Lf=(L*f)'$. On $2a_n\le t\le T$,
 \begin{equation}\label{eq:w26op}
 |c_n D_{L_n}f_n(t)-D_Lf_n(t)|\le K_Tt^{\alpha-p-1}
 \left\{\varepsilon_*^{1/4}+(t/L_*)^{(\alpha+1)/4}+(\eta_n/t)^\xi\right\}.
 \end{equation}
 In particular if $a_n=A_nR$, the $dt/t$ integral of the right-hand side divided by $t^{\alpha-p-1}$ tends to zero on $[2a_n,T]$.
\end{prop}
\begin{proof}
 The Marchaud identity
 \[
 D_{L_n}f(t)=C_n^{-1}f'(t)+\ell_n(t) f(t)+\int_0^t\frac{m_n(v)}{C_n}\{f(t)-f(t-v)\}dv
 \]
 follows by integration by parts. For $D_L$ the same formula holds with $\ell_n,m_n/C_n$ replaced by $L,-L'$, excluding the atom at zero (the boundary term vanishes because the difference at $v\downarrow0$ is $O(v)$). The atom contributes $Kt^{\alpha-p-1}(\eta/t)^\alpha$. Bound the current-value term using the second estimate of Lemma~\ref{l:w26res}. Split the history term into $v<8\eta$, $8\eta\le v\le t/2$ and $t/2<v\le t$ (omit empty intervals). In the first two regions use $t-v\ge t/2\ge a_n$ and $|f(t)-f(t-v)|\le Kvt^{-p-1}$. For small delays the kernel difference is $K(\eta^{\alpha-2}+v^{\alpha-2})$; its integral weighted by $v$ is $O(\eta^\alpha)$. In the next region use the third estimate of Lemma~\ref{l:w26res}, together with $\int_0^{t/2}v^{\alpha-1}(\eta/v)^\xi dv\le K\eta^\xi t^{\alpha-\xi}$ ($(\eta/v)^{(1-\alpha)/4}\le(\eta/v)^\xi$ for $v\ge\eta$). In the remaining region $v\asymp t$, so bound the kernel difference by $Kt^{\alpha-2} E_n(t)^{1/4}$. The hypothesis gives $\int_0^t |f_n(s)|ds\le K_T t^{1-p}$. This proves~\eqref{eq:w26op}. The last assertion follows by integration as in Corollary~\ref{c:w26log}.
\end{proof}
\paragraph{Equation for the Riccati difference.}
 With the same finite kernel, take $u_s=u_{n;q,s}^\lambda$ and $u_0=u_{n;q,0}^\lambda$. Then $w=u_s-u_0\ge0$ satisfies exactly
 \[
 D_{L_n}w+\left(\lambda+u_0+\tfrac12 w\right)w=s\,m_n/C_n,\qquad w(0)=0.
 \]
 Thus the amplitude-free kernel error reduces to the form of Proposition~\ref{p:w26op}. For $q_n\asymp C_n^\gamma$ and $s_n=\vartheta e_n$ the initial-interval integral estimate $\int_0^{A_nR}f_n\le K_R(A_nR)^{1-p_*}$ for $f_n=e_n^{-\beta_*}w$ follows from Corollary~\ref{c:w24poly} and $e_n^{1-\beta_*}=A_n^{1-p_*}$. We apply Proposition~\ref{p:w26op} to smooth comparison functions in the propagation argument below.

\subsection{Propagation of polynomial arguments to fixed times without mean reversion}
 We now restrict attention to the geometric sums of Proposition~\ref{p:w8kernel} and $\nu=1,\lambda=0$. Write $p=p_*,\beta=\beta_*,a=\alpha\beta,p_{\rm base}=1-\alpha$. Set $e_n=\log C_n/C_n$, $A=A_n=e_n^{1/\alpha}$, $q_n\asymp C_n^\gamma$, $\gamma>\kappa_{\rm ker}=(1-2\alpha)/\alpha$ and $\theta_b=\gamma-\kappa_{\rm ker}$. Let $c_n=a_{\rm quad}$ and $v_{n,j}=c_nu_{n;q_n,j e_n}^0$ ($j\ge0$ is a fixed tilt), and put $\mathcal D_n=c_nD_{L_n}$ and $c=C_\alpha$. The normalized equation is
\[
 \mathcal D_n v_{n,j}+v_{n,j}^2/2=c_n^2j e_n m_n/C_n.
\]
 We apply Proposition~\ref{p:w26op} to smooth barriers that agree with the Riccati solution on an initial interval.

\begin{lem}[Operator error of comparison functions at moving scales]\label{l:w27trial}
 Fix $0<r<1$ and $M\ge1$. Suppose $f_n\in C^1([0,T])$ satisfies $\int_0^{MA}|f_n|\le K_M A^{1-r}$ and $|f_n(t)|+t|f_n'(t)|\le K_M t^{-r}$ ($MA\le t\le T$). If $0<\delta<\xi<\min(\alpha,(1-\alpha)/4)$,
 \[
 \sup_{2MA\le t\le T}
 \frac{|\mathcal D_n f_n(t)-D_Lf_n(t)|}{t^{\alpha-r-1}(A/t)^\delta}\longrightarrow0.
 \]
\end{lem}
\begin{proof}
 The estimates in the proof of Proposition~\ref{p:w26op} apply to every exponent in $(0,1)$. Take $p=r$ and $a_n=MA$. Divide the three terms on the right by $(A/t)^\delta$. The first is $\varepsilon_*^{1/4}(T/A)^\delta\to0$ ($h_*^{-1}\sim\log L_*$, $A\asymp (\log C_n)^{1/\alpha}/L_*$, $\delta<\pi^2/4$), the second $K_T L_*^{-(\alpha+1)/4} A^{-\delta}\to0$ ($\delta<(\alpha+1)/4$). The third $(\eta_n/A)^\xi(A/t)^{\xi-\delta}\to0$ is uniform. Here $\eta_n/A=(\log C_n)^{-1/\alpha}$. The conclusion follows.
\end{proof}

\begin{lem}[Outer critical coefficient]\label{l:w27coefficient}
 Fix $0<\delta<\min(a,\alpha,(1-\alpha)/4)$ sufficiently small. For every fixed $j\ge0$ there exists $K,R_0<\infty$ such that for sufficiently large $n$ and $R_0 A\le t\le T$,
 \begin{equation}\label{eq:w27coefficient}
 |v_{n,j}(t)-c t^{\alpha-1}|\le K t^{\alpha-1}(A/t)^\delta.
 \end{equation}
\end{lem}
\begin{proof}
 Put $r=p_{\rm base}=1-\alpha$. Since $r+\delta<p_*$ and $r+\delta<1$, $D=c-B(r+\delta)>0$ ($B$ as in~\eqref{eq:shallowroot}). Let $P_\pm(t)=ct^{-r}\pm K A^\delta t^{-r-\delta}$ be the pure-power candidates. Corollary~\ref{c:w24poly} gives $A^{1-\alpha}v_{n,j}(At)\to\psi_{\theta_b+j/2}^0(t)$ locally uniformly on $(0,\infty)$; Theorem~\ref{t:shallowpower} and Lemma~\ref{l:shallowpower0} give $\psi_{\theta_b+j/2}^0(t)-ct^{-r}=O(t^{-p_*})$ at infinity, with nonnegative difference. Hence for sufficiently large $K\ge1$ the candidates $ct^{-r}\pm Kt^{-r-\delta}$ strictly bracket the limiting solution on $t\ge1$. For every fixed $R_0>4$, sufficiently large $n$ gives $P_-\le v_{n,j}\le P_+$ on $[A,R_0 A]$.
 Take a smooth cutoff $\chi$ zero at $t\le1$ and one at $t\ge2$, with $0\le\chi\le1$, and set $H_{n,\pm}=(1-\chi(t/A))v_{n,j}+\chi(t/A)P_\pm$. Thus $H_{n,\pm}$ preserves the actual history on $[0,A]$ and brackets the solution on $[0,R_0 A]$. The bound $\int_0^{2A}|H_{n,\pm}|\le K' A^{1-r}$ follows from the integral estimate of Corollary~\ref{c:w24poly} and integrability of the two pure powers. Current values and derivatives for $t\ge2A$ satisfy the hypotheses of Lemma~\ref{l:w27trial}. Hence the operator error for $t\ge4A$ is $o(1)t^{\alpha-r-1}(A/t)^\delta$ uniformly. For $t\ge4A$, we have
 \[
 \begin{aligned}
 D_L(H_{n,\pm}-P_\pm)(t)
 &=\int_0^{2A}L'(t-s)(H_{n,\pm}-P_\pm)(s)\,ds\\
 &=O_K(A^{1-r}t^{\alpha-2})=O_K(t^{2\alpha-2}(A/t)^\alpha).
 \end{aligned}
 \]
 The identity $D_Lt^{-s}=-B(s)t^{\alpha-s-1}$ gives
 \[
 D_LP_\pm+P_\pm^2/2=t^{2\alpha-2}\{\pm KD(A/t)^\delta+(K^2/2)(A/t)^{2\delta}\}.
 \]
 By Lemma~\ref{l:w26res} the forcing on the right is $O_j(e_n t^{\alpha-2})=O_j(t^{2\alpha-2}(A/t)^\alpha)$. Thus after fixing $K$, choose $R_0$ large and then $n$ large: on $t\ge R_0 A$ the residual of $H_{n,+}$ is positive, and that of $H_{n,-}$ negative. Here use $2\delta>\delta$ and $\alpha>\delta$. Ordering on $[0,R_0 A]$ was established above. Since $\mathcal D_n f=c_n\{f'/C_n+d_nf/C_n-(m_n*f)/C_n\}$ the difference equation has a positive memory kernel and continuous current-value coefficient. Apply integrating-factor comparison and positive-operator iteration on finite intervals (Lemma~\ref{l:affgen}) to $[R_0 A,T]$. Thus $H_{n,-}\le v_{n,j}\le H_{n,+}$, proving~\eqref{eq:w27coefficient}. Possible negativity of the lower candidate near zero is harmless (the current-value coefficient is bounded for fixed $n$).
\end{proof}

\begin{thm}[Fixed-time propagation of Riccati differences at polynomial arguments]\label{t:w27propagate}
 For fixed $\vartheta>0$, put
 \[
 f_n=e_n^{-\beta}(v_{n,\vartheta}-v_{n,0}),\qquad
 d_\vartheta=c_*\{(\theta_b+\vartheta/2)^\beta-\theta_b^\beta\}>0.
 \]
 Then
 \begin{equation}\label{eq:w27matched}
 \lim_{R\to\infty}\limsup_{n\to\infty}\sup_{RA_n\le t\le T}
 |t^{p_*}f_n(t)-d_\vartheta|=0.
 \end{equation}
 In particular $e_n^{-\beta}\Delta u_n(t)\to d_\vartheta t^{-p_*}$ holds locally uniformly at positive times, where $\Delta u_n=u_{n;q_n,\vartheta e_n}-u_{n;q_n,0}$ and $\Delta J_n=J_{n;q_n,\vartheta e_n}-J_{n;q_n,0}$. For $T_n\to T>0$,
 \begin{align}
 e_n^{-\beta}\int_0^{T_n}\Delta u_n(t)dt
 &\to \frac{d_\vartheta T^{1-p_*}}{1-p_*},\notag\\
 e_n^{-\beta}\Delta J_n(T_n)
 &\to d_\vartheta\ell_\alpha\mathrm B(\alpha,1-p_*)T^{\alpha-p_*}.\label{eq:w27integrals}
 \end{align}
 This also holds when $\vartheta_n\to\vartheta>0$.
\end{thm}
\begin{proof}
 Since $f_n\ge0$, putting $H_n=(v_{n,\vartheta}+v_{n,0})/2$ gives
 \[
 \mathcal D_n f_n+H_nf_n= c_n^2\vartheta e_n^{1-\beta} m_n/C_n.
 \]
 Lemma~\ref{l:w27coefficient} gives $|H_n-ct^{\alpha-1}|\le Kt^{\alpha-1}(A/t)^\delta$ for $t\ge R_0 A$. By Corollary~\ref{c:w24poly} and $e_n^{-\beta}A^{p_*+\alpha-1}=1$, $A^{p_*}f_n(At)\to w(t):=\psi_{\theta_b+\vartheta/2}^0(t)-\psi_{\theta_b}^0(t)$ locally uniformly. Also $\int_0^{MA}f_n\le K_M A^{1-p_*}$ (for fixed $M>0$, integrated mass estimate, $e_n^{1-\beta}=A^{1-p_*}$). Theorem~\ref{t:shallowconstant0} and self-similarity yield $t^{p_*}w(t)\to d_\vartheta$ at infinity.
 Fix any $0<\epsilon<d_\vartheta/2$ and take $0<\delta'<\min(\delta,1-p_*)$. Define the pure-power candidates
 \[
 P_+(t)=(d_\vartheta+\epsilon)t^{-p_*}-A^{\delta'}t^{-p_*-\delta'},\quad
 P_-(t)=(d_\vartheta-\epsilon)t^{-p_*}+A^{\delta'}t^{-p_*-\delta'}.
 \]
 For sufficiently large fixed $M\ge R_0$, $t^{p_*}w(t)$ lies between $d_\vartheta\pm\epsilon/4$ for all $t\ge M$, and $M^{-\delta'}<\epsilon/4$. Thus for any fixed $R>4M$, for sufficiently large $n$ we have $P_-\le f_n\le P_+$ on $[MA,RA]$. As in the preceding lemma, retain $f_n$ unchanged on $[0,MA]$ and smoothly join at $[MA,2MA]$ to construct comparison functions $G_\pm$. The initial mass is $O_M(A^{1-p_*})$, and the required current-value and derivative bounds hold on $t\ge2MA$.
 For the critical operator $\mathcal A=D_L+ct^{\alpha-1}$,
 \[
 \mathcal A P_\pm=\pm [B(p_*+\delta')-c]\, t^{\alpha-p_*-1}(A/t)^{\delta'}.
 \]
 The positive coefficient $B(p_*+\delta')-c$ is fixed. The history-joining residual is $O_M(A^{1-p_*}t^{\alpha-2})$, the coefficient error $O(t^{\alpha-p_*-1}(A/t)^\delta)$, and forcing $O_\vartheta(A^{1-p_*}t^{\alpha-2})$. Dividing by $t^{\alpha-p_*-1}(A/t)^{\delta'}$ gives $O_M((A/t)^{1-p_*-\delta'})$, $O((A/t)^{\delta-\delta'})$ and $O((A/t)^{1-p_*-\delta'})$ respectively. The operator error in the same units is $o(1)$ uniformly by Lemma~\ref{l:w27trial} (initial cutoff $2MA$). Thus fix $M,\epsilon$, then take $R$ sufficiently large, and finally increase $n$: $G_+$ is a supersolution and $G_-$ a subsolution on $[RA,T]$. Their initial histories are ordered, so finite-kernel comparison yields $P_-\le f_n\le P_+$. This gives $|t^{p_*}f_n-d_\vartheta|\le\epsilon$ for $t\ge RA$, proving~\eqref{eq:w27matched} for arbitrary $\epsilon$.
 Fixing $R$ sufficiently large gives $\int_0^{RA} f_n\le K_R A^{1-p_*}\to0$ and $f_n(t)\le Kt^{-p_*}$ for $t\ge RA$. Local uniform convergence at positive times and integrability $p_*<1$ give convergence of integrals at fixed or moving endpoints. The difference of $J$ is $L_n*(u_{\vartheta}-u_0)+\vartheta e_n\ell_n$. After normalization the latter term is $O(e_n^{1-\beta})\to0$ near $T$. The initial part $[0,RA]$ of the convolution is $O_R(A^{1-p_*})$ (the density of $L_n$ is bounded when $T_n-t$ is bounded away from zero); the terminal part $[T_n-\varepsilon,T_n]$ is $K L_n([0,\varepsilon])\le K'\varepsilon^\alpha$ for large $n$ by Lemma~\ref{l:resgen}, including the initial atom. For the rest use local uniform convergence and weak convergence of $L_n$. The relation $c_n\to1$ and beta integration yield~\eqref{eq:w27integrals}. Finally if $\vartheta_n\to\vartheta>0$, monotonicity in the finite-kernel tilt brackets by fixed tilts $\vartheta\pm\varepsilon$. Continuity of $d_\vartheta$ gives all the conclusions.
\end{proof}

\begin{cor}[Competing Laplace deficits at a fixed time]\label{c:w27deficit}
 Under the same hypotheses let $x_0,b\ge0$, $x_0+b>0$ and $T_n\to T>0$, and put
 \[
 K_T^0=c_*\left\{\frac{bT^{1-p_*}}{1-p_*}+x_0\ell_\alpha\mathrm B(\alpha,1-p_*)T^{\alpha-p_*}\right\}.
 \]
 Then for each $\vartheta\ge0$ (or $\vartheta_n\to\vartheta$),
 \begin{equation}\label{eq:w27deficit}
 e_n^{-\beta}\{M_{n,T_n}(q_n,0)-M_{n,T_n}(q_n,\vartheta e_n)\}
 \longrightarrow p_0(T)K_T^0\{(\theta_b+\vartheta/2)^\beta-\theta_b^\beta\}.
 \end{equation}
\end{cor}
\begin{proof}
 Apply Theorem~\ref{t:w27propagate} to the difference of exponents in Proposition~\ref{p:w24joint}. We have $s_n/e_n^\beta=\vartheta e_n^{1-\beta}\to0$. Since $q_n\to\infty,\log q_n/C_n\to0$, the subexponential transform limit in Lemma~\ref{l:subgen}, with local uniform convergence of the integrated Riccati quantities at positive times as in the proof of Lemma~\ref{l:moving}, gives $M_{n,T_n}(q_n,0)\to p_0(T)$. Use $1-e^{-x}\sim x$ to obtain the identities. The case $\vartheta=0$ is identically zero; for $\vartheta_n\to0$ bracket monotonically by arbitrary fixed positive tilts.
\end{proof}

\subsection{Local limits from Laplace arguments in a fixed ratio}
 Continue with the geometric exponential sums of Proposition~\ref{p:w8kernel} and $\nu=1,\lambda=0$. We retain the notation $e_n,A_n,p,\beta,\theta_b$ from the preceding subsection. For fixed $0<l<r$ and $\vartheta\ge0$, set $s_n=\vartheta e_n$, $u_i=u_{n;i q_n,s_n}$ ($i=l,r$) and $\Delta u=u_r-u_l$. We propagate $\Delta u$ from the initial layer to the observation time.
\begin{lem}[Finite-kernel comparison preserving history]\label{l:w28history}
 For a fixed finite kernel let $\mathcal D_n=c_nD_{L_n}$. Assume the continuous current-value nonlinearity $F(t,x)$ is locally Lipschitz in $x$ on bounded sets. Let $u$ solve $\mathcal D_n u+F(t,u)=g(t)$ classically and let $H$ be continuous on $[0,T]$ and of class $C^1$ on $[t_0,T]$, with $H\ge u$ on $[0,t_0]$ and $\mathcal D_nH+F(t,H)\ge g$ on $[t_0,T]$. Then $H\ge u$ on $[0,T]$. The reverse inequality is analogous. No uniform derivative estimate on the history is imposed.
\end{lem}
\begin{proof}
 Put $w=H-u$. Using the current-value difference quotient $c(t)$ gives $w'\ge-(d_n+C_nc(t)/c_n)w+m_n*w$ on $[t_0,T]$. The quotient is bounded on bounded sets for fixed $n$. The forcing from the history of $[0,t_0]$ is nonnegative. Integrate with an integrating factor and iterate the nonnegative Volterra integral operator (the remainder for bounded kernels vanishes factorially) to obtain $w\ge0$. Reverse signs for a subsolution.
\end{proof}
\begin{lem}[Fixed-ratio difference in the initial layer]\label{l:w28micro}
 If $q_n\asymp C_n^\gamma$ and $\gamma>\kappa_{\rm ker}$,
 \[
 C_n\int_0^{\eta_n}\Delta u(t)dt\to 2\log(r/l),\qquad C_n\eta_n\Delta u(\eta_n)=O((\log C_n)^{-1/2}).
 \]
\end{lem}
\begin{proof}
 Put $L_c=\log C_n$, $R_i(t)=C_n\eta_n u_i(\eta_nt)$, $P_i=i q_n C_n^2\eta_n$ and $D=R_r-R_l$. With notation $D_n,\mathfrak m_n$ of Proposition~\ref{p:w25sqrt},
 \[
 D'=-(D_n+(R_l+R_r)/2)D+\mathfrak m_n*D,\quad D(0)=P_r-P_l.
 \]
 Comparison gives $D\ge0$. Put $y_i(t)=P_i/(1+P_it/2)$; the proof of that proposition gives $y_i-K\le R_i\le y_i+K\sqrt{L_c}$ on $[0,1]$. With $E(t,v)=\exp[-\int_v^t(D_n+(R_l+R_r)/2)]$,
 \[
 D(t)=G(t)+\int_0^t E(t,v)(\mathfrak m_n*D)(v)dv,\qquad G(t)=(P_r-P_l)E(t,0).
 \]
 We have $0\le E\le1$, with $G(t)\le K G_0(t)$ on $[0,1]$, and $G_0(t)=(P_r-P_l)/[(1+P_lt/2)(1+P_rt/2)]$. Also $\int_0^\infty G_0=2\log(r/l)$. Since $\mathfrak m_n$ is uniformly bounded, $\int_0^t D\le K+K\int_0^t\int_0^vD$ (change integration order and use $t\le1$). Gronwall gives $\int_0^1D\le K$, hence $(\mathfrak m_n*D)(v)\le K$. For fixed $0<v<t\le1$ the positive quasi-equilibrium of Proposition~\ref{p:w25sqrt} gives $E(t,v)\to0$. Dominated convergence makes the integral of the second variation-of-constants term on $[0,1]$ equal to $o(1)$ asymptotically.
 Put $\delta_n=L_c^{-1}$, so $P_l\delta_n\to\infty$ and $\sqrt{L_c}\delta_n\to0$. On $[0,\delta_n]$, $G/G_0\to1$ uniformly and $\int_{\delta_n}^\infty G_0=O((P_l\delta_n)^{-1})\to0$. Thus $\int_0^1 D\to2\log(r/l)$. Also $G(1)=O(P_l^{-1})$. Since $R_i\ge c\sqrt{L_c}$ on $[1/2,1]$, split the variation-of-constants formula into $v\le1/2$ and $v\ge1/2$ to obtain $D(1)=O(L_c^{-1/2})$. Return to the original variables.
\end{proof}
\begin{lem}[Inner limit of the fixed-ratio difference]\label{l:w28inner}
 Put $\theta=\theta_b+\vartheta/2>0$. If $\widetilde u_i(t)=A_n^{1-\alpha}u_i(A_nt)$ and $h_n=(\log C_n)(\widetilde u_r-\widetilde u_l)$,
 \[
 h_n(t)dt\Rightarrow2\log(r/l)\delta_0+h_*(t)dt,\qquad h_n\to h_*\quad\text{locally uniformly at positive times}.
 \]
 Here $h_*\ge0$, $\int_0^t h_*=O(t^{\alpha/2})$ near zero,
 \begin{equation}\label{eq:w28innerlin}
 D_L h_*+\psi_\theta^0 h_*=2\log(r/l)(-L'),\qquad
 t^p h_*(t)\to c_*\beta\theta^{\beta-1}\log(r/l)\quad(t\to\infty).
 \end{equation}
\end{lem}
\begin{proof}
 The rescaled kernel has scales $\widetilde C=\log C_n$ and $\widetilde\eta=\eta_n/A_n$ and satisfies the same assumptions as in Corollary~\ref{c:w24poly}. The function $h_n$ satisfies
 \[
 D_{\widetilde L_n}h_n+H_n h_n=0,\qquad H_n=(\widetilde u_l+\widetilde u_r)/2.
 \]
 We have $\int_0^{\widetilde\eta}h_n\to2\log(r/l)$ by Lemma~\ref{l:w28micro}. For the mass bound beyond zero fix $\kappa_{\rm ker}<\gamma_-<\gamma$ and use solution $\widetilde u_-$ with the same tilt $s_n$ and argument $q_-=C_n^{\gamma_-}$. The difference $g_n=\widetilde u_l-\widetilde u_-\ge0$ satisfies the same linear equation with coefficient $H_n^-=(\widetilde u_l+\widetilde u_-)/2\le H_n$. By Lemma~\ref{l:w24mass}, $\int_0^{\widetilde\eta}g_n\to 2(\gamma-\gamma_-)>0$. Proposition~\ref{p:w25sqrt} shows $\widetilde C\widetilde\eta\,g_n(\widetilde\eta)/\sqrt{\log C_n}$ converges to a positive constant (the same tilt but different $W$). Lemma~\ref{l:w28micro} gives $\widetilde C\widetilde\eta\,h_n(\widetilde\eta)=O(\sqrt{\log C_n})$.
 Thus $h_n(\widetilde\eta)\le K g_n(\widetilde\eta)$. Furthermore the rates of the exponential-sum memory kernel are at most $\widetilde\Lambda$, and $\widetilde\Lambda\widetilde\eta=O(1)$, so on $t\ge\widetilde\eta$ the convolution of the initial history also satisfies
 \[
 \int_0^{\widetilde\eta}\widetilde m_n(t-v)h_n(v)dv
 \le K\int_0^{\widetilde\eta}\widetilde m_n(t-v)g_n(v)dv.
 \]
 Indeed the left side is at most $\widetilde m_n(t)e^{\widetilde\Lambda\widetilde\eta}\int h_n$ while the integral on the right is at least $\widetilde m_n(t)\int g_n$. Apply finite-kernel comparison with positive memory on $[\widetilde\eta,S]$ to obtain $h_n\le K g_n$ on this interval. This gives locally bounded mass and local bounds at positive times. The initial mass of $g_n(t)dt$ in Corollary~\ref{c:w24poly} agrees with the limit of $\int_0^{\widetilde\eta}g_n$, so $\limsup_n\int_{\widetilde\eta}^t h_n\le K\int_0^t(\psi_\theta^0-\psi_{\gamma_- -\kappa_{\rm ker}+\vartheta/2}^0)\le K' t^{\alpha/2}$ near zero. There is therefore no extra mass at zero.
 We have $J_h=\widetilde L_n*h_n\ge0$ and $J_h'=-H_nh_n\le0$. For $0<a<S/2$,
 \[
 aJ_h(a)\le\int_0^a J_h(s)ds
 \le\widetilde L_n([0,a])\int_0^a h_n(s)ds\le K_a .
 \]
 On $[a,S]$ both $H_n$ and $h_n$ are uniformly bounded for large $n$, hence so is $J_h'$. Apply \eqref{eq:split} to $\widetilde k_n*J_h=\int_0^\cdot h_n$ at this fixed $a$. On $[2a,S]$ the first two terms are uniformly Lipschitz by the preceding mass estimate and the derivative bounds of Lemma~\ref{l:bound}. The last term is equicontinuous by uniform $L^1$ translation continuity of the truncated kernels. Along any locally uniformly convergent subsequence with limit $h_*$ at positive times, convolution of the limiting measures gives
 \[
 J_h(t)dt\ \longrightarrow\
 \{2\log(r/l)L(t)+(L*h_*)(t)\}\,dt
 \]
 locally weakly. On $(0,\infty)$ the derivative of this limit in distributions is $-\psi_\theta^0 h_*$ since $H_n\to\psi_\theta^0$ locally uniformly. Moving the derivative of the first term to the right gives the forcing in \eqref{eq:w28innerlin}. Uniqueness follows from Lemmas~\ref{l:kato} and \ref{l:weighted}: the initial integral of the absolute difference is $O(t^{\alpha/2})$ and its coefficient $\psi_\theta^0/t^{\alpha-1}\to\infty$ (Theorem~\ref{t:w6barriers}). Thus the entire sequence converges.
 To identify the long-time coefficient we compare two secants. With $0<\epsilon<\theta$ put $k_+=(\psi_{\theta+\epsilon}^0-\psi_\theta^0)/\epsilon$ and $k_-=(\psi_\theta^0-\psi_{\theta-\epsilon}^0)/\epsilon$. Both are nonnegative with initial integral $O_\epsilon(t^{\alpha/2})$. Their current-value coefficients are respectively above and below $\psi_\theta^0$, and forcing is $2(-L')$. One-sided Kato and weighted comparison (coefficient $\psi_\theta^0$) yield $k_+\log(r/l)\le h_*\le k_-\log(r/l)$. By Theorem~\ref{t:shallowconstant0} and self-similarity the limit of $t^p k_\pm(t)$ is the left or right difference quotient of $c_*\theta^\beta$. Let $\epsilon\downarrow0$ to obtain the stated long-time coefficient.
\end{proof}
\begin{thm}[Fixed-ratio deficit at moving terminal times]\label{t:w28direct}
 Under the assumptions of Lemmas~\ref{l:w28micro} and~\ref{l:w28inner}, let $\theta=\gamma-\kappa_{\rm ker}+\vartheta/2$, and suppose $T_n\to T>0$. Then
 \begin{align}
 C_ne_n^{1-\beta}\{M_{n,T_n}(lq_n,s_n)-M_{n,T_n}(rq_n,s_n)\}
 \longrightarrow p_0(T)K_T^0\beta\theta^{\beta-1}\log(r/l).\label{eq:w28direct}
 \end{align}
\end{thm}
\begin{proof}
 Set $f_n=(\log C_n)e_n^{-\beta}c_n\Delta u$. We have $\mathcal D_n f_n+H_n^{\rm out}f_n=0$ and $H_n^{\rm out}=c_n(u_l+u_r)/2$. Lemma~\ref{l:w27coefficient} applies to each sequence $lq_n,rq_n\asymp C_n^\gamma$, yielding $|H_n^{\rm out}-ct^{\alpha-1}|\le Kt^{\alpha-1}(A_n/t)^\delta$ on $[R_0 A_n,T]$. Lemma~\ref{l:w28inner} gives $A_n^p f_n(A_nt)\to h_*(t)$ and $\int_0^{MA_n} f_n\le K_M A_n^{1-p}$ for each fixed $M>0$. Let $d_*=c_*\beta\theta^{\beta-1}\log(r/l)>0$ denote the long-time coefficient. The history-preserving barriers $(d_*\pm\epsilon)t^{-p}\mp A_n^{\delta'}t^{-p-\delta'}$ in the proof of Theorem~\ref{t:w27propagate} apply unchanged. Specifically, fix $0<\delta'<\min(\delta,1-p)$, choose $M$ sufficiently large as in that proof, retain the actual $f_n$ on $[0,MA_n]$, and smoothly join on $[MA_n,2MA_n]$. Ordering up to arbitrary fixed $R>4M$ follows from the inner limit and $t^p h_*(t)\to d_*$. The residual margin is $(B(p+\delta')-c)t^{\alpha-p-1}(A_n/t)^{\delta'}$. History terms, coefficient errors and operator errors are bounded as in that theorem; the forcing here is exactly zero. Hence the same order $\epsilon,M,R,n$ of choices gives comparison on the growing interval. Integrals and resolvent convolutions follow by the same truncation: the limit of $f_n$ is $d_*t^{-p}$, the integral limit $d_*T^{1-p}/(1-p)$ and the convolution limit $d_*\ell_\alpha\mathrm B(\alpha,1-p)T^{\alpha-p}$.
 The difference of joint-transform exponents is $b\int \Delta u+x_0(L_n*\Delta u)(T_n)$; deterministic terms at the same $s_n$ cancel exactly. Corollary~\ref{c:w27deficit} and the subexponential transform limit give $M_{n,T_n}(lq_n,s_n)\to p_0(T)$. Using $(\log C_n)e_n^{-\beta}=C_ne_n^{1-\beta}\to\infty$ and a first-order exponential expansion yields \eqref{eq:w28direct}.
\end{proof}
\begin{cor}[Direct gamma local limit on polynomial windows]\label{c:w28gamma}
 For the geometric kernels, $\nu=1$, $\lambda=0$, $x_0+b>0$, $q_n^{\rm obs}\asymp C_n^\gamma$ and $\gamma>\kappa_{\rm ker}$, put $\Theta=\gamma-\kappa_{\rm ker}$. For $0<r<R<\infty$,
\begin{align}
 C_ne_n^{1-\beta_*}\Pp(r\le q_n^{\rm obs}X_T^n\le R)&\longrightarrow p_0(T)K_T^0\beta_*\Theta^{\beta_*-1}\log(R/r),\label{eq:w27annulus}\\
 \Law(\log(q_n^{\rm obs}X_T^n),2\Theta e_n I_n(T)\mid r\le q_n^{\rm obs}X_T^n\le R)&\Rightarrow \operatorname{Unif}[\log r,\log R]\otimes\operatorname{Gamma}(1-\beta_*,1).\label{eq:w27gamma}
\end{align}
\end{cor}
\begin{proof}
 Put $Y=q_n^{\rm obs}X_T^n$, $Z=2\Theta e_n I_n(T)$ and $\Theta=\gamma-\kappa_{\rm ker}$. Substitute $s_n=2\Theta w e_n$ ($w\ge0$) and any fixed $0<l<r$ into Theorem~\ref{t:w28direct} to obtain
 \[
 C_ne_n^{1-\beta}\E[e^{-wZ}(e^{-lY}-e^{-rY})]
 \to p_0(T)K_T^0\beta\Theta^{\beta-1}(1+w)^{\beta-1}\log(r/l).
 \]
 The bivariate Laplace transform of the finite measure weighted by $e^{-Y}-e^{-2Y}$ is identified by taking $l=t+1$, $r=t+2$ ($t\ge0$) in the preceding display. Frullani integration and total mass convergence at $t=w=0$ give the product measure of $p_0K_T^0\beta\Theta^{\beta-1}(e^{-y}-e^{-2y})dy/y$ and $\operatorname{Gamma}(1-\beta,1)$. On $[r,R]$ the weight is bounded away from zero and the endpoints have zero limiting mass. Removing the weight and normalizing therefore gives the first marginal $dy/(y\log(R/r))$ on $[r,R]$, with the gamma factor unchanged. The substitution $x=\log y$ gives the uniform law on $[\log r,\log R]$.
\end{proof}
The next subsection extends the local limit to general mean reversion.

\subsection{Polynomial-window local limits with mean reversion}
 Use geometric exponential sums of Proposition~\ref{p:w8kernel} and $\nu=1$, now allowing arbitrary fixed $\lambda\ge0$. We retain the notation $e_n,A_n,p,\beta,\theta_b$ from the preceding subsection. Put $v_{n;q,s}^\lambda=c_nu_{n;q,s}^\lambda$ and $\mathcal D_n=c_n D_{L_n}$.
\begin{lem}[Finite-kernel comparison in the mean-reversion parameter]\label{l:w29lambdacompare}
 For every $q,s\ge0$,
 \[
 v_{n;q,s}^0-c_n\lambda\le v_{n;q,s}^\lambda\le v_{n;q,s}^0.
 \]
 Let $f_n^\lambda$ denote the difference, normalized by a common positive constant, of two solutions for the same finite kernel obtained by increasing only $q$ or $s$. Then
 \begin{equation}\label{eq:w29compare}
 0\le f_n^0-f_n^\lambda\le\lambda(k_n*f_n^\lambda)\le\lambda(k_n*f_n^0).
 \end{equation}
\end{lem}
\begin{proof}
 Put $a_n=c_n\lambda$. The equation for $v^\lambda$ is $\mathcal D_nv^\lambda+a_nv^\lambda+(v^\lambda)^2/2=c_n^2s m_n/C_n$. The function $v^0$ is a supersolution and $v^0-a_n$ a subsolution (residuals $-a_n\mathcal D_n1-a_n^2/2\le0$, $\mathcal D_n1=c_n\ell_n$). Initial values are ordered, so Lemma~\ref{l:w28history} applies. Negative values of the subsolution do not affect boundedness of current-value difference quotients for fixed $n$.
 The same comparison gives $f_n^\lambda\ge0$, and the difference equation is $\mathcal D_nf_n^\lambda+H_n^\lambda f_n^\lambda=g_n$. Here $H_n^\lambda=a_n+(v_1^\lambda+v_2^\lambda)/2$. Only the forcing $g_n$ and the initial difference are fixed as $\lambda$ varies. In fact, if $f_n^\lambda=D(v_2^\lambda-v_1^\lambda)$ for $D>0$, then
 \[
 g_n=Dc_n^2(s_2-s_1)m_n/C_n,\qquad
 f_n^\lambda(0)=Dc_n C_n(q_2-q_1).
 \]
 Both are nonnegative. The preceding comparison gives $0\le H_n^\lambda-H_n^0\le a_n$. Thus $f_n^0$ is a supersolution on the $\lambda$ side. Conversely $f_n^\lambda+\lambda k_n*f_n^\lambda$ is a supersolution on the $\lambda=0$ side. Indeed $\mathcal D_n(k_n*f)=c_nf$ ($L_n*k_n=1$) and $H_n^0\ge0$ give residual $(a_n+H_n^0-H_n^\lambda)f_n^\lambda+\lambda H_n^0(k_n*f_n^\lambda)\ge0$. The convolution term starts at zero, so comparison applies. This proves~\eqref{eq:w29compare}.
\end{proof}
\begin{thm}[Outer propagation of Riccati differences with mean reversion]\label{t:w29lambdaprop}
 Consider two types of difference. Let $q_n\asymp C_n^\gamma$ and $\gamma>\kappa_{\rm ker}$, and take $0<l<r$, $\vartheta>0$ (for fixed-ratio differences $\vartheta=0$ is also allowed).
 \begin{align*}
 f_{n,1}^\lambda&=e_n^{-\beta}(v_{n;q_n,\vartheta e_n}^\lambda-v_{n;q_n,0}^\lambda),&
 d_1&=c_*[(\theta_b+\vartheta/2)^\beta-\theta_b^\beta],\\
 f_{n,2}^\lambda&=(\log C_n)e_n^{-\beta}(v_{n;rq_n,\vartheta e_n}^\lambda-v_{n;lq_n,\vartheta e_n}^\lambda),&
 d_2&=c_*\beta(\theta_b+\vartheta/2)^{\beta-1}\log(r/l).
 \end{align*}
 For each $i=1,2$, $f_{n,i}^\lambda\to (d_i/c_*)\zeta^\lambda$ holds locally uniformly at positive times, and for $T_n\to T>0$,
 \begin{equation}\label{eq:w29integrals}
 \int_0^{T_n} f_{n,i}^\lambda\to\frac{d_i}{c_*}\int_0^T\zeta^\lambda,
 \qquad (L_n*f_{n,i}^\lambda)(T_n)\to\frac{d_i}{c_*}(L*\zeta^\lambda)(T).
 \end{equation}
\end{thm}
\begin{proof}
 Fix $i$ and abbreviate $f_n=f_{n,i}$ and $d=d_i$. From the proofs of Theorems~\ref{t:w27propagate} and \ref{t:w28direct}, $f_n^0\to dt^{-p}$ locally uniformly; for sufficiently large fixed $R$, $\int_0^{RA_n}f_n^0\le K_R A_n^{1-p}$ and $f_n^0(t)\le Kt^{-p}$ ($RA_n\le t\le S$). Hence $f_n^\lambda\le f_n^0$ gives uniform vanishing of mass at zero and local bounds at positive times. By $k_n\le k$, on positive-time compacts,
 \[
 \limsup_n (k_n*f_n^0)(t)\le d(k*t^{-p})(t)=d\,\mathrm B(1-\alpha,1-p)t^{1-\alpha-p}
 \]
 (the upper bound is locally uniform). Indeed truncate near zero using the mass estimate and handle the rest with $k_n\le k$ and local uniform convergence. We will use this estimate in~\eqref{eq:w29compare} to determine the behavior of each subsequential limit at zero.

 To identify the limiting equation, first consider its coefficient. For each $q\in\{q_n,lq_n,rq_n\}$, Lemmas~\ref{l:subgen} and \ref{l:bound} give $u_{n;q,0}^\lambda\to\phi_\infty^\lambda$ locally uniformly at positive times. Put $s_n=\vartheta e_n$. By Lemma~\ref{l:w29lambdacompare},
 \[
 0\le v_{n;q,s_n}^\lambda-v_{n;q,0}^\lambda
 \le v_{n;q,s_n}^0-v_{n;q,0}^0=O(e_n^\beta)
 \]
 on the same compact sets. For $\vartheta>0$ the estimate follows by applying Theorem~\ref{t:w27propagate} separately to each of the three argument sequences, and for $\vartheta=0$ the difference vanishes. Thus $H_n^\lambda\to c_\lambda(t)=\lambda+\phi_\infty^\lambda(t)$ locally uniformly. The right-hand side $g_n$ of the difference equation is $c_n^2\vartheta e_n^{1-\beta}m_n/C_n$ for the first type and zero for the second; Lemma~\ref{l:w26res} gives local uniform convergence to zero away from the origin in both cases.

 Let $J_n=L_n*f_n^\lambda\ge0$. The quantities $J_n'=(g_n-H_n^\lambda f_n^\lambda)/c_n$ and $\int_0^S J_n\le L_n([0,S])\int_0^S f_n^0$ are locally bounded at positive times. Local bounds for $J_n$ follow by splitting the convolution using the mass near zero and the positive-time bound on $f_n^0$ (density and cumulative estimate of Lemma~\ref{l:resgen}). Since $k_n*J_n=\int_0^\cdot f_n^\lambda$, apply the integration-by-parts identity~\eqref{eq:split} of Lemma~\ref{l:bound} to $f_n^\lambda,J_n$. On $[2a,S]$ the initial-history term is equicontinuous by the uniform bound on $\int_0^aJ_n$ and the bounds on $k_n',k_n''$. The remaining terms are equicontinuous by local bounds on $J_n(a)$ and $J_n'$ and local $L^1$ convergence of $k_n\to k$. Every subsequence therefore has a further locally uniformly convergent subsequence at positive times.

 Denote the limit by $f$. Vanishing initial mass and $L_n\Rightarrow L(t)dt$ give $J_n(t)dt\Rightarrow (L*f)(t)dt$. Passing to the limit in the difference equation distributionally gives $D_L f+c_\lambda f=0$. The convolution estimate above and~\eqref{eq:w29compare} yield
 \[
 0\le dt^{-p}-f(t)\le\lambda d\,\mathrm B(1-\alpha,1-p)t^{1-\alpha-p}.
 \]
 Thus $t^pf(t)=d+O(t^{1-\alpha})$. Since $p<1$, $f$ is locally integrable at zero. The normalized function $(c_*/d)f$ satisfies exactly the matching condition \eqref{eq:outermatch}; its weighted logarithmic difference from $c_*$ is $O(t^{1-\alpha})$, as required by the uniqueness proof of Theorem~\ref{t:shallowconstantlambda}. That theorem gives $f=(d/c_*)\zeta^\lambda$. All subsequences have the same limit. Integral and convolution convergence follows as in Theorem~\ref{t:w27propagate} using uniform vanishing mass near zero, the bound on $L_n([0,\varepsilon])$ near the terminal time, and local uniform convergence in the middle. This proves~\eqref{eq:w29integrals}.
\end{proof}
\begin{cor}[Competing deficits and direct gamma local limit with general mean reversion]\label{c:w29lambdagamma}
 Let $x_0,b\ge0$, $x_0+b>0$ and $K_T^\lambda=b\int_0^T\zeta^\lambda+x_0(L*\zeta^\lambda)(T)$ (here $\nu=1$). Corollary~\ref{c:w27deficit} and Theorem~\ref{t:w28direct} hold for every fixed $\lambda\ge0$ upon replacing $K_T^0$ by $K_T^\lambda$. In particular, if $q_n^{\rm obs}\asymp C_n^\gamma$, $\Theta=\gamma-\kappa_{\rm ker}>0$ and $0<r<R$,
 \begin{align*}
 C_ne_n^{1-\beta}\Pp(r\le q_n^{\rm obs} X_T^n\le R)&\to p_0(T)K_T^\lambda\beta\Theta^{\beta-1}\log(R/r),\\
 \Law(\log(q_n^{\rm obs}X_T^n),2\Theta e_n I_n(T)\mid r\le q_n^{\rm obs}X_T^n\le R)
 &\Rightarrow \operatorname{Unif}[\log r,\log R]\otimes\operatorname{Gamma}(1-\beta,1).
 \end{align*}
\end{cor}
\begin{proof}
 Write $s_n=\vartheta e_n$ and for $i=1,2$ let $\Delta_i$ take the difference of a function of $(q,s)$ at the right and left endpoints of the respective arrow below.
 \[
  (q_n,0)\ \longrightarrow\ (q_n,s_n),\qquad
  (lq_n,s_n)\ \longrightarrow\ (rq_n,s_n).
 \]
 Put $a_{n,1}=e_n^{-\beta}$ and $a_{n,2}=(\log C_n)e_n^{-\beta}=C_ne_n^{1-\beta}$. Since $v^\lambda=c_nu^\lambda$, \eqref{eq:w24jointtransform} gives
 \begin{align*}
 a_{n,i}\Delta_i(-\log M_{n,T_n})
 &=\frac{b\int_0^{T_n} f_{n,i}^\lambda+x_0(L_n*f_{n,i}^\lambda)(T_n)}{c_n}
   +a_{n,i}\{b+x_0\ell_n(T_n)\}\Delta_i s\\
 &\longrightarrow (d_i/c_*)K_T^\lambda
 \end{align*}
 by \eqref{eq:w29integrals} and $c_n\to1$. The last term is $O(e_n^{1-\beta})$ for $i=1$ and zero for $i=2$. The untilted transform tends to $p_0(T)$ by Lemma~\ref{l:subgen} and the moving-time argument of Lemma~\ref{l:moving}. The first difference tends to zero before normalization, also with $lq_n$ in place of $q_n$. Thus both starting transforms tend to $p_0(T)$. Expanding the exponential gives $-a_{n,i}\Delta_i M_{n,T_n}\to p_0(T)(d_i/c_*)K_T^\lambda$. For a varying tilt in \eqref{eq:w27deficit}, monotonicity gives the result by bracketing with fixed nonnegative tilts.
 
 For the second difference take $\vartheta=2\Theta w$, $w\ge0$. Then $\theta_b+\vartheta/2=\Theta(1+w)$, so $d_2/c_*=\beta\Theta^{\beta-1}(1+w)^{\beta-1}\log(r/l)$. This gives the same product of transforms as in Corollary~\ref{c:w28gamma} with $K_T^\lambda$ in place of $K_T^0$. The constant is positive by \eqref{eq:outermatch} and $b+x_0>0$, so the same restriction to the annulus and normalization give the conditional law.
\end{proof}

\begin{rem}[The inner kernel shape under general admissibility]\label{r:innershape}
 Assumption~\ref{ass:kernels} alone does not imply the unit-amplitude inner kernel limit used in this section. Fix $c\in(0,1)$ and $K>1/\alpha$, take $L_*\to\infty$, and put $R_*=L_*/(\log L_*)^K$. Consider the spectral measure
 \[
 \frac{x^{\alpha-1}}{\Gamma(\alpha)}\bigl(\ind_{(0,R_*)}(x)+c\ind_{[R_*,L_*]}(x)\bigr)\,dx.
 \]
 Discard $x<L_*^{-1}$ and approximate the remaining measure by right-endpoint sums on a geometric partition with relative mesh tending to zero, including $R_*$ as a partition point. The resulting positive exponential sums satisfy $k_n\le k$, and dominated convergence at each positive time gives $k_n(t)\to k(t)$. Direct integration gives $C_n\sim cL_*^\alpha/(\alpha\Gamma(\alpha))$, $-k_n'(0)/C_n\asymp L_*$ and $\eta_n\asymp L_*^{-1}$. The resolvent identity gives $d_n=-k_n'(0)/C_n$; also $\Lambda_n\eta_n=O(1)$. For $\eta_n\le t\le S$, a spectral interval $[a/t,b'/t]$ with fixed $0<a<b'$ sufficiently small lies below $L_*$ and, for large $n$, above $L_*^{-1}$. Its contribution is bounded below by a positive multiple of $t^{-\alpha}$, uniformly on that range. Thus the sums are admissible.

 With $A_n=(\log C_n/C_n)^{1/\alpha}$, we have $A_nR_*\to0$ and $A_nL_*\to\infty$. The substitution $u=A_nx$ in the spectral integral gives $A_n^\alpha k_n(A_nt)\to ct^{-\alpha}$ for $t>0$. The right-endpoint approximation has the same limit by squeezing the exponential between those at $x$ and $(1+o(1))x$. This example explains the need to control the inner kernel shape separately when extending the polynomial-window argument beyond geometric quadrature of the original power-kernel measure.
\end{rem}

\section{Conclusions and open questions}
 The immigration measure determines how the atom at zero is distributed over logarithmic depths. The shallow indicial root determines the logarithmic-time renewal operator and its discrete spectrum. For geometric exponential sums we obtained a joint local limit on finer polynomial windows. The critical window $\gamma=\kappa_{\rm ker}$, extension of polynomial windows to general admissible kernels, uniform relative errors at moving depths, two-term tail asymptotics and conditional moment convergence in polynomial windows remain open.

On an interval of length $e^{-\kappa C_n+o(C_n)}$, the initial state and immigration determine the limiting occupation fraction through Theorem~\ref{t:occupation}. At any clipping level $L>\kappa$, Proposition~\ref{p:depthosc} rules out $J_1$ tightness of the depth on the same linear time scale.

\section*{Declarations}
\paragraph{Acknowledgements.} The author thanks Dai Taguchi for an exchange that helped motivate this research.

\paragraph{Institutional disclaimer.} This research was undertaken in the author's personal capacity and not on behalf of Sumitomo Mitsui Banking Corporation. The views expressed in this article are solely those of the author and do not necessarily reflect those of Sumitomo Mitsui Banking Corporation.

\paragraph{Statement on AI use.} The author used OpenAI's ChatGPT to explore proof strategies, develop draft arguments and check for gaps and counterexamples. It also assisted with literature searches, manuscript organization, drafting and English-language editing. The author formulated the research questions, selected the results, independently checked the main derivations and revised the manuscript. The author takes full responsibility for its contents.

\end{document}